\documentclass[12pt]{amsart}
\usepackage{amssymb,amsmath,tabularx,mathrsfs,mathbbol,yfonts,upgreek}
\usepackage{amsthm,verbatim,comment}
\usepackage[bookmarks=true]{hyperref}
\usepackage{pstricks,pst-node,pst-plot}
\usepackage{geometry}
\usepackage{stmaryrd}
\usepackage{paralist}
\usepackage[all]{xy}
\usepackage{array}
\usepackage{url}
\usepackage{longtable}
\usepackage{bbm}
\numberwithin{equation}{section}

\DeclareSymbolFontAlphabet{\mathbb}{AMSb}
\DeclareSymbolFontAlphabet{\mathbbl}{bbold}

\newtheorem{thm}{Theorem}[section]

\newtheorem{lem}[thm]{Lemma}

\newtheorem{cor}[thm]{Corollary}

\theoremstyle{definition}

\newtheorem{eg}[thm]{Example}

\newtheorem*{rem*}{Remarks}

\newtheoremstyle{case}{}{}{}{}{}{:}{ }{}
\theoremstyle{case}

\title[On elementary abelian 3-hypergroups I]{On elementary abelian 3-hypergroups I}
\begin{document}
\author{Jiu-Yang He}
\address[J.-Y. He]{School of Mathematical Sciences, Anhui University (Jinzhai Campus), No. 128, Hean Road, Hefei, 230031, China}
\email[J.-Y. He]{a125211051@stu.ahu.edu.cn}
\author{Yu Jiang}
\address[Y. Jiang]{School of Mathematical Sciences, Anhui University (Qingyuan Campus), No. 111, Jiulong Road, Hefei, 230601, China}
\email[Y. Jiang]{jiangyu@ahu.edu.cn}
%\author{Kay Jin Lim}
%\address[K. J. Lim]{Division of Mathematical Sciences, School of Physical and Mathematical Sciences, Nanyang Technological University, 21 Nanyang Link, Singapore 637371.}
%\email[K. J. Lim]{limkj@ntu.edu.sg}
\begin{abstract}
A hypergroup is called an elementary abelian $3$-hypergroup if it is a constrained direct product of the closed subsets of three elements. In this paper, the elementary abelian $3$-hypergroups are studied.
As the main results of this paper, all closed subsets, all strongly normal closed subsets, and all nilpotent closed subsets of the elementary abelian 3-hypergroups are determined. Moreover, the numbers of all closed subsets, all strongly normal closed subsets, and all nilpotent closed subsets of the elementary abelian 3-hypergroups are also explicitly deduced.
\end{abstract}
\maketitle
\noindent
\textbf{Keywords.}{\ Closed subset; Strongly normal closed subset; Nilpotent closed subset}\\
\textbf{Mathematics Subject Classification 2020.}\! 20N20 (primary), 05E30 (secondary)
\vspace{-1.5em}
\section{Introduction}
Hypergroups, introduced by Marty in \cite{M}, are known as natural generalizations of groups. In particular, many important objects in the theory of groups have already been generalized to the corresponding objects in the theory of hypergroups (see \cite{Z3}).

The subgroups of groups are important objects in the structure theory of groups. The closed subsets of hypergroups generalize the subgroups of groups (see \cite{Z3}). In particular, the closed subsets of a hypergroup can describe all quotient structures of this hypergroup. However, the closed subsets of a hypergroup are poorly understood.

The closed subsets of hypergroups have been studied by many authors. In \cite{LWZ}, Liu, Wang, and Zhang studied the nilpotent closed subsets of hypergroups. In \cite{VZ}, Vasil'ev and Zieschang studied the solvable closed subsets of hypergroups. In \cite{Z2,Z3}, Zieschang studied the closed subsets of hypergroups generated by involutions. A hypergroup is called an elementary abelian $3$-hypergroup if it is a constrained direct product of the closed subsets of three elements. In this paper, the elementary abelian $3$-hypergroups are studied. As the main results of this paper, all closed subsets, all strongly normal closed subsets, and all nilpotent closed subsets of the elementary abelian 3-hypergroups are determined (see Theorems \ref{T;TheoremA}, \ref{T;TheoremB}, \ref{T;TheoremC}, respectively). Moreover, the numbers of all closed subsets, all strongly normal closed subsets, and all nilpotent closed subsets of the elementary abelian 3-hypergroups are also explicitly deduced (see Theorems \ref{T;TheoremA}, \ref{T;TheoremB}, \ref{T;TheoremC}, respectively). These main results may contribute to studying the structure theory of finite commutative hypergroups.

The organization of this paper is as follows: In Section 2, we present the basic notation and preliminaries. In Sections 3 and 4, we focus on some special closed subsets of the elementary abelian 3-hypergroups and study their structures. We successively study the closed subsets, the strongly normal closed subsets, and the nilpotent closed subsets of the elementary abelian 3-hypergroups
in the final section.
\section{Basic notation and preliminaries}
Zieschang's definition of a hypergroup arises from studying association schemes and table algebras (see \cite[Preface]{Z3}).  This paper adopts Zieschang's definition of a hypergroup. For a research background on hypergroups, the reader may refer to \cite{Z3}. In this section, we present the basic notation and preliminaries in three subsections.
\subsection{Conventions}
Let $\mathbb{N}_0$ be the set of nonnegative integers. For any $p, q\in\mathbb{N}_0$, let $[p,q]=\{a: a\in\mathbb{N}_0, p\leq a\leq q\}$. For any $p, q\in\mathbb{N}_0$, the number of all ways of choosing a $q$-element subset from a set of $p$ elements is the binomial coefficient $\binom{p}{q}$. For any prime $p$ and $q\in\mathbb{N}_0$, recall that an elementary abelian $p$-group of $p$-rank $q$ can be regarded as a linear space of dimension $q$ over a field of $p$ elements. In particular, for any prime $p$ and $q\in\mathbb{N}_0$, the number of all subgroups of an elementary abelian $p$-group of $p$-rank $q$ is the Galois number $\mathrm{n}(p,q)$.
For any prime $p, q\!\in\!\mathbb{N}_0$, and $r\in[0,q]$, let $\mathrm{n}(p,q,r)\!=\!\sum_{s=0}^r(-1)^s\binom{r}{s}\mathrm{n}(p,q-s)$ and notice that $\mathrm{n}(p,q,0)=\mathrm{n}(p,q)$.
\subsection{Hypergroups}
Let $\mathbb{H}$ be a nonempty set. Call each binary operation from the cartesian product $\mathbb{H}\times\mathbb{H}$ to the power set of $\mathbb{H}$ a hypermultiplication on $\mathbb{H}$. Fix a hypermultiplication $\circ$ on $\mathbb{H}$. For any $p, q\in\mathbb{H}$, let $pq$ be the image of $(p,q)$ under $\circ$. For any subsets $\mathbb{F}, \mathbb{G}$ of $\mathbb{H}$, let $\mathbb{F}\mathbb{G}\!=\!\{a\!:\!\exists\ b\!\in\!\mathbb{F}, \exists\ c\!\in\!\mathbb{G}, a\in bc\}$. For any $p\in\mathbb{N}_0\setminus[0,1]$ and subsets $\mathbb{G}_1, \mathbb{G}_2, \ldots, \mathbb{G}_p$ of $\mathbb{H}$, let
$\mathbb{G}_1\mathbb{G}_2\cdots\mathbb{G}_p=(\mathbb{G}_1\mathbb{G}_2\cdots \mathbb{G}_{p-1})\mathbb{G}_p$ inductively. For any $p\in\mathbb{H}$ and $\mathbb{G}\subseteq\mathbb{H}$, let $p\mathbb{G}$ and $\mathbb{G}p$ be $\{p\}\mathbb{G}$ and $\mathbb{G}\{p\}$, respectively. Fix a map $*$ from $\mathbb{H}$ to $\mathbb{H}$. For any $p\!\in\!\mathbb{H}$, let $p^*$ be the image of $p$ under $*$. For any $\mathbb{G}\!\subseteq\!\mathbb{H}$, let $\mathbb{G}^*\!=\!\{a^*: a\!\in\!\mathbb{G}\}$. Call $\mathbb{H}$ a hypergroup if the following conditions hold together:
\begin{enumerate}[(H1)]
\item The hypermultiplication $\circ$ is associative, i.e., $(pq)r\!=\!p(qr)$ for any $p, q, r\in \mathbb{H}$;
\item There exists a unique $e\in\mathbb{H}$ such that $ep=\{p\}$ and $qe=\{q\}$ for any $p, q\in\mathbb{H}$;
\item The conditions $p\!\in\! qr$, $q\!\in\! pr^*$, $r\!\in\! q^*p$ are pairwise equivalent for any $p, q, r\!\in\!\mathbb{H}$.
\end{enumerate}

From now on, let $\mathbb{H}$ be a fixed hypergroup. Call the unique element $e$ of $\mathbb{H}$ in (H2) the neutral element of $\mathbb{H}$. For any subsets $\mathbb{E}, \mathbb{F}, \mathbb{G}$ of $\mathbb{H}$, notice that
$(\mathbb{E}\mathbb{F})\mathbb{G}=\mathbb{E}(\mathbb{F}\mathbb{G})$ by (H1). For any $p\in\mathbb{N}_0\setminus\{0\}$ and $\mathbb{G}\subseteq\mathbb{H}$, let $\mathbb{G}^0=\{e\}$ and $\mathbb{G}^p=\mathbb{G}^{p-1}\mathbb{G}$ inductively.
In particular, notice that $p^q$ is defined for any $p\in\mathbb{H}$ and $q\in\mathbb{N}_0$. Notice that $e^*=e$ by (H3) and (H2).
In general, for any $p\in\mathbb{H}$, notice that $(p^*)^*\!=\!p$ by (H3) and (H2).

For any $p\in\mathbb{H}$, notice that $e\in p^*p\cap pp^*$ by (H2) and (H3). For any $p, q\in\mathbb{H}$, notice that $pq\neq\varnothing$ by (H2). For any $p\in\mathbb{H}$, call $p$ a thick element of $\mathbb{H}$ if $p^*p\neq\{e\}$.
For any $p\in\mathbb{H}$, call $p$ a thin element of $\mathbb{H}$ if $p^*p=\{e\}$. For any $\mathbb{G}\subseteq\mathbb{H}$, let $\mathrm{O}_\vartheta(\mathbb{G})$ be the set of the thin elements of $\mathbb{H}$ in $\mathbb{G}$. For any $\{e\}\subseteq\mathbb{G}\subseteq\mathbb{H}$, notice that $e\in\mathrm{O}_\vartheta(\mathbb{G})$ as (H2) implies that
$e^*e=ee^*=e^2=\{e\}$. The following lemmas shall be necessary:
\begin{lem}\label{L;Lemma2.1}\cite[Lemma 1.4.3 (i)]{Z3}
Assume that $p\in\mathbb{H}$ and $q\in\mathrm{O}_\vartheta(\mathbb{H})$. Then $|pq|\!=\!1$.
\end{lem}
\begin{lem}\label{L;Lemma2.2}\cite[Lemma 1.4.3 (iii)]{Z3}
Assume that $p, q\in\mathrm{O}_\vartheta(\mathbb{H})$. Then $pq\subseteq\mathrm{O}_\vartheta(\mathbb{H})$.
\end{lem}
For any subsets $\mathbb{F}, \mathbb{G}$ of $\mathbb{H}$, notice that $(\mathbb{F}\mathbb{G})^*=\mathbb{G}^*\mathbb{F}^*$ by (H3). For any $\varnothing\!\neq\!\mathbb{G}\subseteq\mathbb{H}$, call $\mathbb{G}$ a closed subset of $\mathbb{H}$ if $\mathbb{G}^*\mathbb{G}\subseteq\mathbb{G}$. Notice that $\{e\}$ and $\mathbb{H}$ itself are closed subsets of $\mathbb{H}$. For any closed subset $\mathbb{G}$ of $\mathbb{H}$, notice that $e\in\mathbb{G}$, $\mathbb{G}^*=\mathbb{G}$, and $\mathbb{G}^2\subseteq\mathbb{G}$. For any $p\in\mathbb{H}$, call $p$ an involution of $\mathbb{H}$ if $p\neq e$ and $\{e, p\}$ is a closed subset of $\mathbb{H}$. Notice that $p^*\!=\!p$ for any involution $p$ of $\mathbb{H}$. The following lemma shall be necessary:
\begin{lem}\label{L;Lemma2.3}\cite[Lemma 2.1.5]{Z3}
Assume that $\mathbb{F}$ and $\mathbb{G}$ are closed subsets of $\mathbb{H}$. Then $\mathbb{F}\mathbb{G}$ is a closed subset of $\mathbb{H}$ if and only if $\mathbb{F}\mathbb{G}=\mathbb{G}\mathbb{F}$.
\end{lem}
For any sequence of closed subsets of $\mathbb{H}$, notice that the intersection of these closed subsets of $\mathbb{H}$ is also a closed subset of $\mathbb{H}$. For any $\mathbb{G}\subseteq\mathbb{H}$, let $\langle\mathbb{G}\rangle$ be the intersection of the closed subsets of $\mathbb{H}$ containing $\mathbb{G}$. For any $\mathbb{G}\subseteq\mathbb{H}$, $\langle\mathbb{G}\rangle$ is thus a closed subset of $\mathbb{H}$. For any $\mathbb{G}\subseteq\mathbb{H}$, call $\langle\mathbb{G}\rangle$ the closed subset of $\mathbb{H}$ generated by $\mathbb{G}$.
For any $p\in\mathbb{N}_0\!\setminus\!\{0\}$ and $\{q_1, q_2, \ldots, q_p\}\!\subseteq\!\mathbb{H}$, let $\langle q_1, q_2, \ldots, q_p\rangle\!=\!\langle \{q_1, q_2, \ldots, q_p\}\rangle$. So $\langle p\rangle=\{e,p\}$ for any involution $p$ of $\mathbb{H}$. The following lemmas shall be necessary:
\begin{lem}\label{L;Lemma2.4}\cite[Lemma 2.3.4 (i)]{Z3}
Assume that $\mathbb{G}\subseteq\mathbb{H}$ and $\mathbb{G}^*=\mathbb{G}$. Then $$\langle\mathbb{G}\rangle=\bigcup_{p=0}^{\infty}\mathbb{G}^p.$$
\end{lem}
\begin{lem}\label{L;Lemma2.5}\cite[Lemma 2.7]{J}
Assume that $p\in\mathbb{N}_0\setminus\{0\}$ and $\{q_1, q_2, \ldots, q_p\}\!\subseteq\!\mathbb{H}$. Assume that $r\in q_1q_2\cdots q_p$ and $q_s\in\langle r\rangle$ for any $s\in[1,p]$. Then $\langle r\rangle=\langle q_1, q_2, \ldots, q_p\rangle$.
\end{lem}
For any closed subset $\mathbb{G}$ of $\mathbb{H}$, call $\mathbb{G}$ a symmetric closed subset of $\mathbb{H}$ if $p^*=p$ for any $p\in\mathbb{G}$. So $\langle p\rangle$ is a symmetric closed subset of $\mathbb{H}$ for any involution $p$ of $\mathbb{H}$. Call $\mathbb{H}$ a symmetric hypergroup if $\mathbb{H}$ itself is a symmetric closed subset of $\mathbb{H}$. For any closed subset $\mathbb{G}$ of $\mathbb{H}$, call $\mathbb{G}$ a commutative closed subset of $\mathbb{H}$ if $pq=qp$ for any $p,q\in\mathbb{G}$. Notice that each symmetric closed subset of $\mathbb{H}$ is a commutative closed subset of $\mathbb{H}$. So $\langle p\rangle$ is a commutative closed subset of $\mathbb{H}$ for any involution $p$ of $\mathbb{H}$. Call $\mathbb{H}$ a commutative hypergroup if $\mathbb{H}$ itself is a commutative closed subset of $\mathbb{H}$.

For any closed subset $\mathbb{G}$ of $\mathbb{H}$, call $\mathbb{G}$ a thin closed subset of $\mathbb{H}$ if $\mathbb{G}=\mathrm{O}_\vartheta(\mathbb{G})$. For any $\mathbb{G}\subseteq\mathbb{H}$, let $\mathbb{G}^\gamma=\{\{a\}: a\in\mathbb{G}\}$. By Lemmas \ref{L;Lemma2.1} and \ref{L;Lemma2.2}, let $\bullet$ be the binary operation from the cartesian product ${\mathrm{O}_\vartheta(\mathbb{H})}^\gamma\times {\mathrm{O}_\vartheta(\mathbb{H})}^\gamma$ to ${\mathrm{O}_\vartheta(\mathbb{H})}^\gamma$ that sends $(\{p\}, \{q\})$ to $pq$ for any $p,
q\in\mathrm{O}_\vartheta(\mathbb{H})$. For any $\mathbb{G}\subseteq\mathbb{H}$, notice that $\mathbb{G}$ is a thin closed subset of $\mathbb{H}$ if and only if $\mathbb{G}^\gamma$ is a group with respect to $\bullet$ and the identity $\{e\}$. From now on, for any thin closed subset $\mathbb{G}$ of $\mathbb{H}$, let $\mathbb{G}^\gamma$ be the group with respect to $\bullet$ and the identity $\{e\}$. For any prime $p$ and finite thin closed subset $\mathbb{G}$ of $\mathbb{H}$, call the $p$-rank of $\mathbb{G}^\gamma$ the $p$-rank of $\mathbb{G}$. For any closed subset $\mathbb{G}$ of $\mathbb{H}$, $\mathrm{O}_\vartheta(\mathbb{G})$ is a finite thin closed subset of $\mathbb{H}$ if $\mathrm{O}_\vartheta(\mathbb{G})$ is a finite set (see \cite[Lemma 2.6.2]{Z3}). For any prime $p$ and closed subset $\mathbb{G}$ of $\mathbb{H}$, let $\mathrm{r}_p(\mathbb{G})$ be the $p$-rank of the finite thin closed subset $\mathrm{O}_\vartheta(\mathbb{G})$ of $\mathbb{H}$ if $\mathrm{O}_\vartheta(\mathbb{G})$ is a finite set. The proof of the following lemma is quite trivial.
\begin{lem}\label{L;Lemma2.6}
Assume that $p$ is a prime and $\mathbb{G}\subseteq\mathbb{H}$. Then $\mathbb{G}^\gamma$ is an elementary abelian $p$-group if and only if $\mathbb{G}$ is a commutative thin closed subset of $\mathbb{H}$ and $q^p=\{e\}$ for any $q\in\mathbb{G}$.
\end{lem}
For any closed subsets $\mathbb{F}, \mathbb{G}$ of $\mathbb{H}$, call $\mathbb{F}$ a normal closed subset of $\mathbb{G}$ if $\mathbb{F}\subseteq\mathbb{G}$ and $\mathbb{F}p=p\mathbb{F}$ for any $p\in\mathbb{G}$. By (H2), notice that $\{e\}$ and $\mathbb{H}$ itself are normal closed subsets of $\mathbb{H}$. For any closed subset $\mathbb{F}$ of $\mathbb{H}$ and normal closed subset $\mathbb{G}$ of $\mathbb{H}$, notice that $\mathbb{F}\mathbb{G}=\mathbb{G}\mathbb{F}$. For any closed subset $\mathbb{F}$ of $\mathbb{H}$ and normal closed subset $\mathbb{G}$ of $\mathbb{H}$, Lemma \ref{L;Lemma2.3} implies that $\mathbb{F}\mathbb{G}$ is a closed subset of $\mathbb{H}$. Notice that all closed subsets of $\mathbb{H}$ are precisely all normal closed subsets of $\mathbb{H}$
if $\mathbb{H}$ is a commutative hypergroup.

For any closed subsets $\mathbb{F}, \mathbb{G}$ of $\mathbb{H}$, call $\mathbb{F}$ a strongly normal closed subset of $\mathbb{G}$ if
$p^*\mathbb{F}p\subseteq\mathbb{F}\subseteq\mathbb{G}$ for any $p\in \mathbb{G}$. For any closed subset $\mathbb{G}$ of $\mathbb{H}$, notice that a strongly normal closed subset of $\mathbb{G}$ is a normal closed subset of $\mathbb{G}$. For any closed subset $\mathbb{G}$ of $\mathbb{H}$, notice that $\mathbb{G}$ itself is a strongly normal closed subset of $\mathbb{G}$. For any closed subset
$\mathbb{G}$ of $\mathbb{H}$ and sequence of strongly normal closed subsets of $\mathbb{G}$, notice that the intersection of these strongly normal closed subsets of $\mathbb{G}$ is also a strongly normal closed subset of $\mathbb{G}$. For any $\mathbb{G}\subseteq\mathbb{H}$, let $\mathrm{O}^\vartheta(\mathbb{G})$ be the intersection of the strongly normal closed subsets of $\langle\mathbb{G}\rangle$. For any closed subset $\mathbb{G}$ of $\mathbb{H}$, notice that $\mathrm{O}^\vartheta(\mathbb{G})$ is also a
strongly normal closed subset of $\mathbb{G}$. The following lemmas shall be necessary:
\begin{lem}\label{L;Lemma2.7}\cite[Lemma 3.3.1 (iii)]{Z3}
Assume that $\mathbb{G}$ is a closed subset of $\mathbb{H}$. Assume that $\mathbb{F}$ is a normal closed subset of $\mathbb{G}$. Then $\mathbb{F}$ is a strongly normal closed subset of $\mathbb{G}$ if and only if $\mathrm{O}^\vartheta(\mathbb{G})\subseteq\mathbb{F}$.
\end{lem}
\begin{lem}\label{L;Lemma2.8}\cite[Lemma 4.4.2]{Z3}
Assume that $\mathbb{G}$ is a closed subset of $\mathbb{H}$. Then $$\mathrm{O}^\vartheta(\mathbb{G})=\langle\{a: \exists\ p\in\mathbb{G}, a\in p^*p\}\rangle.$$
\end{lem}
For any subsets $\mathbb{F}, \mathbb{G}$ of $\mathbb{H}$ and $p\in\mathbb{H}$, let $p^\mathbb{F}=\mathbb{F}p\mathbb{F}$ and $\mathbb{G}/\!/\mathbb{F}=\{a^\mathbb{F}: a\in\mathbb{G}\}$. For any $\mathbb{G}\subseteq\mathbb{H}$ and $p\in\mathbb{H}$, notice that $p^\mathbb{G}=p\mathbb{G}$ if $p\mathbb{G}=\mathbb{G}p$ and $\mathbb{G}^2=\mathbb{G}$. For any closed subset $\mathbb{G}$ of $\mathbb{H}$ and $p, q\in\mathbb{H}$, (H3) implies that either $p^\mathbb{G}=q^\mathbb{G}$ or $p^\mathbb{G}\cap q^\mathbb{G}=\varnothing$ holds. For any $\mathbb{G}\subseteq\mathbb{H}$, let $\bullet_\mathbb{G}$ be the hypermultiplication on $\mathbb{H}/\!/\mathbb{G}$ that sends $(p^\mathbb{G}, q^\mathbb{G})$ to $\{a^\mathbb{G}: a\in p\mathbb{G}q\}$ for any $p,q\in\mathbb{H}$. For any $\mathbb{G}\subseteq\mathbb{H}$ and $p,q\in\mathbb{H}$, let $p^\mathbb{G}q^\mathbb{G}$ be the image of $(p^\mathbb{G}, q^\mathbb{G})$ under $\bullet_\mathbb{G}$. For any $\mathbb{G}\subseteq\mathbb{H}$ and $p\in\mathbb{H}$,  $(p^\mathbb{G})^*=(p^*)^\mathbb{G}$ if $\mathbb{G}^*=\mathbb{G}$. For any $\mathbb{G}^*=\mathbb{G}\subseteq\mathbb{H}$, let $\star_\mathbb{G}$ be the map from $\mathbb{H}/\!/\mathbb{G}$ to $\mathbb{H}/\!/\mathbb{G}$ that sends $p^\mathbb{G}$ to $(p^\mathbb{G})^*$ for any $p\in\mathbb{H}$. If $\mathbb{F}\subseteq\mathbb{G}\subseteq\mathbb{H}$ and $\mathbb{F}, \mathbb{G}$ are closed subsets of $\mathbb{H}$, then $\mathbb{G}/\!/\mathbb{F}$ is a hypergroup with respect to $\bullet_\mathbb{F}$, $\star_\mathbb{F}$, and the neutral element $e^\mathbb{F}$ (see \cite[Theorem 3.4.3]{Z3}). From now on, if $\mathbb{F}\subseteq\mathbb{G}\subseteq\mathbb{H}$ and $\mathbb{F}, \mathbb{G}$ are closed subsets of $\mathbb{H}$, let $\mathbb{G}/\!/\mathbb{F}$ be the hypergroup with respect to $\bullet_\mathbb{F}$, $\star_\mathbb{F}$, and the neutral element $e^\mathbb{F}$. The notation and terminology for $\mathbb{H}$ can also be used for this hypergroup. The following lemma shall be necessary:
\begin{lem}\label{L;Lemma2.9}
Assume that $\mathbb{F}$ and $\mathbb{G}$ are subsets of $\mathbb{H}$. Assume that $\mathbb{F}^2\subseteq\mathbb{F}$ and $\mathbb{G}^2\subseteq\mathbb{G}$. Assume that $\{e\}\subseteq\mathbb{E}\subseteq\mathbb{F}\cap\mathbb{G}$. Then $\mathbb{F}=\mathbb{G}$ if and only if $\mathbb{F}/\!/\mathbb{E}\ =\ \mathbb{G}/\!/\mathbb{E}$.
\end{lem}
\begin{proof}
One direction is trivial. For the other direction, assume that $\mathbb{F}/\!/\mathbb{E}=\mathbb{G}/\!/\mathbb{E}$. For any $p\in\mathbb{F}$, the above hypotheses imply that $\{p\}\subseteq
p^\mathbb{E}=q^\mathbb{E}=\mathbb{E}q\mathbb{E}\subseteq\mathbb{G}^3\subseteq\mathbb{G}$ for some $q\in\mathbb{G}$. As $p$ is arbitrarily chosen from $\mathbb{F}$, notice that $\mathbb{F}\subseteq\mathbb{G}$. Similarly, one may deduce that $\mathbb{G}\subseteq\mathbb{F}$. The desired lemma follows from the above discussion.
\end{proof}
For any $\mathbb{G}\subseteq\mathbb{H}$, let $\mathrm{Z}(\mathbb{G})=\{a: a\in\mathrm{O}_\vartheta(\mathbb{G}), ab=ba\ \forall \ b\in\mathbb{G}\}$ and $\mathrm{Z}_0(\mathbb{G})=\{e\}$. For any finite closed subset $\mathbb{G}$ of $\mathbb{H}$ and $p\in\mathbb{N}_0$, there is a uniquely defined closed subset $\mathrm{Z}_{p+1}(\mathbb{G})$ of $\mathbb{G}$ inductively satisfying the conditions $\mathrm{Z}_p(\mathbb{G})\subseteq\mathrm{Z}_{p+1}(\mathbb{G})$ and $\mathrm{Z}_{p+1}(\mathbb{G})/\!/\mathrm{Z}_p(\mathbb{G})\!\!=\!\!\{a^{\mathrm{Z}_p(\mathbb{G})}\!:\!a\!\in\!\mathbb{G},
a^*\mathrm{Z}_p(\mathbb{G})a\!\subseteq\!\mathrm{Z}_p(\mathbb{G}), a^{\mathrm{Z}_p(\mathbb{G})}b^{\mathrm{Z}_p(\mathbb{G})}\!=\!b^{\mathrm{Z}_p(\mathbb{G})}a^{\mathrm{Z}_p(\mathbb{G})}\ \forall\ b\!\in\!\mathbb{G}\}$ (see \cite[Lemma 3.5]{LWZ}). In particular, for any finite closed subset $\mathbb{G}$ of $\mathbb{H}$, (H2) implies that $\mathrm{Z}_1(\mathbb{G})=\mathrm{Z}(\mathbb{G})$. For any finite closed subset $\mathbb{G}$ of $\mathbb{H}$, call $\mathbb{G}$ a nilpotent closed subset of $\mathbb{H}$ if $\mathbb{G}=\mathrm{Z}_p(\mathbb{G})$ for some $p\in\mathbb{N}_0$. The following lemma shall be necessary:
\begin{lem}\label{L;Lemma2.10}\cite[Theorem 1.1]{LWZ}
Assume that $\mathbb{G}$ is a nilpotent closed subset of $\mathbb{H}$ and $\mathbb{F}$ \!is a closed subset of $\mathbb{H}$. Then $\mathbb{F}\!\subseteq\!\mathbb{G}$ only if $\mathbb{F}$ \!is a nilpotent closed subset of $\mathbb{H}$.
\end{lem}
\subsection{Elementary abelian 3-hypergroups}
Let $p\in\mathbb{N}_0\setminus\{0\}$ and $\mathbb{G}_1, \mathbb{G}_2, \ldots, \mathbb{G}_p$ be normal closed subsets of $\mathbb{H}$. In particular, $\mathbb{G}_q\mathbb{G}_r=\mathbb{G}_r\mathbb{G}_q$ for any $q, r\in[1,p]$. Let
\[\widehat{\mathbb{G}_q}=\begin{cases}
\{e\}, &\ \text{if $p=1$},\\
\prod\limits_{\substack{r=1\\
                  r\neq q\\
                  }}^{p}\mathbb{G}_r, &\ \text{if $p>1$}
\end{cases}\]
for any $q\in [1, p]$. Lemma \ref{L;Lemma2.3} implies that $\widehat{\mathbb{G}_1}, \widehat{\mathbb{G}_2}, \ldots, \widehat{\mathbb{G}_p}$ are closed subsets of $\mathbb{H}$. Call $\mathbb{H}$ the direct product of $\mathbb{G}_1, \mathbb{G}_2, \ldots, \mathbb{G}_p$ if $\mathbb{H}=\mathbb{G}_q\widehat{\mathbb{G}_q}$ and $\mathbb{G}_q\cap\widehat{\mathbb{G}_q}=\{e\}$ for any $q\in[1,p]$. If $\mathbb{H}$ is the direct product of $\mathbb{G}_1, \mathbb{G}_2, \ldots, \mathbb{G}_p$, then the structure of $\mathbb{H}$ is independent of the order of $\mathbb{G}_1, \mathbb{G}_2, \ldots, \!\mathbb{G}_p$. The following lemmas shall be necessary:
\begin{lem}\label{L;Lemma2.11}\cite[Lemma 3.1.9]{Z3}
Assume that $p\in\mathbb{N}_0\setminus\{0\}$ and $\mathbb{G}_1, \mathbb{G}_2, \ldots, \mathbb{G}_p$ are normal closed subsets of $\mathbb{H}$. Assume that $\mathbb{H}$ is the direct product of $\mathbb{G}_1, \mathbb{G}_2, \ldots, \mathbb{G}_p$, $q, r\in [1,p]$, $q\neq r$, $s\in\mathbb{G}_q$, and $t\in\mathbb{G}_r$. Then $st=ts$. In particular, $\mathbb{G}_1, \mathbb{G}_2,\ldots, \mathbb{G}_p$ are commutative closed subsets of $\mathbb{H}$ if and only if $\mathbb{H}$ is a commutative hypergroup.
\end{lem}
\begin{lem}\label{L;Lemma2.12}\cite[Theorem 2.5.1]{Z1}
Assume that $p\in\mathbb{N}_0\setminus\{0\}$ and $\mathbb{G}_1, \mathbb{G}_2, \ldots, \mathbb{G}_p$ are normal closed subsets of $\mathbb{H}$. Assume that $\mathbb{H}$ is the direct product of $\mathbb{G}_1, \mathbb{G}_2, \ldots, \mathbb{G}_p$ and  $q\in\mathbb{H}$. Then $q\in r_1r_2\cdots r_p$ and $r_s$ is a unique element in $\mathbb{G}_s$ for any $s\in [1, p]$.
\end{lem}
\begin{lem}\label{L;Lemma2.13}
Assume that $p\in\mathbb{N}_0\setminus\{0\}$ and $\mathbb{G}_1, \mathbb{G}_2, \ldots, \mathbb{G}_p$ are normal closed subsets of $\mathbb{H}$. Assume that $\mathbb{H}$ is the direct product of $\mathbb{G}_1, \mathbb{G}_2, \ldots, \mathbb{G}_p$, $q, r\in[1, p]$, and $q\neq r$. Then
$\mathrm{O}^\vartheta(\mathbb{G}_q)\mathrm{O}^\vartheta(\mathbb{G}_r)\!=\!\mathrm{O}^\vartheta(\mathbb{G}_r)\mathrm{O}^\vartheta(\mathbb{G}_q)$. Moreover, $\mathrm{O}^\vartheta(\mathbb{H})\!=\!\prod_{s=1}^p\!\mathrm{O}^\vartheta(\mathbb{G}_s)$.
\end{lem}
\begin{proof}
The first equation follows from Lemma \ref{L;Lemma2.11}. For the remaining equation, notice that $\prod_{s=1}^p\mathrm{O}^\vartheta(\mathbb{G}_s)\subseteq\mathrm{O}^\vartheta(\mathbb{H})$ by Lemmas \ref{L;Lemma2.8} and \ref{L;Lemma2.4}. Assume that $t\in\mathbb{H}$. Lemma \ref{L;Lemma2.12} implies that $t\in u_1u_2\cdots u_p$ and $u_v\in\mathbb{G}_v$ for any $v\in[1,p]$. Notice that
$t^*(\prod_{s=1}^p\!\mathrm{O}^\vartheta(\mathbb{G}_s))t\!\subseteq\!\prod_{s=1}^p(u_s^*\mathrm{O}^\vartheta(\mathbb{G}_s)u_s)\!\subseteq\!
\prod_{s=1}^p\mathrm{O}^\vartheta(\mathbb{G}_s)$ by Lemma \ref{L;Lemma2.11}. As $t$ is arbitrarily chosen from $\mathbb{H}$, Lemmas \ref{L;Lemma2.3} and \ref{L;Lemma2.7} imply that $\prod_{s=1}^p\!\mathrm{O}^\vartheta(\mathbb{G}_s)$ is a strongly normal closed subset of $\mathbb{H}$ and $\mathrm{O}^\vartheta(\mathbb{H})\!\subseteq\!\prod_{s=1}^p\!\!\mathrm{O}^\vartheta(\mathbb{G}_s)$. The desired lemma follows.
\end{proof}
Let $\mathbb{H}$ be the direct product of $\mathbb{G}_1, \mathbb{G}_2, \ldots, \mathbb{G}_p$. For any $q\in\mathbb{H}$, call the unique subset $\{r_1, r_2, \ldots, r_p\}\setminus\{e\}$ of $\mathbb{H}$ in Lemma \ref{L;Lemma2.12} the support of $q$. For any $q\in\mathbb{H}$, Lemma \ref{L;Lemma2.12} and (H2) imply that $q=e$ if and only if the support of $q$ is the empty set. For any $q, r\in\mathbb{H}$, let $q\preceq r$ if the support of $q$ is a subset of the support of $r$. Notice that $\preceq$ is a preorder on $\mathbb{H}$. For any $q\in\mathbb{H}$, let $\mathrm{s}(q)$ be the number of all thick elements of $\mathbb{H}$ in the support of $q$. For any $\varnothing\neq\mathbb{F}\subseteq\mathbb{H}$, let $\mathrm{s}(\mathbb{F})=\max\{\mathrm{s}(a): a\in\mathbb{F}\}$.

For any $\mathbb{F}\subseteq\bigcup_{q=1}^p\mathbb{G}_q$ and $r\in\mathbb{H}$, call the intersection of $\mathbb{F}$ and the support of $r$ the $\mathbb{F}$-support of $r$. Notice that the $(\bigcup_{q=1}^p\mathbb{G}_q)$-support of $r$ is the support of $r$ for any $r\in\mathbb{H}$. For any $q, r\in\mathbb{H}$, let $q\sim r$ if, for any $s\in[1,p]$, the closed subset of $\mathbb{H}$ generated by the $\mathbb{G}_s$-support of $q$ is the closed subset of $\mathbb{H}$ generated by the $\mathbb{G}_s$-support of $r$. Notice that $\sim$ is an equivalence relation on $\mathbb{H}$. For any $q\in\mathbb{H}$, let $\mathbb{C}(q)$ be the $\sim$-equivalence class of $\mathbb{H}$ containing $q$. For any $\mathbb{F}\subseteq\bigcup_{q=1}^p\mathbb{G}_q$ and $r\in\mathbb{H}$, call $r$ an external $\mathbb{F}$-element of $\mathbb{H}$ if the support of $r$ is the $\mathbb{F}$-support of $r$. For any $\mathbb{E}\subseteq\bigcup_{q=1}^p\mathbb{G}_q$ and $\mathbb{F}\subseteq\mathbb{H}$, let $\mathrm{E}_\mathbb{E}(\mathbb{F})$ be the set of the external $\mathbb{E}$-elements of $\mathbb{H}$ in $\mathbb{F}$. Notice that $e\in\mathrm{E}_\mathbb{F}(\mathbb{H})$ for any $\mathbb{F}\!\subseteq\!\bigcup_{q=1}^p\!\mathbb{G}_q$. The following lemma shall be necessary:
\begin{lem}\label{L;Lemma2.14}
Assume that $p\in\mathbb{N}_0\setminus\{0\}$ and $\mathbb{G}_1, \mathbb{G}_2, \ldots, \mathbb{G}_p$ are normal closed subsets of $\mathbb{H}$. Assume that $\mathbb{H}$ is the direct product of $\mathbb{G}_1, \mathbb{G}_2, \ldots, \mathbb{G}_p$. Assume that
$\mathbb{F}$ is a closed subset of $\mathbb{H}$. Assume that $\mathbb{E}\subseteq\bigcup_{q=1}^p\ \mathbb{G}_q$ and $\{\mathbb{E}\cap\mathbb{G}_a:\ a\in[1,p]\}$ is a set whose elements are closed subsets of $\mathbb{H}$. \!Then $\mathrm{E}_\mathbb{E}(\mathbb{F})$ is also a closed subset of $\mathbb{H}$.
\end{lem}
\begin{proof}
If $r, s\in[1,p]$ and $r\neq s$, then $\mathbb{E}=\bigcup_{q=1}^p(\mathbb{E}\cap\mathbb{G}_q)$ and $\mathbb{E}\cap\mathbb{G}_r\cap\mathbb{G}_s=\{e\}$. Notice that
$\{e\}\subseteq\mathrm{E}_\mathbb{E}(\mathbb{F})^*=\mathrm{E}_\mathbb{E}(\mathbb{F})$ and
$\mathrm{E}_\mathbb{E}(\mathbb{F})^2\subseteq\mathrm{E}_\mathbb{E}(\mathbb{F})$ by the combination of the above hypotheses,
(H2), Lemmas \ref{L;Lemma2.12}, and \ref{L;Lemma2.11}. The desired lemma follows.
\end{proof}
For any $q\in\mathbb{H}$, call the unique subset $r_1r_2\cdots r_p$ of $\mathbb{H}$ in Lemma \ref{L;Lemma2.12} the cover of $q$.
For any $q\in\mathbb{H}$, the combination of Lemmas \ref{L;Lemma2.12}, \ref{L;Lemma2.11}, and (H2) implies that the cover of $q$ and the support of $q$ are mutually determined. For any $q\in\mathbb{H}$, call $q$ a constrained element of $\mathbb{H}$ if the cover of $q$ is $\{q\}$. By Lemma \ref{L;Lemma2.12} and (H2), notice that $e$ is a constrained element of $\mathbb{H}$. Call $\mathbb{H}$ the constrained direct product of $\mathbb{G}_1, \mathbb{G}_2, \ldots, \mathbb{G}_p$ if all elements in $\mathbb{H}$ are precisely all constrained elements of $\mathbb{H}$. So $\mathbb{H}$ is the  constrained direct product of $\mathbb{G}_1, \mathbb{G}_2, \ldots, \mathbb{G}_p$ if and only if $\preceq$ is a partial order on $\mathbb{H}$. For the case that $\mathbb{H}$ is the constrained direct product of $\mathbb{G}_1, \mathbb{G}_2, \ldots, \mathbb{G}_p$, Lemma \ref{L;Lemma2.11} directly implies that $\mathbb{G}_1, \mathbb{G}_2, \ldots, \mathbb{G}_p$ are symmetric closed subsets of $\mathbb{H}$ if and only if $\mathbb{H}$ is a symmetric hypergroup. The following lemma shall be necessary:
\begin{lem}\label{L;Lemma2.15}
Assume that $p\in\mathbb{N}_0\setminus\{0\}$ and $\mathbb{G}_1, \mathbb{G}_2, \ldots, \mathbb{G}_p$ are normal closed subsets of $\mathbb{H}$. Assume that $\mathbb{H}$ is the direct product of $\mathbb{G}_1, \mathbb{G}_2, \ldots, \mathbb{G}_p$, $q, r\in[1,p]$, and
$q\neq r$. Then
$\mathrm{O}_\vartheta(\mathbb{G}_q)\mathrm{O}_\vartheta(\mathbb{G}_r)=\mathrm{O}_\vartheta(\mathbb{G}_r)\mathrm{O}_\vartheta(\mathbb{G}_q)$.
Moreover, assume that each element in $\mathrm{O}_\vartheta(\mathbb{H})$ is also a constrained element of $\mathbb{H}$. Then $\mathrm{O}_\vartheta(\mathbb{H})=\prod_{s=1}^p\mathrm{O}_\vartheta(\mathbb{G}_s)$.
\end{lem}
\begin{proof}
The first equation follows from Lemma \ref{L;Lemma2.11}. For the remaining equation, notice that $\prod_{s=1}^p\mathrm{O}_\vartheta(\mathbb{G}_s)\subseteq\mathrm{O}_\vartheta(\mathbb{H})$ by Lemma \ref{L;Lemma2.2}. Assume that $t\in\mathrm{O}_\vartheta(\mathbb{H})$. The above hypotheses and Lemma \ref{L;Lemma2.12} imply that $\{t\}=u_1u_2\cdots u_p$ and $u_v\in\mathbb{G}_v$ for any $v\in[1,p]$. Then $\{e\}=t^*t=(u_1u_2\cdots u_p)^*(u_1u_2\cdots u_p)=(u_1^*u_1)(u_2^*u_2)\cdots (u_p^*u_p)$ by Lemma \ref{L;Lemma2.11}. Therefore $u_v\in\mathrm{O}_\vartheta(\mathbb{G}_v)$ for any $v\in[1,p]$. As $t$ is arbitrarily chosen from $\mathrm{O}_\vartheta(\mathbb{H})$, notice that $\mathrm{O}_\vartheta(\mathbb{H})\subseteq\prod_{s=1}^p\mathrm{O}_\vartheta(\mathbb{G}_s)$. The desired lemma follows.
\end{proof}
Let $\mathbb{G}_1, \mathbb{G}_2, \ldots, \mathbb{G}_p$ be finite normal closed subsets of $\mathbb{H}$ and $\mathbb{H}$ be the constrained direct product of $\mathbb{G}_1, \mathbb{G}_2,\ldots, \mathbb{G}_p$. Lemma \ref{L;Lemma2.12} implies that $\mathbb{H}$ is a finite hypergroup. In particular, for any closed subset $\mathbb{G}$ of $\mathbb{H}$, $\mathrm{O}_\vartheta(\mathbb{G})$ is a finite thin closed subset of $\mathbb{H}$. For any $q\in\mathbb{N}_0\setminus\{0\}$, Lemma \ref{L;Lemma2.12} implies that $\mathbb{H}$ is a hypergroup of $q^p$ elements if $\mathbb{G}_1, \mathbb{G}_2, \ldots, \mathbb{G}_p$ are sets of $q$ elements. Call $\mathbb{H}$ an elementary abelian 2-hypergroup if $\mathbb{G}_1, \mathbb{G}_2, \ldots, \mathbb{G}_p$ are sets of two elements (see \cite{J}). The structure of an elementary abelian $2$-hypergroup was studied in \cite{J}. In particular, $\mathbb{H}$ is an elementary abelian 2-hypergroup only if $\mathbb{H}$ is a finite commutative hypergroup with the partial order $\preceq$.

Following the above definition of an elementary abelian 2-hypergroup, call $\mathbb{H}$ an elementary abelian 3-hypergroup if $\mathbb{G}_1, \mathbb{G}_2, \ldots, \mathbb{G}_p$ are sets of three elements. Let $\mathbb{H}$ be an elementary abelian 3-hypergroup. The structure of $\mathbb{H}$ is more complicated than the structure of an elementary abelian 2-hypergroup.
In particular, there are precisely ten isomorphic classes for any $\mathbb{F}\in\{\mathbb{G}_a:\  a\in[1,p]\}$
(see \cite[Section 7.1]{Z3}). For any $\mathbb{F}\in\{\mathbb{G}_a:  a\in[1,p]\}$, the representatives of these ten isomorphic classes of $\mathbb{F}$ are described with the isomorphic types $\mathrm{H}_{3,1}, \mathrm{H}_{3,2},\ldots, \mathrm{H}_{3,10}$ (see \cite[Section 7.1]{Z3}).

For any $\mathbb{F}\!\in\!\{\mathbb{G}_a: a\in[1,p]\}$, call $\mathbb{F}$ a closed subset of $\mathbb{H}$ of isomorphic type $\mathrm{H}_{3,1}$ if $\mathbb{F}=\{e, q, q^*\}$ and the hypermultiplication table of $\mathbb{F}$ with respect to $\circ$ is as follows:
\begin{equation}\label{Table;1}
\begin{array}{c|ccc}
\mathbb{\circ} & e & q & q^* \\ \hline
e & \{e\} & \{q\} & \{q^*\}\\
q & \{q\} & \{q^*\} &\{e\}\\
q^* & \{q^*\} & \{e\} & \{q\}\\
\end{array}
.
\end{equation}
If $\mathbb{F}\in\{\mathbb{G}_a: a\in[1,p]\}$ and $\mathbb{F}$ is a closed subset of $\mathbb{H}$ of isomorphic type $\mathrm{H}_{3,1}$, Table \eqref{Table;1} obviously implies that $\{e\}$ and $\mathbb{F}$ itself are the unique closed subsets of $\mathbb{H}$ in $\mathbb{F}$.

For any $\mathbb{F}\!\in\!\{\mathbb{G}_a: a\in[1,p]\}$, call $\mathbb{F}$ a closed subset of $\mathbb{H}$ of isomorphic type $\mathrm{H}_{3,2}$ if $\mathbb{F}=\{e, q, q^*\}$ and the hypermultiplication table of $\mathbb{F}$ with respect to $\circ$ is as follows:
\begin{equation}\label{Table;2}
\begin{array}{c|ccc}
\mathbb{\circ} & e & q & q^* \\ \hline
e & \{e\} & \{q\} & \{q^*\} \\
q & \{q\} & \{q\} &\mathbb{F}\\
q^* & \{q^*\} & \mathbb{F} & \{q^*\}\\
\end{array}
.
\end{equation}
If $\mathbb{F}\in\{\mathbb{G}_a: a\in[1,p]\}$ and $\mathbb{F}$ is a closed subset of $\mathbb{H}$ of isomorphic type $\mathrm{H}_{3,2}$, Table \eqref{Table;2} obviously implies that $\{e\}$ and $\mathbb{F}$ itself are the unique closed subsets of $\mathbb{H}$ in $\mathbb{F}$.

For any $\mathbb{F}\!\in\!\{\mathbb{G}_a: a\in[1,p]\}$, call $\mathbb{F}$ a closed subset of $\mathbb{H}$ of  isomorphic type $\mathrm{H}_{3,3}$ if $\mathbb{F}=\{e, q, q^*\}$ and the hypermultiplication table of $\mathbb{F}$ with respect to $\circ$ is as follows:
\begin{equation}\label{Table;3}
\begin{array}{c|ccc}
\mathbb{\circ} & e & q & q^* \\ \hline
e & \{e\} & \{q\} & \{q^*\} \\
q & \{q\} & \{q, q^*\} &\mathbb{F}\\
q^* & \{q^*\} & \mathbb{F} & \{q, q^*\}\\
\end{array}
.
\end{equation}
If $\mathbb{F}\in\{\mathbb{G}_a:  a\in[1,p]\}$ and $\mathbb{F}$ is a closed subset of $\mathbb{H}$ of isomorphic type $\mathrm{H}_{3,3}$, Table \eqref{Table;3} obviously implies that $\{e\}$ and $\mathbb{F}$ itself are the unique closed subsets of $\mathbb{H}$ in $\mathbb{F}$.

For any $\mathbb{F}\in\{\mathbb{G}_a: a\in[1,p]\}$, call $\mathbb{F}$ a closed subset of $\mathbb{H}$ of isomorphic type $\mathrm{H}_{3,4}$ if $\mathbb{F}=\{e, q, r\}$ and the hypermultiplication table of $\mathbb{F}$ with respect to $\circ$ is as follows:
\begin{equation}\label{Table;4}
\begin{array}{c|ccc}
\mathbb{\circ} & e & q & r \\ \hline
e & \{e\} & \{q\} & \{r\} \\
q & \{q\} & \{e, r\} & \{q, r\}\\
r & \{r\} & \{q, r\} & \{e, q\}\\
\end{array}
.
\end{equation}
If $\mathbb{F}\in\{\mathbb{G}_a: a\in[1,p]\}$ and $\mathbb{F}$ is a closed subset of $\mathbb{H}$ of isomorphic type $\mathrm{H}_{3,4}$, Table \eqref{Table;4} obviously implies that $\{e\}$ and $\mathbb{F}$ itself are the unique closed subsets of $\mathbb{H}$ in $\mathbb{F}$.

For any $\mathbb{F}\in\{\mathbb{G}_a: a\in[1,p]\}$, call $\mathbb{F}$ a closed subset of $\mathbb{H}$ of isomorphic type $\mathrm{H}_{3,5}$ if $\mathbb{F}=\{e, q, r\}$ and the hypermultiplication table of $\mathbb{F}$ with respect to $\circ$ is as follows:
\begin{equation}\label{Table;5}
\begin{array}{c|ccc}
\mathbb{\circ} & e & q & r \\ \hline
e & \{e\} & \{q\} & \{r\} \\
q & \{q\} & \{e, r\} & \{q, r\}\\
r & \{r\} & \{q, r\} & \mathbb{F}\\
\end{array}
.
\end{equation}
If $\mathbb{F}\in\{\mathbb{G}_a: a\in[1,p]\}$ and $\mathbb{F}$ is a closed subset of $\mathbb{H}$ of isomorphic type $\mathrm{H}_{3,5}$, Table \eqref{Table;5} obviously implies that $\{e\}$ and $\mathbb{F}$ itself are the unique closed subsets of $\mathbb{H}$ in $\mathbb{F}$.

For any $\mathbb{F}\in\{\mathbb{G}_a: a\in[1,p]\}$, call $\mathbb{F}$ a closed subset of $\mathbb{H}$ of isomorphic type $\mathrm{H}_{3,6}$ if $\mathbb{F}=\{e, q, r\}$ and the hypermultiplication table of $\mathbb{F}$ with respect to $\circ$ is as follows:
\begin{equation}\label{Table;6}
\begin{array}{c|ccc}
\mathbb{\circ} & e & q & r \\ \hline
e & \{e\} & \{q\} & \{r\} \\
q & \{q\} & \mathbb{F} & \{q, r\}\\
r & \{r\} & \{q, r\} & \mathbb{F}\\
\end{array}
.
\end{equation}
If $\mathbb{F}\in\{\mathbb{G}_a: a\in[1,p]\}$ and $\mathbb{F}$ is a closed subset of $\mathbb{H}$ of isomorphic type $\mathrm{H}_{3,6}$, Table \eqref{Table;6} obviously implies that $\{e\}$ and $\mathbb{F}$ itself are the unique closed subsets of $\mathbb{H}$ in $\mathbb{F}$.

For any $\mathbb{F}\in\{\mathbb{G}_a: a\in[1,p]\}$, call $\mathbb{F}$ a closed subset of $\mathbb{H}$ of isomorphic type $\mathrm{H}_{3,7}$ if $\mathbb{F}\!=\!\{e, q, r\}$ and the hypermultiplication table of $\mathbb{F}$ with respect to $\circ$ is as follows:
\begin{equation}\label{Table;7}
\begin{array}{c|ccc}
\mathbb{\circ} & e & q & r \\ \hline
e & \{e\} & \{q\} & \{r\} \\
q & \{q\} & \{e\} & \{r\}  \\
r & \{r\} & \{r\} & \{e, q\}\\
\end{array}
.
\end{equation}
If $\mathbb{F}\in\{\mathbb{G}_a: a\in[1,p]\}$ and $\mathbb{F}$ is a closed subset of $\mathbb{H}$ of isomorphic type $\mathrm{H}_{3,7}$, Table \eqref{Table;7} obviously implies that $\{e\}, \langle q\rangle, \mathbb{F}$ itself are the unique closed subsets of $\mathbb{H}$ in $\mathbb{F}$.

For any $\mathbb{F}\in\{\mathbb{G}_a: a\in[1,p]\}$, call $\mathbb{F}$ a closed subset of $\mathbb{H}$ of isomorphic type $\mathrm{H}_{3,8}$ if $\mathbb{F}=\{e, q, r\}$ and the hypermultiplication table of $\mathbb{F}$ with respect to $\circ$ is as follows:
\begin{equation}\label{Table;8}
\begin{array}{c|ccc}
\mathbb{\circ} & e & q & r \\ \hline
e & \{e\} & \{q\} & \{r\} \\
q & \{q\} & \{e\} & \{r\}  \\
r & \{r\} & \{r\} & \mathbb{F}\\
\end{array}
.
\end{equation}
If $\mathbb{F}\in\{\mathbb{G}_a: a\in[1,p]\}$ and $\mathbb{F}$ is a closed subset of $\mathbb{H}$ of isomorphic type $\mathrm{H}_{3,8}$, Table \eqref{Table;8} obviously implies that $\{e\}, \langle q\rangle, \mathbb{F}$ itself are the unique closed subsets of $\mathbb{H}$ in $\mathbb{F}$.

For any $\mathbb{F}\in\{\mathbb{G}_a: a\in[1,p]\}$, call $\mathbb{F}$ a closed subset of $\mathbb{H}$ of isomorphic type $\mathrm{H}_{3,9}$ if $\mathbb{F}=\{e, q, r\}$ and the hypermultiplication table of $\mathbb{F}$ with respect to $\circ$ is as follows:
\begin{equation}\label{Table;9}
\begin{array}{c|ccc}
\mathbb{\circ} & e & q & r \\ \hline
e & \{e\} & \{q\} & \{r\} \\
q & \{q\} & \{e, q\} & \{r\}\\
r & \{r\} & \{r\} & \{e, q\}\\
\end{array}
.
\end{equation}
If $\mathbb{F}\in\{\mathbb{G}_a: a\in[1,p]\}$ and $\mathbb{F}$ is a closed subset of $\mathbb{H}$ of isomorphic type $\mathrm{H}_{3,9}$, Table \eqref{Table;9} obviously implies that $\{e\}, \langle q\rangle, \mathbb{F}$ itself are the unique closed subsets of $\mathbb{H}$ in $\mathbb{F}$.

For any $\mathbb{F}\in\{\mathbb{G}_a: a\in[1,p]\}$, call $\mathbb{F}$ a closed subset of $\mathbb{H}$ of isomorphic type $\mathrm{H}_{3,10}$ if $\mathbb{F}=\{e, q, r\}$ and the hypermultiplication table of $\mathbb{F}$ with respect to $\circ$ is as follows:
\begin{equation}\label{Table;10}
\begin{array}{c|ccc}
\mathbb{\circ} & e & q & r \\ \hline
e & \{e\} & \{q\} & \{r\} \\
q & \{q\} & \{e, q\} & \{r\}  \\
r & \{r\} & \{r\} & \mathbb{F}\\
\end{array}
.
\end{equation}
If $\mathbb{F}\in\{\mathbb{G}_1, \mathbb{G}_2, \ldots, \mathbb{G}_p\}$ and $\mathbb{F}$ is a closed subset of $\mathbb{H}$ of isomorphic type $\mathrm{H}_{3,10}$, Table \eqref{Table;10} obviously implies that $\{e\}\!, \!\langle q\rangle\!, \mathbb{F}$ itself are the unique closed subsets of $\mathbb{H}$ in $\mathbb{F}$.

For any $\mathbb{F}\in\{\mathbb{G}_a: a\in[1,p]\}$ and $q\in[1,10]$, let $\mathrm{t}(\mathbb{F})=\mathrm{H}_{3, q}$ if $\mathbb{F}$ is a closed subset of $\mathbb{H}$ of isomorphic type $\mathrm{H}_{3,q}$. For any $q\in[1,10]$, let $p_q$ be the number of all elements in $\{a: a\in[1,p], \mathrm{t}(\mathbb{G}_a)=\mathrm{H}_{3,q}\}$. For any $q\in[1,10]$, let $p(q)$ be the sum of $p_1, p_2,\ldots, p_q$.
For the sake of completeness, let $p(0)=0$. Notice that $p(1)=p_1$, $p(q)\in[0,p]$, and $p(10)=p$ for any $q\in[1,10]$. If $\mathbb{F}\in\{\mathbb{G}_a: a\in[1,p]\}$, $q\in[1,10]$, and $\mathrm{t}(\mathbb{F})=\mathrm{H}_{3,q}$, then the combination of Tables \eqref{Table;1}, \eqref{Table;2}, \eqref{Table;3}, \eqref{Table;4}, \eqref{Table;5}, \eqref{Table;6}, \eqref{Table;7}, \eqref{Table;8}, \eqref{Table;9}, and \eqref{Table;10} implies that $\mathbb{F}$ is a symmetric closed subset of $\mathbb{H}$ if and only if $q\in[4,10]$. If $\mathbb{F}\in\{\mathbb{G}_a: a\in[1,p]\}$, $q\in[1,10]$, and $\mathrm{t}(\mathbb{F})=\mathrm{H}_{3,q}$, then the combination of Tables \eqref{Table;1}, \eqref{Table;2}, \eqref{Table;3}, \eqref{Table;4}, \eqref{Table;5}, \eqref{Table;6}, \eqref{Table;7}, \eqref{Table;8}, \eqref{Table;9}, and \eqref{Table;10} implies that $\mathbb{F}$ is a commutative closed subset of $\mathbb{H}$. In particular, Lemma \ref{L;Lemma2.11} implies that $\mathbb{H}$ is a finite commutative hypergroup with the partial order $\preceq$. In the presentation of the following sections, we shall quote this fact without citation.

For any $q\in[1,10]$ and $\{r_1, r_2, \ldots, r_q\}\subseteq[1,10]$, let $\mathbb{G}_{\{r_1, r_2, \ldots, r_q\}}$ be the union of the elements in $\{\mathbb{G}_a: a\in[1,p], \exists\ b\in[1,q], \mathrm{t}(\mathbb{G}_a)=\mathrm{H}_{3, r_b}\}$. For the sake of completeness, let $\mathbb{G}_\varnothing=\{e\}$. For any $q\in[1,10]$ and $\{r_1, r_2, \ldots, r_q \}\subseteq[1,10]$, notice that $\mathbb{G}_{\{r_1, r_2, \ldots, r_q\}}=\bigcup_{s=1}^q\mathbb{G}_{\{r_s\}}$. In particular, $\mathbb{G}_{[1,10]}=\bigcup_{q=1}^p\mathbb{G}_q$. For any $q\in[1,10]$ and $\{r_1, r_2, \ldots, r_q\}\subseteq[1,10]$, notice that $\mathbb{G}_{\{r_s\}}\cap\mathbb{G}_{\{r_t\}}=\{e\}$ if $s, t\in[1,q]$ and $s\neq t$. For any $q\!\in\![1,10]$, $\{r_1, r_2, \ldots, r_q\}\subseteq[1,10]$, and $s\in[1,p]$, notice that $\mathbb{G}_{\{r_1, r_2, \ldots, r_q\}}\cap\mathbb{G}_s$ is a closed subset of $\mathbb{H}$. If $q\in[1,10]$, $\{r_1, r_2, \ldots, r_q\}\subseteq[1,10]$, $\mathbb{D}=\mathbb{G}_{[1,10]\setminus\{r_1, r_2, \ldots, r_q\}}$, and $\mathbb{E}=\mathbb{G}_{\{r_1, r_2, \ldots, r_q\}}$, let $\mathrm{E}^{r_1,r_2,\ldots,r_q}(\mathbb{F})=\mathrm{E}_\mathbb{D}(\mathbb{F})$ and $\mathrm{E}_{r_1, r_2,\ldots, r_q}(\mathbb{F})=\mathrm{E}_\mathbb{E}(\mathbb{F})$ for any $\mathbb{F}\subseteq\mathbb{H}$. For any $q\in[1,10]$, $\{r_1, r_2, \ldots, r_q \}\subseteq[1,10]$, and closed subset $\mathbb{F}$ of $\mathbb{H}$, Lemma \ref{L;Lemma2.14} implies that both $\mathrm{E}^{r_1, r_2,\ldots,r_q}\!(\mathbb{F})$ and $\mathrm{E}_{r_1, r_2,\ldots, r_q}\!(\mathbb{F})$ are closed subsets of $\mathbb{H}$.

For any $q\in[1,10]$, $\{r_1, r_2, \ldots, r_q \}\subseteq[1,10]$, and $s\in\mathbb{H}$, let $\mathbb{S}_{r_1, r_2,\ldots, r_q}(s)$
be the $\mathbb{G}_{\{r_1, r_2, \ldots, r_q\}}$-support of $s$. For any $q\in[1,10]$, $\{r_1, r_2, \ldots, r_q \}\subseteq[1,10]$, $s\in\mathbb{H}$, and $\mathbb{F}\subseteq\mathbb{H}$, let $\mathbb{T}_{r_1, r_2,\ldots, r_q}(s)=\{a:a\in[1,p],\mathbb{G}_a\cap(\mathbb{S}_{r_1, r_2,\ldots, r_q}(s)\setminus\mathrm{O}_\vartheta(\mathbb{H}))\neq\varnothing\}$,
$\mathbb{F}_{r_1, r_2,\ldots, r_q,\cup}\!=\!\{a\!:\!\exists \ b\!\in\!\mathbb{F}, \exists\ c\!\in\!\mathbb{T}_{r_1, r_2,\ldots, r_q}(b), a\!\in\!\mathbb{G}_c\setminus\{e\}\}, \mathbb{F}_{r_1,r_2,\ldots, r_q,+}=\langle\mathbb{F}_{r_1, r_2,\ldots, r_q,\cup}\rangle$, and $\mathbb{F}_{r_1,r_2,\ldots, r_q,-}$ be the set of the elements in $\mathbb{F}$ with the empty $\mathbb{F}_{r_1, r_2,\ldots, r_q,\cup}$-supports.

We conclude this section by simplifying the presentation of the following sections.

From now on, let $\mathbb{H}$ be a fixed elementary abelian 3-hypergroup and require that
$\mathrm{t}(\mathbb{G}_1)=\mathrm{t}(\mathbb{G}_2)=\!\cdots\!=\mathrm{t}(\mathbb{G}_{p(1)})=\mathrm{H}_{3,1}$,
$\mathrm{t}(\mathbb{G}_{p(1)+1})\!=\!\mathrm{t}(\mathbb{G}_{p(1)+2})=\!\cdots\!=\mathrm{t}(\mathbb{G}_{p(2)})=\mathrm{H}_{3,2}$,
$\mathrm{t}(\mathbb{G}_{p(9)+1})=\mathrm{t}(\mathbb{G}_{p(9)+2})=\cdots=\mathrm{t}(\mathbb{G}_{p})=\mathrm{H}_{3,10}$.
In the presentation of the following sections, we shall also quote the fact that $\mathbb{H}$ is the constrained direct product of $\mathbb{G}_1, \mathbb{G}_2, \ldots, \mathbb{G}_p$ without citation. According to Tables \eqref{Table;1}, \eqref{Table;2}, and \eqref{Table;3}, let $\{e, q_{r,s}, q_{r,s}^*\}=\mathbb{G}_s$ for any $r\in[1,3]$ and $s\in[p(r-1)+1, p(r)]$. According to Tables \eqref{Table;4}, \eqref{Table;5}, and \eqref{Table;6}, let $\{e, q_{r,s,1}, q_{r,s, 2}\}=\mathbb{G}_s$, $q_{r,s,t}^*=q_{r,s,t}$, and $q_{5, u, 2}^2=\mathbb{G}_u$ for any $r\in[4,6]$, $s\in[p(r-1)+1, p(r)]$, $t\in[1,2]$, and $u\in[p(4)+1, p(5)]$. According to Tables \eqref{Table;7}, \eqref{Table;8}, \eqref{Table;9}, and \eqref{Table;10}, \!let \!$\{e, q_{r,s,1}, q_{r,s, 2}\}\!=\!\mathbb{G}_s, q_{r,s,t}^*\!=\!q_{r,s,t}$, and $q_{r,s,1}$ be an involution of $\mathbb{H}$ for any $r\in[7,10]$, $s\in[p(r-1)+1, p(r)]$, and $t\in[1,2]$. Let $\mathrm{i}_r(\mathbb{F})$ be the number of all elements in $\{q_{r,a,1}: a\in[p(r-1)+1, p(r)], q_{r,a,1}\in\mathbb{F}\}$ for any $r\in[7,10]$ and $\mathbb{F}\subseteq\mathbb{H}$. This implies that $\mathrm{i}_r(\mathbb{F})\in[0,p_r]$ for any $r\!\in\![7,10]$ and $\mathbb{F}\subseteq\mathbb{H}$.

For any $\mathbb{F}\subseteq\mathbb{H}$, let $\mathrm{I}(\mathbb{F})=\langle\{q_{a,b, 1}:a\in[7,10],b\in[p(a-1)+1, p(a)],  q_{a,b,1}\in\mathbb{F}\}\rangle$ and $\mathrm{J}(\mathbb{F})=\{\langle \mathbb{A}\rangle:\mathbb{A}\subseteq\{q_{a,b, 1}:a\in[7,10],b\in[p(a-1)+1, p(a)], q_{a,b,1}\in\mathbb{F}\}\}$. For any $\mathbb{F}\subseteq\mathbb{H}$, notice that $\mathrm{I}(\mathbb{F})$ is the unique maximal element in $\mathrm{J}(\mathbb{F})$ with respect to the set inclusion order and each element in $\mathrm{J}(\mathbb{F})$ is a symmetric closed subset of $\mathbb{H}$.
\section{Closed subset $\mathrm{E}^{7,8,9}(\mathbb{H})$ of $\mathbb{H}$}
In this section, we study the closed subset $\mathrm{E}^{7,8,9}(\mathbb{H})$ of $\mathbb{H}$. We determine all closed subsets of $\mathbb{H}$ in $\mathrm{E}^{7,8,9}(\mathbb{H})$. Moreover, we explicitly deduce the number of all closed subsets of $\mathbb{H}$ in $\mathrm{E}^{7,8,9}(\mathbb{H})$. For our purposes, we first introduce a sequence of lemmas:
\begin{lem}\label{L;Lemma3.1}
Assume that $r\in[1,10]$. Then $\mathrm{O}_\vartheta(\mathrm{E}_r(\mathbb{H}))=\mathrm{E}_r(\mathbb{H})$ if and only if $r=1$. Moreover, $\mathrm{O}_\vartheta(\mathrm{E}_r(\mathbb{H}))\neq\{e\}$ and
$\mathrm{O}_\vartheta(\mathrm{E}_r(\mathbb{H}))\neq\mathrm{E}_r(\mathbb{H})$ if and only if $r\in[7,8]$.
\end{lem}
\begin{proof}
All statements of the desired lemma follow from the combination of Tables \eqref{Table;1}, \eqref{Table;2}, \eqref{Table;3}, \eqref{Table;4}, \eqref{Table;5}, \eqref{Table;6}, \eqref{Table;7}, \eqref{Table;8}, \eqref{Table;9}, \eqref{Table;10}, and Lemma \ref{L;Lemma2.15}.
\end{proof}
\begin{lem}\label{L;Lemma3.2}
Assume that $\mathbb{F}\subseteq\mathbb{H}$. Then $\mathbb{F}^\gamma$ is a subgroup of the elementary abelian $3$-group $\mathrm{E}_1(\mathbb{H})^\gamma$ if and only if $\mathbb{F}$ is a closed subset of $\mathbb{H}$ in $\mathrm{E}_1(\mathbb{H})$ and $\mathrm{r}_3(\mathbb{F})\in[0, p_1]$. In particular, the set of the closed subsets of $\mathbb{H}$ in $\mathrm{E}_1(\mathbb{H})$ is a set of $\mathrm{n}(3, p_1)$ elements.
\end{lem}
\begin{proof}
As Table \eqref{Table;1} implies that $r^3=\{e\}$ for any $r\in\mathrm{E}_1(\mathbb{H})$, notice that $\mathrm{E}_1(\mathbb{H})^\gamma$ is an elementary abelian 3-group by Lemmas \ref{L;Lemma3.1} and \ref{L;Lemma2.6}. As Lemma \ref{L;Lemma2.12} implies that $\mathrm{E}_1(\mathbb{H})$ is a set of $3^{p_1}$ elements, notice that $\mathrm{r}_3(\mathrm{E}_1(\mathbb{H}))=p_1$. The first statement follows from Lemma \ref{L;Lemma2.6}. The desired lemma follows from the first statement.
\end{proof}
\begin{lem}\label{L;Lemma3.3}
Assume that $r\in[2,3]$, $s\in[1, p_r]$, $\{t_1, t_2,\ldots, t_s\}\subseteq[p(r-1)+1, p(r)]$, $u\in\mathrm{E}_r(\mathbb{H})\setminus\{e\}$, and $\mathbb{T}_r(u)\!=\!\{t_a: a\in[1,s]\}$. Then $\mathrm{s}(u)\!=\!s$ and $\langle u\rangle\!=\!u^*u\!=\!\prod_{v=1}^{\mathrm{s}(u)}\!\!\mathbb{G}_{t_v}$.
\end{lem}
\begin{proof}
As $\mathrm{O}_\vartheta(\mathrm{E}_r(\mathbb{H}))=\{e\}$ by Lemma \ref{L;Lemma3.1}, the above hypotheses imply that $\mathrm{s}(u)=s$ and $\mathbb{S}_r(u)\cup\mathbb{S}_r(u^*)=\{q_{r, t_a}: a\in[1,\mathrm{s}(u)]\}\cup\{q_{r, t_a}: a\in[1,\mathrm{s}(u)]\}^*$. Lemma \ref{L;Lemma2.4} thus implies that $\langle u\rangle\!\subseteq\!\langle u,
u^*\rangle\subseteq\prod_{v=1}^{\mathrm{s}(u)}\!\mathbb{G}_{t_v}$. Notice that $\prod_{v=1}^{\mathrm{s}(u)}\!\mathbb{G}_{t_v}\!\!=\!u^*u\subseteq\langle u\rangle$ by combining the above hypotheses, Tables \eqref{Table;2}, and \eqref{Table;3}. The desired lemma follows.
\end{proof}
\begin{lem}\label{L;Lemma3.4}
Assume that $r\in[4,6]$, $s\in[1, p_r]$, $\{t_1, t_2,\ldots, t_s\}\subseteq[p(r-1)+1, p(r)]$, $u\in\mathrm{E}_r(\mathbb{H})\setminus\{e\}$, and $\mathbb{T}_r(u)\!=\!\{t_a: a\in[1,s]\}$. Then $\mathrm{s}(u)\!=\!s$ and $\langle u\rangle\!=\!u^4\!=\!\prod_{v=1}^{\mathrm{s}(u)}\!\!\mathbb{G}_{t_v}$.
\end{lem}
\begin{proof}
As $\mathrm{O}_\vartheta(\mathrm{E}_r(\mathbb{H}))=\{e\}$ by Lemma \ref{L;Lemma3.1}, the above hypotheses imply that $\mathrm{s}(u)=s$ and $\mathbb{S}_r(u)\subseteq\{q_{r, t_a, b}: a\in[1,\mathrm{s}(u)], b\in[1,2]\}$. Notice that $u^*=u$. Lemma \ref{L;Lemma2.4} thus implies that $\langle u\rangle\subseteq\prod_{v=1}^{\mathrm{s}(u)}\mathbb{G}_{t_v}$. Notice that
$\prod_{v=1}^{\mathrm{s}(u)}\mathbb{G}_{t_v}=u^4\subseteq\langle u\rangle$ by combining the above hypotheses, Tables \eqref{Table;4}, \eqref{Table;5}, and \eqref{Table;6}. The desired lemma follows.
\end{proof}
\begin{lem}\label{L;Lemma3.5}
Assume that $r, s\!\in\![0, p_{10}], \max\{1,r\}\!\leq\!s, \{t_1\!, t_2,\ldots, \!t_s\}\!\subseteq\![p(9)\!+\!1, p(10)]$, and $u\in\mathrm{E}_{10}(\mathbb{H})\!\setminus\!\{e\}$. Assume that $\mathbb{S}_{10}(u)\!=\!\{q_{10, t_a,1}\!:\!a\!\in\![1, r]\}\!\cup\!\{q_{10, t_a,2}\!:\!a\!\in\![r+1, s]\}$. Then $\mathrm{s}(u)=s$ and $\prod_{v=1}^{\mathrm{s}(u)}\langle q_{10, t_v, 1}\rangle=\mathrm{I}(\langle u\rangle)\subseteq\langle u\rangle=u^2=\prod_{v=1}^r\langle q_{10, t_v, 1}\rangle\prod_{w=r+1}^{\mathrm{s}(u)}\mathbb{G}_{t_w}$, where the products $\prod_{v=1}^0\langle q_{10, t_v, 1} \rangle$ and $\prod_{w=\mathrm{s}(u)+1}^{\mathrm{s}(u)}\mathbb{G}_{t_w}$ of closed subsets of $\mathbb{H}$ are $\{e\}$.
\end{lem}
\begin{proof}
As $\mathrm{O}_\vartheta(\mathrm{E}_{10}(\mathbb{H}))\!=\!\{e\}$ by Lemma \ref{L;Lemma3.1}, the above hypotheses imply that $\mathrm{s}(u)\!=\!s$. By (H2), it suffices to check the case $r\in[1,p_{10}]$ and $r<\mathrm{s}(u)$. Lemma \ref{L;Lemma2.3} thus implies that $\mathrm{I}(\langle u\rangle)\subseteq\langle u\rangle\subseteq\prod_{v=1}^r\langle q_{10, t_v, 1}\rangle\prod_{w=r+1}^{\mathrm{s}(u)}\mathbb{G}_{t_w}$. By Table \eqref{Table;10}, notice that $\mathrm{I}(\langle u\rangle)\subseteq\langle u\rangle\subseteq\prod_{v=1}^r\langle q_{10, t_v, 1}\rangle\prod_{w=r+1}^{\mathrm{s}(u)}\mathbb{G}_{t_w}=u^2\subseteq\langle u\rangle$. Lemmas \ref{L;Lemma2.5} and \ref{L;Lemma2.3} thus imply the correctness of the remaining equation. The desired lemma follows.
\end{proof}
\begin{lem}\label{L;Lemma3.6}
Assume that $r\in[2,6]\cup\{10\}$ and $s\in\mathrm{E}_r(\mathbb{H})$. Then $r\in[2,3]$ only if $\{a: a\in\mathbb{H}, a\preceq s\}\subseteq s^*s$. Moreover, $r\in[4,6]$ only if $\{a: a\in\mathbb{H}, a\preceq s\}\subseteq s^4$. Furthermore, $r=10$ only if $\{a:  a\in\mathbb{H}, a\!\preceq\! s\}\!\subseteq\! s^2\!=\!s^4$. In particular, $\langle s\rangle=\mathrm{O}^\vartheta(\langle s\rangle)$.
\end{lem}
\begin{proof}
It suffices to check the case $s\neq e$. The first statement follows from Lemma \ref{L;Lemma3.3}. The second statement follows from Lemma \ref{L;Lemma3.4}. The third statement follows from Lemma \ref{L;Lemma3.5}. If $r\in[2,3]$, then $s\in s^*s$ by the first statement. If $r\in[4,6]$, then $s^*\!=\!s$ and $s\in s^4$ by the second statement. If $r\!=\!10$, then $s^*\!=\!s$ and $\{s\}\!\subseteq\! s^2\!=\! s^4$ by the third statement. So $\langle s\rangle\!=\!\mathrm{O}^\vartheta(\langle s\rangle)$ by Lemma \ref{L;Lemma2.8}. The desired lemma follows.
\end{proof}
\begin{lem}\label{L;Lemma3.7}
Assume that $r\in\mathbb{H}$. \!Then $\{r\}=s_1s_2\cdots s_6s_{10}t$ for unique $s_1\in\mathrm{E}_1(\langle r\rangle)$, $s_2\in\mathrm{E}_2(\langle r\rangle),\ldots,s_6\in\mathrm{E}_6(\langle r\rangle), s_{10}\in\mathrm{E}_{10}(\langle r\rangle)$, and $t\in\mathrm{E}_{7,8,9}(\langle r\rangle)$. Moreover, assume that $\mathbb{F}$ is a closed subset of $\mathbb{H}$. Then $\mathbb{F}= (\prod_{u=1}^6\mathrm{E}_u(\mathbb{F}))\mathrm{E}_{10}(\mathbb{F})\mathrm{E}_{7,8,9}(\mathbb{F})$. In particular, assume that $\mathbb{F}$ is a closed subset of $\mathbb{H}$ in $
\mathrm{E}^{7,8,9}(\mathbb{F})$. Then $\mathbb{F}\ =\ (\prod_{u=1}^6\mathrm{E}_u(\mathbb{F}))\mathrm{E}_{10}(\mathbb{F})$.
\end{lem}
\begin{proof}
Lemma \ref{L;Lemma2.12} and (H2) imply that $\{r\}=s_1s_2\cdots s_6s_{10}t$ for unique $s_1\in\mathrm{E}_1(\mathbb{H})$, $s_2\in\mathrm{E}_2(\mathbb{H}),\ldots, s_6\in\mathrm{E}_6(\mathbb{H}), s_{10}\in\mathrm{E}_{10}(\mathbb{H})$, and $t\in\mathrm{E}_{7,8,9}(\mathbb{H})$. So $s_v^*=s_v$ and $t^*=t$ for any $v\in[4,6]\cup\{10\}$. Notice that $s_4, s_5, s_6, s_{10}\in(r^*r)^2$ by combining Lemmas \ref{L;Lemma3.1}, \ref{L;Lemma3.6}, and (H2). Notice that $s_2, s_3\in(rs_4s_5s_6s_{10})^*(rs_4s_5s_6s_{10})$ by combining Lemmas \ref{L;Lemma3.1}, \ref{L;Lemma3.6}, and (H2). Notice that $s_1^*\in(rs_2^*s_3^*s_4s_5s_6s_{10})^2$ by Lemma \ref{L;Lemma3.1} and (H2). Notice that $t\in r(s_1s_2\cdots s_6s_{10})^*$ by (H3). The above discussion thus implies that $s_v\in\mathrm{E}_v(\langle r\rangle)$ and $t\in\mathrm{E}_{7,8,9}(\langle r\rangle)$ for any $v\in[1,6]\cup\{10\}$. The first statement thus follows. The second statement thus follows from the above hypotheses and the first statement. For the third equation of the desired lemma,  $\mathrm{E}_{7,8,9}(\mathbb{F})=\{e\}$ by Lemma \ref{L;Lemma2.12} and (H2). The desired lemma follows from the second statement and (H2).
\end{proof}
\begin{lem}\label{L;Lemma3.8}
Assume that $\mathbb{F}_r$ is a closed subset of $\mathbb{H}$ in $\mathrm{E}_r(\mathbb{H})$ for any $r\!\in\![1,6]\!\cup\!\{10\}$. Assume that $\mathbb{E}$ is a closed subset of $\mathbb{H}$ in $\mathrm{E}_{7,8,9}(\mathbb{H})$. Then there is a unique closed subset $\mathbb{D}$ of $\mathbb{H}$ such that $\mathrm{E}_r(\mathbb{D})=\mathbb{F}_r$ and $\mathrm{E}_{7,8,9}(\mathbb{D})=\mathbb{E}$ for any $r\in[1,6]\cup\{10\}$. In particular, assume that $\mathbb{E}=\{e\}$. Then $\mathbb{D}$ is a unique closed subset of $\mathbb{H}$ in $\mathrm{E}^{7,8,9}(\mathbb{H})$.
\end{lem}
\begin{proof}
Let $\mathbb{D}=\mathbb{E}(\prod_{s=1}^6\mathbb{F}_s)\mathbb{F}_{10}$. By the above hypotheses and Lemma \ref{L;Lemma2.3}, $\mathbb{D}$ is a closed subset of $\mathbb{H}$. The first statement follows from combining Lemmas \ref{L;Lemma3.7}, \ref{L;Lemma2.12}, and (H2). The desired lemma follows from the first statement and Lemma \ref{L;Lemma3.7}.
\end{proof}
\begin{lem}\label{L;Lemma3.9}
Assume that $r\in[2,6]$ and $s\in\mathrm{E}_r(\mathbb{H})$. Then, for any $t\in[1,p]$, the closed subset of $\mathbb{H}$ generated by the $\mathbb{G}_t$-support of $s$ is either $\mathbb{G}_t$ or $\{e\}$. Moreover, for any $t\in[1,p]$, the closed subset of $\mathbb{H}$ generated by the $\mathbb{G}_t$-support of $s$ is $\mathbb{G}_t$ if and only if $t\in\mathbb{T}_r(s)$. Furthermore,
for any $t\in\mathrm{E}_r(\mathbb{H})$, $\langle s\rangle=\langle t\rangle$, $\mathbb{T}_r(s)=\mathbb{T}_r(t)$, and $s\sim t$ are pairwise equivalent conditions and $\mathbb{C}(s)\cap\mathrm{E}_r(\mathbb{H})$ is a set of $2^{\mathrm{s}(s)}$ elements.
\end{lem}
\begin{proof}
The first statement follows from combining Tables \eqref{Table;2}, \eqref{Table;3}, \eqref{Table;4}, \eqref{Table;5}, and
\eqref{Table;6}. As $\mathrm{O}_\vartheta(\mathrm{E}_r(\mathbb{H}))=\{e\}$ by Lemma \ref{L;Lemma3.1}, the second statement follows from the above hypotheses and the first statement. For the third statement, it suffices to check the case $s\neq e$. For any $t\in\mathrm{E}_r(\mathbb{H})$, notice that $\langle s\rangle=\langle t\rangle$, $\mathbb{T}_r(s)=\mathbb{T}_r(t)$, and $s\sim t$ are pairwise equivalent conditions by the combination of Lemmas \ref{L;Lemma3.3}, \ref{L;Lemma3.4}, \ref{L;Lemma2.12}, the first statement, and the second statement. The desired lemma follows from the combination of the equivalent conditions, Lemmas \ref{L;Lemma3.3}, \ref{L;Lemma3.4}, and \ref{L;Lemma2.12}.
\end{proof}
\begin{lem}\label{L;Lemma3.10}
Assume that $r\in\mathrm{E}_{10}(\mathbb{H})$. Then, for any $s\in[1,p]$, the closed subset of $\mathbb{H}$ generated by the $\mathbb{G}_s$-support of $r$ is one of $\{e\}$, $\langle q_{10, s, 1}\rangle$, and $\mathbb{G}_s$. Moreover, for any $s\in[1,p]$, the closed subset of $\mathbb{H}$ generated by the $\mathbb{G}_s$-support of $r$ is $\langle q_{10, s, 1}\rangle$ if and only if
$s\in[p(9)+1, p]$ and $q_{10, s, 1}\in\mathbb{S}_{10}(r)$. Furthermore, for any $s\in[1,p]$, the closed subset of $\mathbb{H}$ generated by the $\mathbb{G}_s$-support of $r$ is $\mathbb{G}_s$ if and only if $s\in[p(9)+1, p]$ and $q_{10,s,2}\in\mathbb{S}_{10}(r)$.  Finally, for any $s\in\mathrm{E}_{10}(\mathbb{H})$, $\langle r\rangle=\langle s\rangle$, $\mathbb{S}_{10}(r)=\mathbb{S}_{10}(s)$, $r=s$, and $r\!\sim\! s$ are pairwise equivalent conditions and $\mathbb{C}(r)\cap\mathrm{E}_{10}(\mathbb{H})$ is a set of an element.
\end{lem}
\begin{proof}
The first statement follows from Table \eqref{Table;10}. The second statement thus follows from the first statement. The third statement  thus follows from the first statement and the second statement. For the fourth statement, it suffices to check the case $r\neq e$. For any $s\in\mathrm{E}_{10}(\mathbb{H})$, Lemmas \ref{L;Lemma3.5} and \ref{L;Lemma2.12} imply that $\langle r\rangle=\langle s\rangle$, $\mathbb{S}_{10}(r)=\mathbb{S}_{10}(s)$, and $r=s$ are pairwise equivalent conditions. The combination of the first statement, the second statement, and the third statement thus implies that the remaining part of the fourth statement follows. The desired lemma follows.
\end{proof}
\begin{lem}\label{L;Lemma3.11}
Assume that $r\!\in\![1,10], \{s_1, s_2, \ldots, s_r\}\!\subseteq\![1,10]$, and $t\in\mathrm{E}_{s_1, s_2, \ldots, s_r}(\mathbb{H})$.
Then $\mathbb{C}(t)\subseteq\mathrm{E}_{s_1, s_2, \ldots, s_r}(\mathbb{H})$. Moreover, assume that $r\!\in\![2,6]$. Then $\{\mathbb{C}(a)\!:\! a\!\in\!\mathrm{E}_r(\mathbb{H})\}$ is a set of $2^{p_r}$ elements. Furthermore, $\{\mathbb{C}(a): a\in\mathrm{E}_{10}(\mathbb{H})\}$ is a set of $3^{p_{10}}$ elements.
\end{lem}
\begin{proof}
The first statement follows from the above hypotheses. The first statement thus implies that $\{\mathbb{C}(a): a\in\mathrm{E}_{s_1, s_2, \ldots, s_r}(\mathbb{H})\}$ is a partition of $\mathrm{E}_{s_1, s_2, \ldots, s_r}(\mathbb{H})$. By Lemma \ref{L;Lemma3.1}, notice that $\mathrm{O}_\vartheta(\mathrm{E}_t(\mathbb{H}))=\{e\}$ for any $t\in[2,6]$. The second statement follows from Lemma \ref{L;Lemma3.9}. The desired lemma follows from Lemmas \ref{L;Lemma2.12} and \ref{L;Lemma3.10}.
\end{proof}
\begin{lem}\label{L;Lemma3.12}
Assume that $r\in[2, 6]\cup\{10\}$. Assume that $\mathbb{F}$ is a closed subset of $\mathbb{H}$ in $\mathrm{E}_r(\mathbb{H})$.
Assume that $s\!\in\!\mathbb{F}, \mathrm{s}(s)\!=\!\mathrm{s}(\mathbb{F})$, and $t\!\in\!\mathbb{H}$. Then $t\in\mathbb{F}$ only if $\mathbb{T}_r(t)\!\subseteq\!\mathbb{T}_r(s)$.
\end{lem}
\begin{proof}
Assume that $t\in\mathbb{F}$ and $\mathbb{T}_r(t)\not\subseteq\mathbb{T}_r(s)$. Let $u\in\mathbb{T}_r(t)\setminus\mathbb{T}_r(s)$. If $r\in[2,3]$ and $q_{r, u}\in\mathbb{S}_r(t)$, let $\{v\}=q_{r, u}s$. If $r\in[2,3]$ and $q_{r, u}^*\in\mathbb{S}_r(t)$, let $\{v\}=q_{r, u}^*s$. If $r\in[4,6]\cup\{10\}$ and $q_{r, u,1}\in\mathbb{S}_r(t)$, let $\{v\}=q_{r, u,1}s$. If $r\in[4,6]\cup\{10\}$ and $q_{r, u,2}\in\mathbb{S}_r(t)$, let $\{v\}=q_{r, u,2}s$. Notice that $\{v\}\subseteq\langle t\rangle\langle s\rangle\subseteq\mathbb{F}$ by combining Lemmas \ref{L;Lemma3.3}, \ref{L;Lemma3.4}, \ref{L;Lemma3.5}, and (H2). Notice that $\mathrm{s}(v)=\mathrm{s}(s)+1$ as $\mathrm{O}_\vartheta(\mathrm{E}_r(\mathbb{H}))=\{e\}$ by Lemma \ref{L;Lemma3.1}. This thus contradicts the equation $\mathrm{s}(s)=\mathrm{s}(\mathbb{F})$. The desired lemma follows.
\end{proof}
\begin{lem}\label{L;Lemma3.13}
Assume that $r\in[2, 6]\cup\{10\}$. Assume that $\mathbb{F}$ is a closed subset of $\mathbb{H}$ in $\mathrm{E}_r(\mathbb{H})$. Then there is $s\in\mathrm{E}_r(\mathbb{H})$ such that $\langle s\rangle=\mathbb{F}$ and $\mathrm{s}(s)=\mathrm{s}(\mathbb{F})$. Moreover, for the case $r=10$, $s$ is the unique element in $\{a: a\in\mathrm{E}_r(\mathbb{H}), \langle a\rangle=\mathbb{F}, \mathrm{s}(a)=\mathrm{s}(\mathbb{F})\}$.
\end{lem}
\begin{proof}
As $\mathrm{O}_\vartheta(\mathrm{E}_r(\mathbb{H}))=\{e\}$ by Lemma \ref{L;Lemma3.1}, notice that $\mathrm{s}(\mathbb{F})\!=\!0$ if and only if $\mathbb{F}\!=\!\{e\}$. It suffices to check the case $\mathrm{s}(\mathbb{F})\neq 0$. Assume that $s\in\mathbb{F}$, $\mathrm{s}(s)=\mathrm{s}(\mathbb{F})$, and $\langle s\rangle$ is a set in $\{\langle a\rangle: a\in\mathbb{F}, \mathrm{s}(a)=\mathrm{s}(\mathbb{F})\}$ with the most elements. Notice that $s\neq e$ and $\langle s\rangle\subseteq\mathbb{F}$. Assume that $\langle s\rangle\neq\mathbb{F}$ and $t\in\mathbb{F}\setminus\langle s\rangle$. Notice that $t\neq e$ and $\mathbb{T}_r(t)\subseteq\mathbb{T}_r(s)$ by Lemma \ref{L;Lemma3.12}. Then $r=10$ by combining Lemmas \ref{L;Lemma3.3}, \ref{L;Lemma3.4}, and (H2). Lemma \ref{L;Lemma3.6} implies that $t\notin\{a: a\in\mathbb{H}, a\preceq s\}$. By Lemma \ref{L;Lemma3.5} and (H2), there is $u\in\mathbb{T}_{10}(t)$ such that $q_{10, u, 1}\in\mathbb{S}_{10}(s)$ and $q_{10, u, 2}\in\mathbb{S}_{10}(t)$. Let $\{v\}=q_{10, u, 2}s$. By combining Lemma \ref{L;Lemma3.5}, (H2), and Table \eqref{Table;10}, notice that $\{v\}\subseteq\langle t\rangle\langle s\rangle\subseteq\mathbb{F}$, $\mathrm{s}(v)=\mathrm{s}(\mathbb{F})$, and $\langle v\rangle$ has more elements than $\langle s\rangle$. This contradicts the choice of $s$. The first statement follows. The desired lemma follows from the first statement and Lemma \ref{L;Lemma3.10}.
\end{proof}
We are now ready to list the main result of this section in the following theorem:
\begin{thm}\label{T;Theorem3.14}
Assume that $\mathbb{F}\subseteq\mathbb{H}$. Then $\mathbb{F}$ is a closed subset of $\mathbb{H}$ in $\mathrm{E}^{7,8,9}(\mathbb{H})$ if and only if there are $r_2\in\mathrm{E}_2(\mathbb{H})$, $r_3\in\mathrm{E}_3(\mathbb{H}), \ldots, r_6\in\mathrm{E}_6(\mathbb{H})$, and
$r_{10}\in\mathrm{E}_{10}(\mathbb{H})$ such that $\mathbb{F}=\mathrm{E}_1(\mathbb{F})(\prod_{s=2}^6\langle r_s\rangle)\langle r_{10}\rangle$, $\mathrm{O}_\vartheta(\mathbb{F})=\mathrm{E}_1(\mathbb{F})$, $\mathrm{E}_1(\mathbb{F})^\gamma$ is a subgroup of the elementary abelian $3$-group $\mathrm{E}_1(\mathbb{H})^\gamma$, $\mathrm{E}_2(\mathbb{F})=\langle r_2\rangle$, $\mathrm{E}_3(\mathbb{F})=\langle r_3\rangle,\ldots, \mathrm{E}_6(\mathbb{F})=\langle r_6\rangle$, and $\mathrm{E}_{10}(\mathbb{F})=\langle r_{10}\rangle$. \ Moreover, the number of all closed subsets of $\mathbb{H}$ in $\mathrm{E}^{7,8,9}(\mathbb{H})$ is $$\mathrm{n}(3,p_1)2^{p(6)-p_1}3^{p_{10}}.$$
\end{thm}
\begin{proof}
If $\mathbb{F}$ is a closed subset of $\mathbb{H}$ in $\mathrm{E}^{7,8,9}(\mathbb{H})$, one direction of the first statement follows from combining Lemmas \ref{L;Lemma3.7}, \ref{L;Lemma3.1}, \ref{L;Lemma2.15}, \ref{L;Lemma3.2}, and \ref{L;Lemma3.13}. The other direction of the first statement follows from Lemmas \ref{L;Lemma3.2} and \ref{L;Lemma2.3}. The first statement thus follows. If $\mathbb{E}$ and $\mathbb{F}$ are closed subsets of $\mathbb{H}$ in $\mathrm{E}^{7,8,9}(\mathbb{H})$, Lemma \ref{L;Lemma3.7} implies that $\mathbb{E}=\mathbb{F}$ if and only if $\mathrm{E}_t(\mathbb{E})=\mathrm{E}_t(\mathbb{F})$ for any $t\in[1,6]\cup\{10\}$. The desired theorem follows from combining the first statement, Lemmas \ref{L;Lemma3.2}, \ref{L;Lemma3.8}, \ref{L;Lemma3.9}, \ref{L;Lemma3.10}, and \ref{L;Lemma3.11}.
\end{proof}
We end this section with two corollaries and an example related to Theorem \ref{T;Theorem3.14}.
\begin{cor}\label{C;Corollary3.15}
Assume that $\mathbb{F}\subseteq\mathbb{H}$. Then $\mathbb{F}$ is a closed subset of $\mathbb{H}$ in $\mathrm{E}^{7,8,9}(\mathbb{H})$ \ if and only if there is $r\in\mathrm{E}^{1,7,8,9}(\mathbb{H})$ such that $\mathbb{F}=\mathrm{O}_\vartheta(\mathbb{F})\langle r\rangle$, $\mathrm{O}_\vartheta(\mathbb{F})^\gamma$ is a subgroup of the elementary abelian $3$-group $\mathrm{E}_1(\mathbb{H})^\gamma$, $\mathrm{O}^\vartheta(\mathbb{F})=\langle r\rangle$, and \ $\mathrm{O}_\vartheta(\mathbb{F})\cap\mathrm{O}^\vartheta(\mathbb{F})=\{e\}$.
\end{cor}
\begin{proof}
Assume that $\mathbb{F}$ is a closed subset of $\mathbb{H}$ in $\mathrm{E}^{7,8,9}(\mathbb{H})$. By Theorem \ref{T;Theorem3.14}, there are $r\in\mathrm{E}^{1,7,8,9}(\mathbb{H}), s_2\in\mathrm{E}_2(\mathbb{H}),
s_3\in\mathrm{E}_3(\mathbb{H}),\ldots,s_6\in\mathrm{E}_6(\mathbb{H}), s_{10}\in\mathrm{E}_{10}(\mathbb{H})$ such that
$\{r\}=s_2s_3\cdots s_6s_{10}$, $\mathbb{F}=\mathrm{O}_\vartheta(\mathbb{F})(\prod_{t=2}^6\langle s_t\rangle)\langle s_{10}\rangle$, and $\mathrm{O}_\vartheta(\mathbb{F})^\gamma$ is a subgroup of the elementary abelian $3$-group $\mathrm{E}_1(\mathbb{H})^\gamma$. The combination of Lemmas \ref{L;Lemma3.7}, \ref{L;Lemma2.12}, and (H2) implies that $s_u\in\mathrm{E}_u(\langle r\rangle)$ for any $u\in[2,6]\cup\{10\}$. So $\langle r\rangle=(\prod_{t=2}^6\langle s_t\rangle)\langle s_{10}\rangle$ by Lemmas  \ref{L;Lemma2.5} and \ref{L;Lemma2.3}. Lemmas \ref{L;Lemma3.6} and \ref{L;Lemma2.8} imply that $\mathbb{F}=\mathrm{O}_\vartheta(\mathbb{F})\langle r\rangle$ and $\langle r\rangle\subseteq\mathrm{O}^\vartheta(\mathbb{F})$. Assume that $u\in\mathbb{F}$. This thus implies that $u\in vw$ for some $v\in \mathrm{O}_\vartheta(\mathbb{F})$ and $w\in\langle r\rangle$. (H2) implies that $u^*\langle r\rangle u\subseteq w^*v^*\langle r\rangle vw=w^*\langle r\rangle w\subseteq\langle r\rangle$. As $u$ is arbitrarily chosen from $\mathbb{F}$, Lemma \ref{L;Lemma2.7} implies that $\langle r\rangle$ is a strongly normal closed subset of $\mathbb{F}$ and $\mathrm{O}^\vartheta(\mathbb{F})=\langle r\rangle$. In particular, $\mathrm{O}^\vartheta(\mathbb{F})\subseteq\mathrm{E}^{1,7,8,9}(\mathbb{H})$. As $\mathrm{O}_\vartheta(\mathbb{F})\subseteq\mathrm{E}_1(\mathbb{H})$, Lemma \ref{L;Lemma2.12} implies that $\mathrm{O}_\vartheta(\mathbb{F})\cap\mathrm{O}^\vartheta(\mathbb{F})=\{e\}$. One direction of the desired corollary follows from the above discussion. The desired corollary follows from Lemmas \ref{L;Lemma3.2} and \ref{L;Lemma2.3}.
\end{proof}
\begin{cor}\label{C;Corollary3.16}
Assume that $\mathbb{F}$ is a closed subset of $\mathbb{H}$. Then $\mathbb{F}\subseteq\mathrm{E}^{7,8,9}(\mathbb{H})$ only if
$\mathbb{F}=\mathrm{O}_\vartheta(\mathbb{F})\mathrm{O}^\vartheta(\mathbb{F})$ and
$\mathrm{O}_\vartheta(\mathbb{F})\cap\mathrm{O}^\vartheta(\mathbb{F})=\{e\}$. \ Moreover, $\mathrm{O}^\vartheta(\mathrm{E}^{7,8,9}(\mathbb{H}))=\mathrm{E}^{1,7,8,9}(\mathbb{H})$.
\end{cor}
\begin{proof}
The first statement follows from Corollary \ref{C;Corollary3.15}. Corollary \ref{C;Corollary3.15} implies that $\mathrm{O}^\vartheta(\mathrm{E}^{7,8,9}(\mathbb{H}))\subseteq\mathrm{E}^{1,7,8,9}(\mathbb{H})$. As $\mathrm{O}_\vartheta(\mathrm{E}^{1,7,8,9}(\mathbb{H}))=\{e\}$ by combining Lemmas \ref{L;Lemma2.15}, \ref{L;Lemma3.1}, and (H2), the combination of the first statement, (H2), and Lemma \ref{L;Lemma2.8} implies that $\mathrm{E}^{1,7,8,9}(\mathbb{H})=\mathrm{O}^\vartheta(\mathrm{E}^{1,7,8,9}(\mathbb{H}))\subseteq\mathrm{O}^\vartheta(\mathrm{E}^{7,8,9}(\mathbb{H}))$. The desired corollary follows.
\end{proof}
\begin{eg}\label{E;Example3.17}
Assume that $p(1)=0$, $p(r)=1$, $p(s)=2$, $p(9)=3$, and $p(10)=4$ for any $r\in[2,6]$ and $s\in[7,8]$. This implies that $p_1=p_3=p_4=p_5=p_6=p_8=0$ and $p_2=p_7=p_9=p_{10}=1$. Theorem \ref{T;Theorem3.14} thus implies that the number of all closed subsets of $\mathbb{H}$ in $\mathrm{E}^{7,8,9}(\mathbb{H})$ is six. Moreover, Theorem \ref{T;Theorem3.14} also implies that the closed subsets of $\mathbb{H}$ in $\mathrm{E}^{7,8,9}(\mathbb{H})$ are $\{e\}$, $\mathbb{G}_1$, $\langle q_{10,4,1}\rangle$, $\mathbb{G}_4$, $\langle q_{2,1}q_{10,4,1}\rangle$, \ and $\mathrm{E}^{7,8,9}(\mathbb{H})$.
\end{eg}
\section{Closed subset $\mathrm{E}_{7,8,9}(\mathbb{H})$ of $\mathbb{H}$}
In this section, we study the closed subset $\mathrm{E}_{7,8,9}(\mathbb{H})$ of $\mathbb{H}$. We determine all closed subsets of $\mathbb{H}$ in $\mathrm{E}_{7,8,9}(\mathbb{H})$. Moreover, we explicitly deduce the number of all closed subsets of $\mathbb{H}$ in $\mathrm{E}_{7,8,9}(\mathbb{H})$. For our purposes, we first introduce a sequence of lemmas:
\begin{lem}\label{L;Lemma4.1}
Assume that $r\!\in\![7,9]\!\setminus\!\{8\}, s\!\in\![1, p_r], \{t_1, t_2,\ldots, t_s\}\!\subseteq\![p(r-1)+1, p(r)]$,
$u\in\mathrm{E}_r(\mathbb{H})\setminus\{e\}$, and $\mathbb{T}_r(u)=\{t_a: a\in[1,s]\}$. Then $\mathrm{s}(u)=s$ and $u^2=\prod_{v=1}^{\mathrm{s}(u)}\!\langle q_{r, t_v, 1}\rangle$.
\end{lem}
\begin{proof}
Notice that the two desired equations follow from the combination of the above hypotheses, Tables \eqref{Table;7}, \eqref{Table;9}, and (H2). The desired lemma follows.
\end{proof}
\begin{lem}\label{L;Lemma4.2}
Assume that $r, s\!\in\![0, p_8], \max\{1,r\}\!\leq\!s, \{t_1, t_2,\ldots, t_s\}\!\subseteq\![p(7)+1, p(8)]$, and
$u\in\mathrm{E}_8(\mathbb{H})\setminus\{e\}$. Assume that $\mathbb{S}_8(u)\!=\!\{q_{8, t_a,1}:a\in\![1, r]\}\!\cup\!\{q_{8, t_a,2}:a\in\![r+1, s]\}$. Then $\mathrm{s}(u)\!=\!s-r$ and
$\prod_{v=r+1}^{r+\mathrm{s}(u)}\!\mathbb{G}_{t_v}\!=\!u^2\!=\!\mathrm{O}^\vartheta(\langle u\rangle)\!\subseteq\!\langle u\rangle\!=\!\mathrm{O}_\vartheta(\langle u\rangle)\prod_{v=r+1}^{r+\mathrm{s}(u)}\!\!\mathbb{G}_{t_v}$, where the product $\prod_{v=r+1}^r\!\mathbb{G}_{t_v}$ of closed subsets of $\mathbb{H}$ is $\{e\}$. In particular, $\langle u\rangle\!=\!\mathrm{O}_\vartheta(\langle u\rangle)\mathrm{O}^\vartheta(\langle u\rangle)$.
\end{lem}
\begin{proof}
The above hypotheses and Table \eqref{Table;8} imply that $\mathrm{s}(u)=s-r$. Notice that $u^*=u$. By Lemma \ref{L;Lemma2.15} and (H2), it suffices to check the case $\mathrm{s}(u)\neq 0$. For any $w\in\mathbb{N}_0\setminus[0,1]$, notice that $\prod_{v=r+1}^{r+\mathrm{s}(u)}\mathbb{G}_{t_v}=u^{2w}=u^2=u^*u\subseteq\mathrm{O}^\vartheta(\langle u\rangle)\subseteq\langle u\rangle$ by combining Table \eqref{Table;8}, (H2), and Lemma \ref{L;Lemma2.8}. Lemmas \ref{L;Lemma2.3} and \ref{L;Lemma2.4} thus imply that $u^2$ is a strongly normal closed subset of $\langle u\rangle$. So $\mathrm{O}^\vartheta(\langle u\rangle)=u^2$ by Lemma \ref{L;Lemma2.7}. For the case $r=0$, notice that $\{u\}=q_{8,t_1,2}q_{8,t_2,2}\cdots q_{8,t_{\mathrm{s}(u)},2}$ and $\langle u\rangle=\prod_{v=1}^{\mathrm{s}(u)}\mathbb{G}_{t_v}$. For the case $r\neq 0$, notice that $q_{8,t_1,1}q_{8, t_2, 1}\cdots q_{8,t_r,1}\subseteq uq_{8,t_{r+1},2}q_{8, t_{r+2}, 2}\cdots q_{8,t_{\mathrm{s}(u)},2}$ and $q_{8,t_1,1}q_{8, t_2, 1}\cdots q_{8,t_r,1}\subseteq\mathrm{O}_\vartheta(\langle u\rangle)$ by the combination of (H3), (H2), and Lemma \ref{L;Lemma2.15}. (H2) and Lemma \ref{L;Lemma2.3} thus imply that $\langle u\rangle=\mathrm{O}_\vartheta(\langle u\rangle)u^2$. The first statement follows from the above discussion. The desired lemma follows from the first statement.
\end{proof}
\begin{lem}\label{L;Lemma4.3}
Assume that $r\in\mathrm{E}_8(\mathbb{H})$. Then $\mathbb{S}_8(r)$ is a set of $\mathrm{s}(r)$ elements if and only if $\langle r\rangle=\mathrm{O}^\vartheta(\langle r\rangle)$. In particular, $\langle r\rangle=\mathrm{O}^\vartheta(\langle r\rangle)$ only if $\mathrm{s}(r)=\mathrm{s}(\langle r\rangle)=\mathrm{s}(\mathrm{O}^\vartheta(\langle r\rangle))$.
\end{lem}
\begin{proof}
It suffices to check the case $r\neq e$. Lemmas \ref{L;Lemma4.2} and \ref{L;Lemma2.12} thus imply that $\langle r\rangle=\mathrm{O}^\vartheta(\langle r\rangle)$ only if $\mathbb{S}_8(r)$ is a set of $\mathrm{s}(r)$ elements. The first statement thus follows from Lemmas \ref{L;Lemma4.2} and \ref{L;Lemma2.3}. The desired lemma follows from the first statement.
\end{proof}
\begin{lem}\label{L;Lemma4.4}
Assume that $r\in\mathrm{E}_8(\mathbb{H})$ and $\mathbb{S}_8(r)$ is a set of $\mathrm{s}(r)$ elements. Then, for any $s\in[1,p]$, the closed subset of $\mathbb{H}$ generated by the $\mathbb{G}_s$-support of $r$ is either $\mathbb{G}_s$ or $\{e\}$. Moreover, for any $s\in[1,p]$, the closed subset of $\mathbb{H}$ generated by the $\mathbb{G}_s$-support of $r$ is $\mathbb{G}_s$ if and only if $s\in[p(7)+1, p(8)]$ and $q_{8,s,2}\in\mathbb{S}_8(r)$. Furthermore, assume that $s\in\mathrm{E}_8(\mathbb{H})$ and $\mathbb{S}_8(s)$ is a set of $\mathrm{s}(s)$ elements. Then $\langle r\rangle=\langle s\rangle$, $\mathbb{S}_8(r)=\mathbb{S}_8(s)$, $r=s$, and $r\sim s$ are pairwise equivalent conditions and $\mathbb{C}(r)$ is a set of an element.
\end{lem}
\begin{proof}
The above hypotheses and Table \eqref{Table;8} imply the first statement and the second statement. For the desired lemma, it suffices to check the case $r\neq e$. Notice that $\langle r\rangle=\langle s\rangle$, $\mathbb{S}_8(r)=\mathbb{S}_8(s)$, $r=s$, and $r\sim s$ are pairwise equivalent conditions by combining Lemmas \ref{L;Lemma4.3}, \ref{L;Lemma4.2}, \ref{L;Lemma2.12}, the first statement, and the second statement. Lemma \ref{L;Lemma3.11} and Table \eqref{Table;8} thus imply that $t\in\mathbb{C}(r)$ only if $t\in\mathrm{E}_8(\mathbb{H})$ and $\mathbb{S}_8(t)$ is a set of $\mathrm{s}(t)$ elements. The desired lemma follows from the equivalent conditions.
\end{proof}
\begin{lem}\label{L;Lemma4.5}
Assume that $r\in\mathbb{N}_0$. Then $\{\mathbb{C}(a): a\!\in\!\mathrm{E}_8(\mathbb{H}), \langle a\rangle=\mathrm{O}^\vartheta(\langle a\rangle), \mathrm{s}(a)=r\}$ is a set of $\binom{p_8}{r}$ elements and $\{\mathbb{C}(a)\!:\! a\!\in\!\mathrm{E}_8(\mathbb{H}), \langle a\rangle\!=\!\mathrm{O}^\vartheta(\langle a\rangle)\}$ is a set of $2^{p_8}$ elements.
\end{lem}
\begin{proof}
The first formula follows from combining Lemmas \ref{L;Lemma4.3}, \ref{L;Lemma4.4}, and Table \eqref{Table;8}. The desired lemma follows from applying the first statement and Lemma \ref{L;Lemma4.4}.
\end{proof}
\begin{lem}\label{L;Lemma4.6}
Assume that $\mathbb{F}\subseteq\mathbb{H}$. Then there is a unique $r\in\mathrm{E}_8(\mathbb{H})$ such that $\mathbb{F}_{8,+}=\langle r\rangle=\mathrm{O}^\vartheta(\langle r\rangle)=\mathrm{O}^\vartheta(\mathbb{F}_{8,+})$ and \ $\mathrm{s}(\mathbb{F}_{8,+})=\mathrm{s}(r)=\mathrm{s}(\mathrm{O}^\vartheta(\langle r\rangle))=\mathrm{s}(\mathrm{O}^\vartheta(\mathbb{F}_{8,+}))$. In particular, assume that $\mathbb{F}$ is a closed subset of $\mathbb{H}$. Then $\mathbb{F}_{8,+}=\mathrm{O}^\vartheta(\mathbb{F}_{8,+})\subseteq\mathrm{E}_8(\mathbb{F})$.
\end{lem}
\begin{proof}
It suffices to check the case $\mathbb{F}_{8,\cup}\neq\varnothing$. Let $\{r\}=q_{8,t_1,2}q_{8, t_2, 2}\cdots q_{8, t_s, 2}$, where $s\in[1, p_8]$, $\{t_1, t_2, \ldots, t_s\}\subseteq[p(7)+1, p(8)]$, and $\mathbb{F}_{8,\cup}=\{q_{8, t_a, b}: a\in[1,s], b\in[1,2]\}$. So $r\in\mathrm{E}_8(\mathbb{H})\setminus\{e\}$. So $\mathbb{F}_{8,\cup}\subseteq\langle r\rangle$ and $\mathbb{F}_{8,+}\subseteq\langle r\rangle\subseteq\mathbb{F}_{8,+}$ by Lemma \ref{L;Lemma4.2} and (H2). So $\mathbb{F}_{8,+}=\langle r\rangle=\mathrm{O}^\vartheta(\langle r\rangle)=\mathrm{O}^\vartheta(\mathbb{F}_{8,+})$
and $\mathrm{s}(\mathbb{F}_{8,+})=\mathrm{s}(r)=\mathrm{s}(\mathrm{O}^\vartheta(\langle r\rangle))=\mathrm{s}(\mathrm{O}^\vartheta(\mathbb{F}_{8,+}))$ by Lemma \ref{L;Lemma4.3}.
Therefore the uniqueness of $r$ follows from Lemmas \ref{L;Lemma4.3} and \ref{L;Lemma4.4}. The first statement thus follows. Assume that $u\in[1,s]$. There is $v_u\in\mathbb{F}$ such that $t_u\in\mathbb{T}_8(v_u)$. According to Lemma \ref{L;Lemma2.12}, there are $w_1, w_2,\ldots, w_{10}\in\mathbb{H}$ such that $\{v_u\}=w_1w_2\cdots w_{10}$, $w_8\in\mathrm{E}_8(\mathbb{H})$, and $\mathbb{T}_8(w_8)=\mathbb{T}_8(v_u)$. So $w_8^*=w_8$ and $v_u^*v_u=(w_1w_2\cdots w_{10})^*(w_1w_2\cdots w_{10})=(w_1^*w_1)(w_2^*w_2)\cdots(w_7^*w_7)w_8^2(w_9^*w_9)(w_{10}^*w_{10})$. As $t_u\in\mathbb{T}_8(w_8)$, notice that $\{q_{8, t_u,1}, q_{8,t_u,2}\}\subseteq w_8^2\subseteq v_u^*v_u\subseteq\mathbb{F}$ by Lemma \ref{L;Lemma4.2} and (H2). As $u$ is arbitrarily chosen from $[1,s]$, notice that $\mathbb{F}_{8,\cup}\subseteq\mathrm{E}_8(\mathbb{F})$. This thus implies that
$\mathbb{F}_{8,+}\subseteq\mathrm{E}_8(\mathbb{F})$. The desired lemma follows from the first statement.
\end{proof}
\begin{lem}\label{L;Lemma4.7}
Assume that $\mathbb{F}$ is a closed subset of $\mathbb{H}$. Assume that $r\in\mathbb{F}$. Then there are $s, t\in\mathbb{H}$ such that $\{r\}=st$, $s\in\mathbb{F}_{8,+}$, and $t\in\mathbb{F}_{8,-}$. In particular, $\mathbb{F}=\mathbb{F}_{8,+}\mathbb{F}_{8,-}$.
\end{lem}
\begin{proof}
By Lemma \ref{L;Lemma2.12}, there are $s, t\in\mathbb{H}$ such that $\{r\}=st$, the support of $s$ is a subset of $\mathbb{F}_{8,\cup}$, and the $\mathbb{F}_{8,\cup}$-support of $t$ is the empty set. Notice that $\mathbb{F}_{8,\cup}^*=\mathbb{F}_{8,\cup}$. Lemma \ref{L;Lemma2.4} thus implies that $s\!\in\!\mathbb{F}_{8,+}$. Lemma \ref{L;Lemma4.6} thus implies that $s\in\mathbb{F}$. Notice that $s^*=s$. (H3) thus implies that $\{t\}\subseteq sr\subseteq\mathbb{F}$. In particular, $t\in\mathbb{F}_{8,-}$. The first statement follows. As $r$ is arbitrarily chosen from $\mathbb{F}$, notice that $\mathbb{F}\subseteq\mathbb{F}_{8,+}\mathbb{F}_{8,-}$ by the first statement. As $\mathbb{F}_{8,+}\mathbb{F}_{8,-}\subseteq\mathbb{F}$ by Lemma \ref{L;Lemma4.6}, the desired lemma follows.
\end{proof}
The following lemmas study the components of the decomposition in Lemma \ref{L;Lemma4.7}:
\begin{lem}\label{L;Lemma4.8}
Assume that $r\in[1, 10]$ and $\{s_1, s_2, \ldots, s_r\}\subseteq[1,10]$. Assume that $\mathbb{F}\subseteq\mathbb{H}$.
Then $\mathbb{F}_{s_1, s_2,\ldots, s_r,+}\cap\mathbb{F}_{s_1, s_2,\ldots, s_r,-}\subseteq\{e\}$. Moreover, assume that $t\in[1,10]$, $\{u_1, u_2, \ldots, u_t\}\subseteq[1,10]$, and $\mathbb{E}=\mathbb{G}_{\{u_1, u_2,\ldots, u_t\}}\setminus\mathbb{F}_{s_1, s_2,\ldots, s_r,\cup}$. Then $\mathrm{E}_\mathbb{E}(\mathbb{H})$ is a closed subset of $\mathbb{H}$. Furthermore, assume that $\mathbb{F}$ is a closed subset of $\mathbb{H}$ in $\mathrm{E}_{u_1, u_2,\ldots, u_t}(\mathbb{H})$. Then $\mathbb{F}_{s_1, s_2,\ldots, s_r,-}$ is also a closed subset of $\mathbb{H}$ in $\mathrm{E}_\mathbb{E}(\mathbb{H})$. In particular, for the case $r=1$ and $s_1=8$, $\mathbb{F}_{8,+}\cap\mathbb{F}_{8,-}=\{e\}$ and $\mathbb{F}_{8,-}$ is also a closed subset of $\mathbb{H}$ in $\mathrm{E}_\mathbb{E}(\mathbb{H})$.
\end{lem}
\begin{proof}
Notice that $\mathbb{F}_{s_1, s_2,\ldots, s_r,\cup}^*=\mathbb{F}_{s_1, s_2,\ldots, s_r,\cup}$. Lemma \ref{L;Lemma2.4} implies that the support of each element in $\mathbb{F}_{s_1, s_2,\ldots, s_r,+}$ is a subset of $\mathbb{F}_{s_1, s_2,\ldots, s_r,\cup}$. The first statement thus follows. For any $v\in[1,p]$, notice that $\mathbb{E}\cap\mathbb{G}_v$ is a closed subset of $\mathbb{H}$. The second statement thus follows from Lemma \ref{L;Lemma2.14}. The above hypotheses and Lemma \ref{L;Lemma2.12} imply that $\{e\}\subseteq\mathbb{F}_{s_1, s_2,\ldots, s_r,-}^*=\mathbb{F}_{s_1, s_2,\ldots, s_r,-}$ and $\mathbb{F}_{s_1, s_2,\ldots, s_r,-}^2\subseteq\mathbb{F}_{s_1, s_2,\ldots, s_r,-}$. The third statement thus follows. The remaining statement follows from the first statement and the third statement. The desired lemma follows from the above discussion.
\end{proof}
\begin{lem}\label{L;Lemma4.9}
Assume that $r\in[1,10]$ and $\{s_1, s_2,\ldots, s_r\}\subseteq[1, 10]$. Assume that $\mathbb{F}\subseteq\mathbb{H}$. Then
$\mathbb{F}_{s_1, s_2,\ldots, s_r, \cup}$ is a set of $2\mathrm{s}(\mathbb{F}_{s_1, s_2,\ldots, s_r, +})$ elements. Moreover, assume that $\mathbb{E}=\mathbb{G}_{[7,9]}\setminus\mathbb{F}_{8,\cup}$. Then
$\mathrm{i}_7(\mathrm{E}_\mathbb{E}(\mathbb{H}))=p_7,\mathrm{i}_8(\mathrm{E}_\mathbb{E}(\mathbb{H}))=p_8-\mathrm{s}(\mathbb{F}_{8,+})$, and $\mathrm{i}_9(\mathrm{E}_\mathbb{E}(\mathbb{H}))=p_9$.
\end{lem}
\begin{proof}
Notice that $\mathrm{s}(\mathbb{F}_{s_1, s_2,\ldots, s_r,+})=0$ if and only if $\mathbb{F}_{s_1, s_2, \ldots, s_r,\cup}=\varnothing$.
It suffices to check the case $\mathbb{F}_{s_1, s_2,\ldots, s_r,\cup}\neq\varnothing$. As $\mathbb{F}_{s_1, s_2, \ldots, s_r,\cup}^*=\mathbb{F}_{s_1, s_2, \ldots, s_r,\cup}$, Lemma \ref{L;Lemma2.4} implies that $\{a: a\in[1,p], \mathbb{F}_{s_1, s_2, \ldots, s_r,\cup}\cap\mathbb{G}_a\neq\varnothing\}$ is a set of $\mathrm{s}(\mathbb{F}_{s_1, s_2,\ldots, s_r,+})$ elements. The first statement follows from the above discussion. The first statement implies that $\mathbb{F}_{8,\cup}$ is a set of $2\mathrm{s}(\mathbb{F}_{8,+})$ elements. The desired lemma follows from the above discussion.
\end{proof}
\begin{lem}\label{L;Lemma4.10}
Assume that $\mathbb{F}\subseteq\mathbb{H}$, $\mathbb{E}=\mathbb{G}_{[7,9]}\setminus\mathbb{F}_{8,\cup}$, and $\mathbb{D}\in\mathrm{J}(\mathrm{E}_\mathbb{E}(\mathbb{H}))$. Then $\mathbb{D}\subseteq\mathrm{E}_\mathbb{E}(\mathbb{H})$, $\mathrm{i}_7(\mathbb{D})\in[0,p_7]$, $\mathrm{i}_8(\mathbb{D})\in[0,p_8-\mathrm{s}(\mathbb{F}_{8,+})]$, and $\mathrm{i}_9(\mathbb{D})\in[0,p_9]$. Moreover, assume that
$r, s, t\in\mathbb{N}_0$. Then $\{\mathbb{A}\!:\!\mathbb{A}\!\in\!\mathrm{J}(\mathrm{E}_\mathbb{E}(\mathbb{H})), \mathrm{i}_7(\mathbb{A})=r, \mathrm{i}_8(\mathbb{A})=s,\mathrm{i}_9(\mathbb{A})=t\}$ is a set of $\binom{p_7}{r}\binom{p_8-\mathrm{s}(\mathbb{F}_{8,+})}{s}\binom{p_9}{t}$ elements and $\mathrm{J}(\mathrm{E}_\mathbb{E}(\mathbb{H}))$ is a set of $2^{p_7+p_8-\mathrm{s}(\mathbb{F}_{8,+})+p_9}$ elements.
\end{lem}
\begin{proof}
The first statement follows from Lemma \ref{L;Lemma4.9}. As $u^*=u$ for any $u\in\mathrm{E}_\mathbb{E}(\mathbb{H})$, the second statement follows from the combination of Lemmas \ref{L;Lemma4.9}, \ref{L;Lemma2.4}, and \ref{L;Lemma2.12}. The desired lemma follows from the first statement and the second statement.
\end{proof}
\begin{lem}\label{L;Lemma4.11}
Assume that $r\in[7,9]$, $s\in[p(r-1)+1, p(r)]$, $t\in[1,2]$, $\mathbb{F}\subseteq\mathbb{H}$, $\mathbb{E}=\mathbb{G}_{[7,9]}\setminus\mathbb{F}_{8,\cup}$, $\mathbb{D}\in \mathrm{J}(\mathrm{E}_\mathbb{E}(\mathbb{H}))$,
and $q_{r, s,t}\notin\mathbb{F}_{8,\cup}$. Then $q_{r,s,t}^\mathbb{D}\in\mathrm{O}_\vartheta(\mathrm{E}_\mathbb{E}(\mathbb{H})/\!/\mathbb{D})\setminus\{e^\mathbb{D}\}$ if and only if $r\in[7,8]$, $t=1$, and $q_{r,s,1}\notin\mathbb{D}$ or $r\in[7,9]\setminus\{8\}$, $t=2$, and $q_{r,s,1}\in\mathbb{D}$.
\end{lem}
\begin{proof}
(H2) implies that $q_{r,s,t}\notin\mathbb{D}$ if and only if $q_{r,s,t}^\mathbb{D}\neq e^\mathbb{D}$. If $r\in[7,8]$ and $q_{r,s,1}\not\in\mathbb{D}$, then $q_{r,s,1}^2=\{e\}$ and
$(q_{r,s,1}^\mathbb{D})^*q_{r,s,1}^\mathbb{D}=(q_{r,s,1}^\mathbb{D})^2=\{e^\mathbb{D}\}$ by Tables \eqref{Table;7} and \eqref{Table;8}.
If $r\in[7,9]\setminus\{8\}$ and $q_{r,s,1}\in\mathbb{D}$, then $q_{r,s,2}^2=\{e, q_{r,s,1}\}$ and $(q_{r,s,2}^\mathbb{D})^*q_{r,s,2}^\mathbb{D}=(q_{r,s,2}^\mathbb{D})^2=\{e^\mathbb{D}\}$ by Tables \eqref{Table;7} and \eqref{Table;9}.
If $r\in[7,9]\setminus\{8\}$ and $q_{r,s,1}\notin\mathbb{D}$, then $q_{r,s,2}^2=\{e, q_{r,s,1}\}$ and
$(q_{r,s,2}^\mathbb{D})^*q_{r,s,2}^\mathbb{D}=(q_{r,s,2}^\mathbb{D})^2\neq\{e^\mathbb{D}\}$ by the combination of Tables \eqref{Table;7}, \eqref{Table;9}, and (H2). If $s\in[p(7)+1, p(8)]$, then $q_{8,s,2}^2=\mathbb{G}_s\not\subseteq\mathbb{D}$ and $(q_{8,s,2}^\mathbb{D})^*q_{8,s,2}^\mathbb{D}=(q_{8,s,2}^\mathbb{D})^2\neq\{e^\mathbb{D}\}$ by the combination of Table \eqref{Table;8}, Lemma \ref{L;Lemma2.12}, and (H2). If $s\in[p(8)+1, p(9)]$ and $q_{9,s,1}\notin\mathbb{D}$, then $q_{9,s,1}^2=\{e, q_{9,s,1}\}\!\not\subseteq\!\mathbb{D}$ and
$(q_{9,s,1}^\mathbb{D})^*q_{9,s,1}^\mathbb{D}\!=\!(q_{9,s,1}^\mathbb{D})^2\!\neq\!\{e^\mathbb{D}\}$ by Table \eqref{Table;9} and (H2). The desired lemma follows from the combination of the above cases.
\end{proof}
\begin{lem}\label{L;Lemma4.12}
Assume that $\mathbb{F}\subseteq\mathbb{H}$, $\mathbb{E}=\mathbb{G}_{[7,9]}\setminus\mathbb{F}_{8,\cup}$, and $\mathbb{D}\in \mathrm{J}(\mathrm{E}_\mathbb{E}(\mathbb{H}))$. Then $\mathrm{O}_\vartheta(\mathrm{E}_\mathbb{E}(\mathbb{H})/\!/\mathbb{D})$ is a symmetric thin closed subset of $\mathbb{H}/\!/\mathbb{D}$ and $\mathrm{O}_\vartheta(\mathrm{E}_\mathbb{E}(\mathbb{H})/\!/\mathbb{D})^\gamma$ is an elementary abelian $2$-group, \!where $\mathrm{r}_2(\mathrm{O}_\vartheta(\mathrm{E}_\mathbb{E}(\mathbb{H})/\!/\mathbb{D}))\!=\! p_7+p_8-\mathrm{s}(\mathbb{F}_{8,+})-\mathrm{i}_8(\mathbb{D})+\mathrm{i}_9(\mathbb{D})$.
\end{lem}
\begin{proof}
By Lemma \ref{L;Lemma4.8}, $\mathrm{E}_\mathbb{E}(\mathbb{H})$ is a symmetric closed subset of $\mathbb{H}$. So $\mathrm{O}_\vartheta(\mathrm{E}_\mathbb{E}(\mathbb{H})/\!/\mathbb{D})$ is a symmetric thin closed subset of $\mathbb{H}/\!/\mathbb{D}$. So Lemma \ref{L;Lemma2.6} implies that ${\mathrm{O}_\vartheta(\mathrm{E}_\mathbb{E}(\mathbb{H})/\!/\mathbb{D})^\gamma}$ is an elementary abelian $2$-group. For the remaining part, it suffices to compute
$\mathrm{r}_2(\mathrm{O}_\vartheta(\mathrm{E}_\mathbb{E}(\mathbb{H})/\!/\mathbb{D}))$. For any $r\in\mathrm{E}_\mathbb{E}(\mathbb{H})$, (H2) implies that $r^\mathbb{D}\in\mathrm{O}_\vartheta(\mathrm{E}_\mathbb{E}(\mathbb{H})/\!/\mathbb{D})$ if and only if $\{q_{a,b,c}^\mathbb{D}\!: a\!\in\![7,9], b\!\in\![p(a-1)\!+\!1, p(a)], c\!\in\![1,2],
q_{a,b,c}\!\in\!\mathbb{S}_{7,8,9}(r)\}\!\!\subseteq\!\!\mathrm{O}_\vartheta(\mathrm{E}_\mathbb{E}(\mathbb{H})/\!/\mathbb{D})$. Lemma
\ref{L;Lemma4.11} thus implies that the symmetric closed subset $\mathrm{O}_\vartheta(\mathrm{E}_\mathbb{E}(\mathbb{H})/\!/\mathbb{D})$ of $\mathbb{H}/\!/\mathbb{D}$ is generated by the union of $\{q_{a,b,1}^\mathbb{D}\!:a\!\in\![7,8], b\in[p(a-1)+1,p(a)],q_{a,b,1}\notin\mathbb{F}_{8,\cup}\cup\mathbb{D}\}$ and
$\{q_{a,b,2}^\mathbb{D}:a\in[7,9]\setminus\{8\}, b\in[p(a-1)+1,p(a)],q_{a,b,1}\in\mathbb{D}\}$. By combining Lemmas \ref{L;Lemma4.9}, \ref{L;Lemma2.4}, and \ref{L;Lemma2.12}, $\mathrm{O}_\vartheta(\mathrm{E}_\mathbb{E}(\mathbb{H})/\!/\mathbb{D})$ is thus a set of $2^{p_7+p_8-\mathrm{s}(\mathbb{F}_{8,+})-\mathrm{i}_8(\mathbb{D})+\mathrm{i}_9(\mathbb{D})}$ elements.
So $\mathrm{r}_2(\mathrm{O}_\vartheta(\mathrm{E}_\mathbb{E}(\mathbb{H})/\!/\mathbb{D}))\!=\!p_7+p_8-\mathrm{s}(\mathbb{F}_{8,+})-\mathrm{i}_8(\mathbb{D})+\mathrm{i}_9(\mathbb{D})$. The desired lemma follows.
\end{proof}
\begin{lem}\label{L;Lemma4.13}
Assume that $r\in\mathbb{N}_0$, $\mathbb{F}\subseteq\mathbb{H}$, $\mathbb{E}=\mathbb{G}_{[7,9]}\setminus\mathbb{F}_{8,\cup}$, $\mathbb{D}\in\mathrm{J}(\mathrm{E}_\mathbb{E}(\mathbb{H}))$, and $\mathbb{C}\subseteq\mathbb{H}/\!/\mathbb{D}$. Then $\mathbb{C}$ is a thin closed subset of $\mathbb{H}/\!/\mathbb{D}$ in $\mathrm{O}_\vartheta(\mathrm{E}_\mathbb{E}(\mathbb{H})/\!/\mathbb{D})$ that contains a $r$-element subset of $\{q_{a,b,1}^\mathbb{D}:a\in[7,8],b\in[p(a-1)+1,p(a)],q_{a,b,1}\notin\mathbb{F}_{8,\cup}\cup\mathbb{D}\}$ if and only if $\mathbb{C}^\gamma$ is a subgroup of the elementary abelian $2$-group
$\mathrm{O}_\vartheta(\mathrm{E}_\mathbb{E}(\mathbb{H})/\!/\mathbb{D})^\gamma$ that contains a $r$-element subset of $\{\{q_{a,b,1}^\mathbb{D}\}\!:\!a\!\in\![7,8], b\!\in\![p(a-1)+1,p(a)],q_{a,b,1}\!\notin\!\mathbb{F}_{8,\cup}\!\cup\!\mathbb{D}\}$.
\end{lem}
\begin{proof}
The desired lemma follows from an application of Lemmas \ref{L;Lemma4.12} and \ref{L;Lemma2.6}.
\end{proof}
\begin{lem}\label{L;Lemma4.14}
Assume that $\mathbb{F}\subseteq\mathbb{H}$, $\mathbb{E}=\mathbb{G}_{[7,9]}\setminus\mathbb{F}_{8,\cup}$, $\mathbb{D}\in \mathrm{J}(\mathrm{E}_\mathbb{E}(\mathbb{H}))$, and $\mathbb{C}$ is a closed subset of $\mathbb{H}/\!/\mathbb{D}$ generated by $\{q_{a,b,1}^\mathbb{D}:a\in[7,8], b\in[p(a-1)+1,p(a)],q_{a,b,1}\notin\mathbb{F}_{8,\cup}\cup\mathbb{D}\}$. Then
$\mathbb{C}$ is a thin closed subset of $\mathbb{H}/\!/\mathbb{D}$ in $\mathrm{O}_\vartheta(\mathrm{E}_\mathbb{E}(\mathbb{H})/\!/\mathbb{D})$ and $\mathbb{C}^\gamma$ is a subgroup of the elementary abelian $2$-group $\mathrm{O}_\vartheta(\mathrm{E}_\mathbb{E}(\mathbb{H})/\!/\mathbb{D})^\gamma$, \!where $\mathrm{r}_2(\mathbb{C})\!=\!p_7\!+\!p_8\!-\!\mathrm{s}(\mathbb{F}_{8,+})\!-\!\mathrm{i}_7(\mathbb{D})\!-\!\mathrm{i}_8(\mathbb{D})$.
In particular, $\{q_{a,b,1}^\mathbb{D}:a\in[7,8], b\in[p(a-1)+1,p(a)],q_{a,b,1}\notin\mathbb{F}_{8,\cup}\cup\mathbb{D}\}$ is a set of
$\mathrm{r}_2(\mathbb{C})$ elements and $p_7+p_8-\mathrm{s}(\mathbb{F}_{8,+})-\mathrm{i}_7(\mathbb{D})-\mathrm{i}_8(\mathbb{D})\in
[0,p_7+p_8-\mathrm{s}(\mathbb{F}_{8,+})-\mathrm{i}_8(\mathbb{D})+\mathrm{i}_9(\mathbb{D})]$.
\end{lem}
\begin{proof}
The combination of the above hypotheses, Lemmas \ref{L;Lemma4.11}, and \ref{L;Lemma4.12} implies that $\mathbb{C}$ is a thin closed subset of $\mathbb{H}/\!/\mathbb{D}$ in $\mathrm{O}_\vartheta(\mathrm{E}_\mathbb{E}(\mathbb{H})/\!/\mathbb{D})$. By Lemma \ref{L;Lemma4.13}, $\mathbb{C}^\gamma$ is thus a subgroup of the elementary abelian $2$-group $\mathrm{O}_\vartheta(\mathrm{E}_\mathbb{E}(\mathbb{H})/\!/\mathbb{D})^\gamma$. By combining Lemmas \ref{L;Lemma4.9},
\ref{L;Lemma2.4}, and \ref{L;Lemma2.12}, $\{q_{a,b,1}^\mathbb{D}:a\in[7,8],
b\in[p(a-1)+1,p(a)],q_{a,b,1}\notin\mathbb{F}_{8,\cup}\cup\mathbb{D}\}$ is a set of $p_7+p_8-\mathrm{s}(\mathbb{F}_{8,+})-\mathrm{i}_7(\mathbb{D})-\mathrm{i}_8(\mathbb{D})$ elements and $\mathbb{C}$ is a set of
$2^{p_7+p_8-\mathrm{s}(\mathbb{F}_{8,+})-\mathrm{i}_7(\mathbb{D})-\mathrm{i}_8(\mathbb{D})}$ elements. So $\mathrm{r}_2(\mathbb{C})=p_7+p_8-\mathrm{s}(\mathbb{F}_{8,+})-\mathrm{i}_7(\mathbb{D})-\mathrm{i}_8(\mathbb{D})$. The first statement thus follows from the above discussion. The desired lemma follows from the first statement.
\end{proof}
\begin{lem}\label{L;Lemma4.15}
Assume that $r\in\mathbb{N}_0$, $\mathbb{F}\subseteq\mathbb{H}$, $\mathbb{E}=\mathbb{G}_{[7,9]}\setminus\mathbb{F}_{8,\cup}$, and $\mathbb{D}\in \mathrm{J}(\mathrm{E}_\mathbb{E}(\mathbb{H}))$. Assume that $\mathbb{C}\subseteq\{q_{a,b,1}^\mathbb{D}: a\in[7,8], b\in[p(a-1)+1,p(a)],q_{a,b,1}\notin\mathbb{F}_{8,\cup}\cup\mathbb{D}\}$. Assume that $\mathbb{C}$ is a set of $r$ elements. Then $r\in[0, p_7+p_8-\mathrm{s}(\mathbb{F}_{8,+})-\mathrm{i}_7(\mathbb{D})-\mathrm{i}_8(\mathbb{D})]$. Moreover,
the set of the thin closed subsets of $\mathbb{H}/\!/\mathbb{D}$ in $\mathrm{O}_\vartheta(\mathrm{E}_\mathbb{E}(\mathbb{H})/\!/\mathbb{D})$ that contain the $r$-element set $\mathbb{C}$ is a set of $\mathrm{n}(2, p_7+p_8-\mathrm{s}(\mathbb{F}_{8,+})-\mathrm{i}_8(\mathbb{D})+\mathrm{i}_9(\mathbb{D})-r)$ elements.
\end{lem}
\begin{proof}
The first statement follows from Lemma \ref{L;Lemma4.14}. Lemma \ref{L;Lemma4.12} implies that the elementary abelian $2$-group $\mathrm{O}_\vartheta(\mathrm{E}_\mathbb{E}(\mathbb{H})/\!/\mathbb{D})^\gamma$ can be regarded as a linear space of dimension $p_7+p_8-\mathrm{s}(\mathbb{F}_{8,+})-\mathrm{i}_8(\mathbb{D})+\mathrm{i}_9(\mathbb{D})$ over a field of two elements. Lemma \ref{L;Lemma4.14} implies that $\mathbb{C}$ is a linearly independent subset of the linear space $\mathrm{O}_\vartheta(\mathrm{E}_\mathbb{E}(\mathbb{H})/\!/\mathbb{D})^\gamma$. So the number of all subgroups of the elementary abelian $2$-group $\mathrm{O}_\vartheta(\mathrm{E}_\mathbb{E}(\mathbb{H})/\!/\mathbb{D})^\gamma$ that contain $\mathbb{C}$ is $\mathrm{n}(2, p_7+p_8-\mathrm{s}(\mathbb{F}_{8,+})-\mathrm{i}_8(\mathbb{D})+\mathrm{i}_9(\mathbb{D})-r)$. The desired formula thus follows from the above discussion and Lemma \ref{L;Lemma4.13}. The desired lemma follows.
\end{proof}
\begin{lem}\label{L;Lemma4.16}
Assume that $\mathbb{F}\subseteq\mathbb{H}$, $\mathbb{E}=\mathbb{G}_{[7,9]}\setminus\mathbb{F}_{8,\cup}$, and $\mathbb{D}\in \mathrm{J}(\mathrm{E}_\mathbb{E}(\mathbb{H}))$. Then the set of the thin closed subsets of
$\mathbb{H}/\!/\mathbb{D}$ in $\mathrm{O}_\vartheta(\mathrm{E}_\mathbb{E}(\mathbb{H})/\!/\mathbb{D})$ that have the empty intersection with $\{q_{a,b,1}^\mathbb{D}: a\in[7,8], b\in[p(a-1)+1,p(a)],\ q_{a,b,1}\notin\mathbb{F}_{8,\cup}\cup\mathbb{D}\}$ is a set of $\mathrm{n}(2, p_7+p_8-\mathrm{s}(\mathbb{F}_{8,+})-\mathrm{i}_8(\mathbb{D})+\mathrm{i}_9(\mathbb{D}), p_7+p_8-\mathrm{s}(\mathbb{F}_{8,+})-\mathrm{i}_7(\mathbb{D})-\mathrm{i}_8(\mathbb{D}))$ elements.
\end{lem}
\begin{proof}
If $r\in\{q_{a,b,1}^\mathbb{D}: a\in[7,8], b\in[p(a-1)+1,p(a)],\ q_{a,b,1}\notin\mathbb{F}_{8,\cup}\cup\mathbb{D}\}$, let
$\mathbb{C}_r$ be the set of the thin closed subsets of $\mathbb{H}/\!/\mathbb{D}$ in
$\mathrm{O}_\vartheta(\mathrm{E}_\mathbb{E}(\mathbb{H})/\!/\mathbb{D})$ that do not contain the element $r$. Therefore it suffices to compute the cardinality of the intersection of all sets in $\{\mathbb{C}_a: a\in\{q_{b,c,1}^\mathbb{D}: b\in[7,8], c\in[p(b-1)+1,p(b)],\ q_{b,c,1}\notin\mathbb{F}_{8,\cup}\cup\mathbb{D}\}\}$. The desired lemma follows from Lemma \ref{L;Lemma4.15} and the Inclusion-Exclusion Principal.
\end{proof}
\begin{lem}\label{L;Lemma4.17}
Assume that $r\in\mathrm{E}_8(\mathbb{H})$, $\mathbb{S}_8(r)$ is a set of $\mathrm{s}(r)$ elements, $\langle r\rangle\subseteq\mathbb{F}\subseteq\mathbb{H}$, $\mathbb{E}=\mathbb{G}_{[7,9]}\setminus\mathbb{F}_{8,\cup}$,
$\mathbb{D}\in\mathrm{J}(\mathrm{E}_\mathbb{E}(\mathbb{H}))$, $\mathbb{C}$ is a thin closed subset of $\mathbb{H}/\!/\mathbb{D}$ in $\mathrm{O}_\vartheta(\mathrm{E}_\mathbb{E}(\mathbb{H})/\!/\mathbb{D})$, and
$\mathbb{B}=\langle r\rangle\{a: \exists\ b^\mathbb{D}\in\mathbb{C}, a\in b^\mathbb{D}\}$. Then $\mathbb{B}$ is a closed subset of $\mathbb{H}$ in $\mathrm{E}_{7,8,9}(\mathbb{H})$, $\mathbb{B}_{8,+}=\langle r\rangle$,  $\mathbb{B}_{8,-}=\{a:\exists \ b^\mathbb{D}\in\mathbb{C}, a\in b^\mathbb{D}\}$, and $\mathbb{B}_{8,-}/\!/\mathbb{D}=\mathbb{C}$. Moreover, assume that $\{q_{a,b,1}^\mathbb{D}:a\in[7,8], b\in[p(a-1)+1, p(a)], q_{a,b,1}\notin\mathbb{F}_{8,\cup}\cup\mathbb{D}\}\cap\mathbb{C}\!=\!\varnothing$. Then $\mathrm{I}(\mathbb{B}_{8,-})=\mathbb{D}$.
\end{lem}
\begin{proof}
Notice that $\mathbb{D}=e^\mathbb{D}\subseteq\{a: \exists\ b^\mathbb{D}\in\mathbb{C}, a\in b^\mathbb{D}\}^*=\{a: \exists\ b^\mathbb{D}\in\mathbb{C}, a\in b^\mathbb{D}\}$ and $\{a: \exists\ b^\mathbb{D}\in\mathbb{C}, a\in b^\mathbb{D}\}^2\subseteq\{a: \exists\ b^\mathbb{D}\in\mathbb{C}, a\in b^\mathbb{D}\}$ by the above hypotheses and (H2). By Lemma \ref{L;Lemma2.3}, $\mathbb{B}$ is a closed subset of $\mathbb{H}$ in $\mathrm{E}_{7,8,9}(\mathbb{H})$. Notice that $\mathbb{B}_{8,+}=\langle r\rangle$ and $\mathbb{B}_{8,-}=\{a:\exists \ b^\mathbb{D}\in\mathbb{C}, a\in b^\mathbb{D}\}$ by combining
the above hypotheses, Lemmas \ref{L;Lemma4.3}, \ref{L;Lemma4.2}, \ref{L;Lemma4.7}, \ref{L;Lemma2.12}, and (H2). For any $s\in\mathbb{B}_{8,-}$, notice that $s^\mathbb{D}=t^\mathbb{D}$ for a unique $t^\mathbb{D}\in\mathbb{C}$. The first statement thus follows. For any $s\in[7,9]$ and $t\in[p(s-1)+1, p(s)]$, Lemma \ref{L;Lemma2.12} and (H2) imply that $q_{s,t,1}^\mathbb{D}\in\mathbb{C}$
only if $q_{s,t,1}\in\mathrm{E}_\mathbb{E}(\mathbb{H})$ and $q_{s,t,1}\notin\mathbb{F}_{8,\cup}$. For any $s\in[7,9]$ and $t\in[p(s-1)+1, p(s)]$, $q_{s,t,1}\in\mathrm{I}(\{a: \exists\ b^\mathbb{D}\in\mathbb{C}, a\in b^\mathbb{D}\})$ only if $\{q_{s,t,1}^\mathbb{D}\}\subseteq\mathbb{C}\subseteq\mathrm{O}_\vartheta(\mathrm{E}_\mathbb{E}(\mathbb{H})/\!/\mathbb{D})$. The above hypotheses and Lemma \ref{L;Lemma4.11} imply that
$\mathrm{I}(\{a: \exists\ b^\mathbb{D}\!\in\!\mathbb{C}, a\!\in\! b^\mathbb{D}\})\!\subseteq\!\mathbb{D}$. The desired lemma follows from the first statement.
\end{proof}
\begin{lem}\label{L;Lemma4.18}
Assume that $r\in[1,10]$ and $\{s_1, s_2,\ldots, s_r\}\subseteq[1, 10]$. Assume that $\mathbb{F}\subseteq\mathbb{H}$. Assume that $t\in\mathbb{F}_{s_1, s_2,\ldots, s_r,-}$. Then $\mathbb{S}_{s_1, s_2,\ldots, s_r}(t)=\mathrm{O}_\vartheta(\mathbb{S}_{s_1, s_2,\ldots, s_r}(t))$. In particular, \!for the case $r\!=\!1$ and $s_1\!=\!8$,
$\mathbb{S}_8(t)\!=\!\mathrm{O}_\vartheta(\mathbb{S}_8(t))\!\subseteq\!\{q_{8, a, 1}\!: a\!\in\![p(7)+1, p(8)]\}$.
\end{lem}
\begin{proof}
The desired lemma follows from the above hypotheses and Table \eqref{Table;8}.
\end{proof}
\begin{lem}\label{L;Lemma4.19}
Assume that $\mathbb{F}$ is a closed subset of $\mathbb{H}$ in $\mathrm{E}_{7,8,9}(\mathbb{H})$, $\mathbb{E}=\mathbb{G}_{[7,9]}\setminus\mathbb{F}_{8,\cup}$, $r\in[7,8]$, $s\in[p(r-1)+1,p(r)]$, and $q_{r,s,1}\notin\mathrm{I}(\mathbb{F}_{8,-})$. Then $q_{r,s,1}^{\mathrm{I}(\mathbb{F}_{8,-})}\notin\mathbb{F}_{8,-}/\!/\mathrm{I}(\mathbb{F}_{8,-})$. Moreover,
$\mathbb{F}_{8,-}/\!/\mathrm{I}(\mathbb{F}_{8,-})$ is a thin closed subset of $\mathbb{H}/\!/\mathrm{I}(\mathbb{F}_{8,-})$ in
$\mathrm{O}_\vartheta(\mathrm{E}_\mathbb{E}(\mathbb{H})/\!/\mathrm{I}(\mathbb{F}_{8,-}))$.
\end{lem}
\begin{proof}
By (H2), notice that $q_{r,s,1}\mathrm{I}(\mathbb{F}_{8,-})\subseteq\mathbb{F}_{8,-}$ only if $q_{r,s,1}\in\mathrm{I}(\mathbb{F}_{8,-})$. The first statement thus follows. Lemma \ref{L;Lemma4.8} implies that $\mathbb{F}_{8,-}/\!/\mathrm{I}(\mathbb{F}_{8,-})$ is a closed subset of $\mathbb{H}/\!/\mathrm{I}(\mathbb{F}_{8,-})$ in $\mathrm{E}_\mathbb{E}(\mathbb{H})/\!/\mathrm{I}(\mathbb{F}_{8,-})$. Assume that $t\in\mathbb{F}_{8,-}$. By Lemma \ref{L;Lemma2.12} and (H2), there are $u_7\in\mathrm{E}_7(\mathbb{H})$, $u_8\in\mathrm{E}_8(\mathbb{H})$, and $u_9\in\mathrm{E}_9(\mathbb{H})$ such that
$\{t\}=u_7u_8u_9$. Notice that $u_8^2=\{e\}\subseteq\mathrm{I}(\mathbb{F}_{8,-})$ by combining Lemma \ref{L;Lemma4.18}, Table \eqref{Table;8}, and (H2). Lemma \ref{L;Lemma4.1} and (H2) thus imply that
$t^2=(u_7u_8u_9)^2=u_7^2u_8^2u_9^2\subseteq\mathrm{I}(\mathbb{F}_{8,-})$. Notice that $t^*=t$. This thus implies that
$(t^{\mathrm{I}(\mathbb{F}_{8,-})})^*t^{\mathrm{I}(\mathbb{F}_{8,-})}=(t^{\mathrm{I}(\mathbb{F}_{8,-})})^2=\{e^{\mathrm{I}(\mathbb{F}_{8,-})}\}$. As $t$ is arbitrarily chosen from $\mathbb{F}_{8,-}$, notice that $\mathbb{F}_{8,-}/\!/\mathrm{I}(\mathbb{F}_{8,-})$ is also a thin closed subset of $\mathbb{H}/\!/\mathrm{I}(\mathbb{F}_{8,-})$ in
$\mathrm{O}_\vartheta(\mathrm{E}_\mathbb{E}(\mathbb{H})/\!/\mathrm{I}(\mathbb{F}_{8,-}))$.
The desired lemma follows from the above discussion.
\end{proof}
\begin{lem}\label{L;Lemma4.20}
Assume that $\mathbb{F}$ is a closed subset of $\mathbb{H}$ in $\mathrm{E}_{7,8,9}(\mathbb{H})$. Assume that $\mathbb{E}\!=\!\mathbb{G}_{[7,9]}\!\setminus\!\mathbb{F}_{8,\cup}$. Then there are a unique $\mathbb{D}\in\mathrm{J}(\mathrm{E}_\mathbb{E}(\mathbb{H}))$ and a unique thin closed subset $\mathbb{C}$ of $\mathbb{H}/\!/\mathbb{D}$ in $\mathrm{O}_\vartheta(\mathrm{E}_\mathbb{E}(\mathbb{H})/\!/\mathbb{D})$ such that $\mathbb{F}_{8,-}=\{a: \exists\ b^\mathbb{D}\in\mathbb{C}, a\in b^\mathbb{D}\}$, $\mathrm{I}(\mathbb{F}_{8,-})=\mathbb{D}$, $\mathbb{F}_{8,-}/\!/\mathrm{I}(\mathbb{F}_{8,-})\!=\!\mathbb{C}$, and $\{q_{a,b,1}^\mathbb{D}\!:a\!\in\![7,8], b\!\in\![p(a-1)+1, p(a)], q_{a,b,1}\notin\mathbb{F}_{8,\cup}\cup\mathbb{D}\}\cap\mathbb{C}\!=\!\varnothing$.
\end{lem}
\begin{proof}
Assume that $\mathbb{D}=\mathrm{I}(\mathbb{F}_{8,-})$ and $\mathbb{C}=\mathbb{F}_{8,-}/\!/\mathrm{I}(\mathbb{F}_{8,-})$. Notice that $\mathbb{D}\in\mathrm{J}(\mathrm{E}_\mathbb{E}(\mathbb{H}))$. Lemma \ref{L;Lemma4.19} implies that $\{q_{a,b,1}^\mathbb{D}\!:\!a\!\in\![7,8], b\!\in\![p(a-1)+1, p(a)],
q_{a,b,1}\!\notin\!\mathbb{F}_{8,\cup}\!\cup\!\mathbb{D}\}\cap\mathbb{C}\!=\!\varnothing$. Lemma \ref{L;Lemma4.19} also implies that $\mathbb{C}$ is a thin closed subset of $\mathbb{H}/\!/\mathbb{D}$ in $\mathrm{O}_\vartheta(\mathrm{E}_\mathbb{E}(\mathbb{H})/\!/\mathbb{D})$. Lemma \ref{L;Lemma4.17} thus implies that $\mathbb{F}_{8,-}/\!/\mathrm{I}(\mathbb{F}_{8,-})=\mathbb{C}=\{a: \exists\ b^\mathbb{D}\in\mathbb{C}, a\in b^\mathbb{D}\}/\!/\mathbb{D}$. Lemma \ref{L;Lemma2.9} thus implies that $\mathbb{F}_{8,-}=\{a: \exists\ b^\mathbb{D}\in\mathbb{C}, a\in b^\mathbb{D}\}$. Notice that the choices of $\mathbb{D}$ and $\mathbb{C}$ are unique. The desired lemma follows from the above discussion.
\end{proof}
We are now ready to list the main result of this section in the following theorem:
\begin{thm}\label{T;Theorem4.21}
Assume that $\mathbb{F}\subseteq\mathbb{H}$ and $\mathbb{E}=\mathbb{G}_{[7,9]}\setminus\mathbb{F}_{8,\cup}$. Then $\mathbb{F}$ is a closed subset of $\mathbb{H}$ in $\mathrm{E}_{7,8,9}(\mathbb{H})$ if and only if there are $r\in\mathrm{E}_8(\mathbb{H}), \mathbb{D}\in\mathrm{J}(\mathrm{E}_\mathbb{E}(\mathbb{H}))$, and $\mathbb{C}\subseteq\mathbb{H}/\!/\mathbb{D}$ such that
$\mathbb{F}=\langle r\rangle\{a: \exists\ b^\mathbb{D}\in\mathbb{C}, a\in b^\mathbb{D}\}$, $\mathbb{F}_{8,+}=\langle r\rangle$,
$\mathbb{S}_8(r)$ is a set of $\mathrm{s}(r)$ elements, $\{\{q_{a,b,1}^\mathbb{D}\}\!:\! a\!\in\![7,8], b\!\in\![p(a\!-\!1)\!+\!1, p(a)], q_{a,b,1}\!\notin\!\mathbb{F}_{8,\cup}\cup\mathbb{D}\}\!\cap\!\mathbb{C}^\gamma\!=\!\varnothing$,
$\mathbb{C}^\gamma$ is a subgroup of the elementary abelian $2$-group $\mathrm{O}_\vartheta(\mathrm{E}_\mathbb{E}(\mathbb{H})/\!/\mathbb{D})^\gamma, \mathbb{F}_{8,-}\!\!=\!\!\{a\!:\! \exists\ b^\mathbb{D}\!\in\!\mathbb{C}, a\!\in\! b^\mathbb{D}\}, \mathrm{I}(\mathbb{F}_{8,-})\!=\!\mathbb{D}$,
and $\mathbb{F}_{8,-}/\!/\mathrm{I}(\mathbb{F}_{8,-})\!=\!\mathbb{C}$. \!Moreover, \!the number of all closed subsets of $\mathbb{
H}$ in $\!\mathrm{E}_{7,8,9}(\mathbb{H})$ is
$$\sum_{s=0}^{p_7}\sum_{t=0}^{p_8}\sum_{u=0}^{p_8-t}\sum_{v=0}^{p_9}\binom{p_7}{s}\binom{p_8}{t}\binom{p_8\!-\!t}{u}\binom{p_9}{v}
\mathrm{n}(2,p_7+p_8-t-u+v,p_7+p_8-s-t-u).$$
\end{thm}
\begin{proof}
If $\mathbb{F}$ is a closed subset of $\mathbb{H}$ in $\mathrm{E}_{7,8,9}(\mathbb{H})$, one direction of the first statement follows from combining Lemmas \ref{L;Lemma4.7}, \ref{L;Lemma4.6}, \ref{L;Lemma4.3}, \ref{L;Lemma4.20}, and \ref{L;Lemma4.13}. The other direction of the first statement follows from Lemmas \ref{L;Lemma4.13} and \ref{L;Lemma4.17}. The first statement thus follows.
If $\mathbb{B}$ and $\mathbb{F}$ are closed subsets of $\mathbb{H}$ in $\mathrm{E}_{7,8,9}(\mathbb{H})$, Lemma \ref{L;Lemma4.7} implies that $\mathbb{B}=\mathbb{F}$ if and only if $\mathbb{B}_{8,+}=\mathbb{F}_{8,+}$ and $\mathbb{B}_{8,-}=\mathbb{F}_{8,-}$. The desired theorem follows from combining the first statement, Lemmas \ref{L;Lemma4.13}, \ref{L;Lemma4.17}, \ref{L;Lemma4.4}, \ref{L;Lemma4.5}, \ref{L;Lemma4.20}, \ref{L;Lemma4.10}, and \ref{L;Lemma4.16}.
\end{proof}
We end this section with two corollaries and an example related to Theorem \ref{T;Theorem4.21}.
\begin{cor}\label{C;Corollary4.22}
Assume that $\mathbb{F}$ is a closed subset of $\mathbb{H}$. Then $\mathrm{O}^\vartheta(\mathbb{F})\!=\!\mathbb{F}_{8,+}\mathrm{O}^\vartheta(\mathbb{F}_{8,-})$.
Moreover, $\mathbb{F}\subseteq\mathrm{E}_{7,8,9}(\mathbb{H})$ only if $\mathbb{F}_{8,+}\mathrm{I}(\mathbb{F}_{8,-})$ is a strongly normal closed subset of $\mathbb{F}$.
\end{cor}
\begin{proof}
Lemma \ref{L;Lemma4.8} implies that $\mathbb{F}_{8,-}$ is a closed subset of $\mathbb{H}$. Lemmas \ref{L;Lemma4.6} and \ref{L;Lemma2.8} imply that $\mathbb{F}_{8,+}\mathrm{O}^\vartheta(\mathbb{F}_{8,-})\subseteq\mathrm{O}^\vartheta(\mathbb{F})\subseteq\mathbb{F}$.
Lemma \ref{L;Lemma2.3} thus implies that $\mathbb{F}_{8,+}\mathrm{O}^\vartheta(\mathbb{F}_{8,-})$ is a closed subset of $\mathbb{H}$ in $\mathbb{F}$. Assume that $r\in\mathbb{F}$. Lemma \ref{L;Lemma4.7} implies that $r\in st$ for some $s\in\mathbb{F}_{8,+}$ and $t\in\mathbb{F}_{8,-}$. So $r^*\mathbb{F}_{8,+}\mathrm{O}^\vartheta(\mathbb{F}_{8,-})r\subseteq s^*\mathbb{F}_{8,+}st^*\mathrm{O}^\vartheta(\mathbb{F}_{8,-})t\subseteq\mathbb{F}_{8,+}\mathrm{O}^\vartheta(\mathbb{F}_{8,-})$ by
Lemma \ref{L;Lemma2.8}. As $r$ is arbitrarily chosen from $\mathbb{F}$, notice that $\mathbb{F}_{8,+}\mathrm{O}^\vartheta(\mathbb{F}_{8,-})$ is a strongly normal closed subset of $\mathbb{F}$. Lemma \ref{L;Lemma2.7} thus implies that $\mathrm{O}^\vartheta(\mathbb{F})\subseteq\mathbb{F}_{8,+}\mathrm{O}^\vartheta(\mathbb{F}_{8,-})$. The first statement thus follows. Assume that $\mathbb{F}\subseteq\mathrm{E}_{7,8,9}(\mathbb{H})$ and $u\in\mathbb{F}_{8,-}$. As $u^*=u$, Theorem \ref{T;Theorem4.21} and (H2) imply that $u^*u=u^2\subseteq\mathrm{I}(\mathbb{F}_{8,-})$. As $u$ is arbitrarily chosen from $\mathbb{F}_{8,-}$, notice that $\mathrm{O}^\vartheta(\mathbb{F}_{8,-})\subseteq\mathrm{I}(\mathbb{F}_{8,-})$ and $\mathrm{O}^\vartheta(\mathbb{F})=\mathbb{F}_{8,+}\mathrm{O}^\vartheta(\mathbb{F}_{8,-})\subseteq\mathbb{F}_{8,+}\mathrm{I}(\mathbb{F}_{8,-})$
by Lemma \ref{L;Lemma2.8} and the first statement. As Lemmas \ref{L;Lemma4.6} and \ref{L;Lemma2.3} imply that $\mathbb{F}_{8,+}\mathrm{I}(\mathbb{F}_{8,-})$ is also a closed subset of $\mathbb{H}$ in $\mathbb{F}$, the desired corollary follows from Lemma \ref{L;Lemma2.7}.
\end{proof}
\begin{cor}\label{C;Corollary4.23}
Assume that $\mathbb{F}$ is a closed subset of $\mathbb{H}$. Then $\mathbb{F}\subseteq\mathrm{E}_{7,8,9}(\mathbb{H})$ only if
$\mathbb{F}_{8,+}\mathrm{O}^\vartheta(\mathrm{I}(\mathbb{F}_{8,-}))\subseteq\mathrm{O}^\vartheta(\mathbb{F})\subseteq\mathbb{F}_{8,+}\mathrm{I}(\mathbb{F}_{8,-})$. Moreover, $\mathrm{O}^\vartheta(\mathrm{E}_{7,8,9}(\mathbb{H}))\!=\!\mathrm{E}_8(\mathbb{H})\mathrm{I}(\mathrm{E}_{7,9}(\mathbb{H}))$.
\end{cor}
\begin{proof}
The first statement follows from combining Corollary \ref{C;Corollary4.22}, Lemmas \ref{L;Lemma2.8}, and \ref{L;Lemma2.7}.
As $r^*=r$ for any $r\in\mathrm{E}_{7,8,9}(\mathbb{H})$, $\mathrm{E}_{7,8,9}(\mathbb{H})_{8,+}\!=\!\mathrm{E}_8(\mathbb{H})$,
$\mathrm{E}_{7,8,9}(\mathbb{H})_{8,-}\!=\!\mathrm{E}_{7,9}(\mathbb{H})$, and $\mathrm{E}_8(\mathbb{H})\mathrm{I}(\mathrm{E}_{7,9}(\mathbb{H}))\!\subseteq\!\mathrm{E}_8(\mathbb{H})\mathrm{O}^\vartheta(\mathrm{E}_{7,9}(\mathbb{H}))$ by combining Tables \eqref{Table;7}, \eqref{Table;9}, and Lemma \ref{L;Lemma2.8}.  The desired corollary follows from Corollary \ref{C;Corollary4.22} and the first statement.
\end{proof}
\begin{eg}\label{E;Example4.24}
Assume that $p(1)=0$, $p(r)=1$, $p(s)=2$, $p(9)=3$, and $p(10)=4$ for any $r\in[2,6]$ and $s\in[7,8]$. By Example \ref{E;Example3.17} and Theorem \ref{T;Theorem4.21}, notice that the number of all closed subsets of $\mathbb{H}$ in $\mathrm{E}_{7, 8,9}(\mathbb{H})$ is eleven. Moreover, Theorem \ref{T;Theorem4.21} also implies that the closed subsets of $\mathbb{H}$ in $\mathrm{E}_{7,8,9}(\mathbb{H})$ are $\{e\}$, $\langle q_{7,2,1}\rangle$, $\langle q_{9,3,1}\rangle$, $\mathbb{G}_2, \mathbb{G}_3, \langle q_{7,2,1}q_{9,3,1}\rangle$, $\langle q_{7,2,1}q_{9,3,2}\rangle$, $\langle q_{7,2,1}, q_{9,3,2}\rangle$, $\langle q_{7,2,2}q_{9,3,1}\rangle$, $\langle q_{7,2,2}q_{9,3,2}\rangle$, and $\mathrm{E}_{7,8,9}(\mathbb{H})$.
\end{eg}
\section{Presentation of main results}
In this section, we present the main results of this paper and their proofs. We determine all closed subsets, all strongly normal closed subsets, and all nilpotent closed subsets of $\mathbb{H}$. Moreover, we explicitly deduce the numbers of all closed subsets, all strongly normal closed subsets, and all nilpotent closed subsets of $\mathbb{H}$. For our purposes, we study the mentioned objects successively in the following presentation:
\begin{lem}\label{L;Lemma5.1}
Assume that $\mathbb{F}$ is a closed subset of $\mathbb{H}$. Then $\mathbb{F}=\mathrm{E}^{7,8,9}(\mathbb{F})\mathrm{E}_{7,8,9}(\mathbb{F})$. Moreover, assume that $\mathbb{F}\subseteq\mathrm{E}^{7,8,9}(\mathbb{H})$ and $\mathbb{E}$ is a closed subset of $\mathbb{H}$ in $\mathrm{E}_{7,8,9}(\mathbb{H})$. Then there is a unique closed subset $\mathbb{D}$ of $\mathbb{H}$ such that $\mathrm{E}^{7,8,9}(\mathbb{D})\ =\ \mathbb{F}$ and $\mathrm{E}_{7,8,9}(\mathbb{D})\ =\ \mathbb{E}$.
\end{lem}
\begin{proof}
Notice that $\mathbb{F}=(\prod_{r=1}^6\mathrm{E}_r(\mathbb{F}))\mathrm{E}_{10}(\mathbb{F})\mathrm{E}_{7,8,9}(\mathbb{F})\subseteq\mathrm{E}^{7,8,9}(\mathbb{F})\mathrm{E}_{7,8,9}(\mathbb{F})\subseteq\mathbb{F}$
by Lemma \ref{L;Lemma3.7}. The first statement follows. For the remaining statement, notice that $\mathbb{F}=(\prod_{r=1}^6\mathrm{E}_r(\mathbb{F}))\mathrm{E}_{10}(\mathbb{F})$ by Lemma \ref{L;Lemma3.7}.
By Lemma \ref{L;Lemma3.8}, there is a closed subset $\mathbb{D}$ of $\mathbb{H}$ such that $\mathrm{E}_r(\mathbb{D})=\mathrm{E}_r(\mathbb{F})$ and $\mathrm{E}_{7,8,9}(\mathbb{D})=\mathbb{E}$ for any
$r\in[1,6]\cup\{10\}$. As $\mathrm{E}_r(\mathrm{E}^{7,8,9}(\mathbb{D}))=\mathrm{E}_r(\mathbb{D})$ for any $r\in[1,6]\cup\{10\}$, $\mathrm{E}^{7,8,9}(\mathbb{D})=\mathbb{F}$ by Lemma \ref{L;Lemma3.7}. The desired lemma follows as the uniqueness of $\mathbb{D}$ follows from the first statement.
\end{proof}
We are now ready to present the first main result of this paper and an example.
\begin{thm}\label{T;TheoremA}
Assume that $\mathbb{F}\subseteq\mathbb{H}$ and $\mathbb{E}=\mathbb{G}_{[7,9]}\setminus\mathrm{E}_{7,8,9}(\mathbb{F})_{8,\cup}$. Then $\mathbb{F}$ is a closed subset of $\mathbb{H}$ if and only if there are $r_2\!\in\!\mathrm{E}_2(\mathbb{H}), r_3\!\in\!\mathrm{E}_3(\mathbb{H}), \ldots,r_6\!\in\!\mathrm{E}_6(\mathbb{H}), r_8\in\mathrm{E}_8(\mathbb{H})$, $r_{10}\in\mathrm{E}_{10}(\mathbb{H})$, $\mathbb{D}\in\mathrm{J}(\mathrm{E}_\mathbb{E}(\mathbb{H}))$, and $\mathbb{C}\subseteq\mathbb{H}/\!/\mathbb{D}$ such that $\mathbb{F}=\mathrm{E}^{7,8,9}(\mathbb{F})\mathrm{E}_{7,8,9}(\mathbb{F})$, $\mathrm{E}^{7,8,9}(\mathbb{F})=\mathrm{E}_1(\mathbb{F})\langle r_2\rangle\langle r_3\rangle\cdots\langle r_6\rangle\langle r_{10}\rangle$, $\mathrm{E}_1(\mathbb{F})^\gamma$ is a subgroup of the elementary abelian $3$-group $\mathrm{E}_1(\mathbb{H})^\gamma$, $\mathrm{E}_{7,8,9}(\mathbb{F})\!=\!\langle r_8\rangle\{a\!:\! \exists\ b^\mathbb{D}\!\in\!\mathbb{C}, a\!\in\! b^\mathbb{D}\}$,
$\mathbb{S}_8(r_8)$ is a set of $\mathrm{s}(r_8)$ elements, $\{\{q_{a,b,1}^\mathbb{D}\}\!:\! a\!\in\![7,8], b\!\in\![p(a\!-\!1)\!+\!1, p(a)], q_{a,b,1}\!\notin\!\mathrm{E}_{7,8,9}(\mathbb{F})_{8,\cup}\!\cup\!\mathbb{D}\}\!\cap\!\mathbb{C}^\gamma\!=\!\varnothing$, $\mathbb{C}^\gamma$ is a subgroup of the elementary abelian $2$-group $\mathrm{O}_\vartheta(\mathrm{E}_\mathbb{E}(\mathbb{H})/\!/\mathbb{D})^\gamma$, $\mathrm{I}(\mathrm{E}_{7,8,9}(\mathbb{F})_{8,-})\!=\!\mathbb{D}$, and $\mathrm{E}_{7,8,9}(\mathbb{F})_{8,-}/\!/\mathrm{I}(\mathrm{E}_{7,8,9}(\mathbb{F})_{8,-})=\mathbb{C}$. Moreover, the number of all closed subsets of $\mathbb{H}$ is
$$\mathrm{n}(3,p_1)2^{p(6)-p_1}3^{p_{10}}\times$$
$$\sum_{s=0}^{p_7}\sum_{t=0}^{p_8}\sum_{u=0}^{p_8-t}\sum_{v=0}^{p_9}\binom{p_7}{s}\binom{p_8}{t}\binom{p_8\!-\!t}{u}\binom{p_9}{v}
\mathrm{n}(2,p_7+p_8-t-u+v,p_7+p_8-s-t-u).$$
\end{thm}
\begin{proof}
If $\mathbb{F}$ is a closed subset of $\mathbb{H}$, one direction of the first statement follows from combining Lemma \ref{L;Lemma5.1}, Theorems \ref{T;Theorem3.14}, and \ref{T;Theorem4.21}. The other direction of the first statement follows from combining the above hypotheses, Lemmas \ref{L;Lemma3.2}, \ref{L;Lemma4.13}, \ref{L;Lemma4.17}, and \ref{L;Lemma2.3}.
The first statement thus follows. If $\mathbb{B}$ and $\mathbb{F}$ are closed subsets of $\mathbb{H}$, Lemma \ref{L;Lemma5.1} implies that $\mathbb{B}=\mathbb{F}$ if and only if $\mathrm{E}^{7,8,9}(\mathbb{B})=\mathrm{E}^{7,8,9}(\mathbb{F})$ and $\mathrm{E}_{7,8,9}(\mathbb{B})=\mathrm{E}_{7,8,9}(\mathbb{F})$. The desired theorem follows from combining Lemma \ref{L;Lemma5.1}, Theorems \ref{T;Theorem3.14}, and \ref{T;Theorem4.21}.
\end{proof}
\begin{eg}\label{E;Example5.3}
Assume that $p(1)=0$, $p(r)=1$, $p(s)=2$, $p(9)=3$, and $p(10)=4$ for any $r\!\in\![2,6]$ and $s\!\in\![7,8]$. \!By Example \ref{E;Example3.17} and Theorem \ref{T;TheoremA}, \!notice that the number of all closed subsets of $\mathbb{H}$ is sixty-six. Moreover, Theorem \ref{T;TheoremA} also implies that each closed subset of $\mathbb{H}$ is the product of an arbitrarily chosen set among $\{e\}$, $\mathbb{G}_1$, $\langle q_{10,4,1}\rangle$, $\mathbb{G}_4$, $\langle q_{2,1}q_{10,4,1}\rangle$, $\mathrm{E}^{7,8,9}(\mathbb{H})$ and an arbitrarily chosen set among $\{e\}$, $\langle q_{7,2,1}\rangle$, $\langle q_{9,3,1}\rangle$, $\mathbb{G}_2, \mathbb{G}_3, \langle q_{7,2,1}q_{9,3,1}\rangle$, $\langle q_{7,2,1}q_{9,3,2}\rangle$, $\langle q_{7,2,1}, q_{9,3,2}\rangle$, $\langle q_{7,2,2}q_{9,3,1}\rangle$, $\langle q_{7,2,2}q_{9,3,2}\rangle$, \!and $\mathrm{E}_{7,8,9}(\mathbb{H})$.
\end{eg}
The following lemmas aim to investigate the strongly normal closed subsets of $\mathbb{H}$:
\begin{lem}\label{L;Lemma5.4}
Assume that $\mathbb{F}$ is a closed subset of $\mathbb{H}$. Then $\mathbb{F}$ is a strongly normal closed subset of $\mathbb{H}$ if and only if $\mathbb{F}=\mathrm{E}^{7,8,9}(\mathbb{F})\mathrm{E}_{7,8,9}(\mathbb{F})$, $\mathrm{E}^{7,8,9}(\mathbb{F})$ is a strongly normal closed subset of $\mathrm{E}^{7,8,9}(\mathbb{H})$, \!and $\mathrm{E}_{7,8,9}(\mathbb{F})$ is a strongly normal closed subset of $\mathrm{E}_{7,8,9}(\mathbb{H})$.
\end{lem}
\begin{proof}
Notice that $\mathrm{O}^\vartheta(\mathbb{H})=\mathrm{E}^{1,7,9}(\mathbb{H})\mathrm{I}(\mathrm{E}_{7,9}(\mathbb{H}))=\mathrm{E}^{1,7,8,9}(\mathbb{H})
\mathrm{E}_8(\mathbb{H})\mathrm{I}(\mathrm{E}_{7,9}(\mathbb{H}))$ by combining Lemma \ref{L;Lemma2.13}, Tables \eqref{Table;1}, \eqref{Table;2}, \eqref{Table;3}, \eqref{Table;4}, \eqref{Table;5}, \eqref{Table;6}, \eqref{Table;7}, \eqref{Table;8}, \eqref{Table;9}, and \eqref{Table;10}. If $\mathbb{F}$ is a strongly normal closed subset of $\mathbb{H}$, Lemmas \ref{L;Lemma2.7} and \ref{L;Lemma5.1} imply that
$\mathrm{E}^{1,7,8,9}(\mathbb{H})\mathrm{E}_8(\mathbb{H})\mathrm{I}(\mathrm{E}_{7,9}(\mathbb{H}))\!\subseteq\!\mathbb{F}=\mathrm{E}^{7,8,9}(\mathbb{F})\mathrm{E}_{7,8,9}(\mathbb{F})$,
$\mathrm{E}^{1,7,8,9}(\mathbb{H})\!\subseteq\!\mathrm{E}^{7,8,9}(\mathbb{F})$, and $ \mathrm{E}_8(\mathbb{H})\mathrm{I}(\mathrm{E}_{7,9}(\mathbb{H}))\subseteq\mathrm{E}_{7,8,9}(\mathbb{F})$. If $\mathbb{F}$ is a strongly normal closed subset of $\mathbb{H}$, Corollary \ref{C;Corollary3.16} and Lemma \ref{L;Lemma2.7} thus imply that $\mathrm{E}^{7,8,9}(\mathbb{F})$ is a strongly normal closed subset of $\mathrm{E}^{7,8,9}(\mathbb{H})$. If $\mathbb{F}$ is a strongly normal closed subset of $\mathbb{H}$, Corollary \ref{C;Corollary4.23} and Lemma \ref{L;Lemma2.7} thus imply that $\mathrm{E}_{7,8,9}(\mathbb{F})$ is a strongly normal closed subset of $\mathrm{E}_{7,8,9}(\mathbb{H})$. One direction of the desired lemma thus follows. For the other direction of the desired lemma, the combination of Corollaries
\ref{C;Corollary3.16}, \ref{C;Corollary4.23}, and Lemma \ref{L;Lemma2.7} implies that $\mathrm{E}^{1,7,8,9}(\mathbb{H})\subseteq\mathrm{E}^{7,8,9}(\mathbb{F})$ and $\mathrm{E}_8(\mathbb{H})\mathrm{I}(\mathrm{E}_{7,9}(\mathbb{H}))\subseteq\mathrm{E}_{7,8,9}(\mathbb{F})$. In particular, notice that $\mathrm{O}^\vartheta(\mathbb{H})\!\subseteq\!\mathrm{E}^{7,8,9}(\mathbb{F})\mathrm{E}_{7,8,9}(\mathbb{F})\!=\!\mathbb{F}$. The desired lemma follows from Lemma \ref{L;Lemma2.7}.
\end{proof}
\begin{lem}\label{L;Lemma5.5}
Assume that $\mathbb{F}$ is a strongly normal closed subset of $\mathrm{E}^{7,8,9}(\mathbb{H})$. Assume that $\mathbb{E}$ is another strongly normal closed subset of $\mathrm{E}_{7,8,9}(\mathbb{H})$. Then there is a unique strongly normal closed subset $\mathbb{D}$ of $\mathbb{H}$ such that $\mathrm{E}^{7,8,9}(\mathbb{D})\ =\ \mathbb{F}$ and $\mathrm{E}_{7,8,9}(\mathbb{D})\ =\ \mathbb{E}$.
\end{lem}
\begin{proof}
By Lemma \ref{L;Lemma5.1}, there is a unique closed subset $\mathbb{D}$ of $\mathbb{H}$ such that $\mathrm{E}^{7,8,9}(\mathbb{D})= \mathbb{F}$ and $\mathrm{E}_{7,8,9}(\mathbb{D})=\mathbb{E}$. Lemma \ref{L;Lemma5.1} also implies that $\mathbb{D}=\mathrm{E}^{7,8,9}(\mathbb{D})\mathrm{E}_{7,8,9}(\mathbb{D})$. The above hypotheses and Lemma \ref{L;Lemma5.4} thus imply that $\mathbb{D}$ is a unique strongly normal closed subset of $\mathbb{H}$ satisfying $\mathrm{E}^{7,8,9}(\mathbb{D})\!=\!\mathbb{F}$ and $\mathrm{E}_{7,8,9}(\mathbb{D})\!=\!\mathbb{E}$. The desired lemma follows.
\end{proof}
\begin{lem}\label{L;Lemma5.6}
Assume that $\mathbb{F}\subseteq\mathbb{H}$. Then $\mathbb{F}$ is a strongly normal closed subset of $\mathrm{E}^{7,8,9}(\mathbb{H})$ if and only if $\mathbb{F}=\mathrm{E}_1(\mathbb{F})\mathrm{E}^{1,7,8,9}(\mathbb{H})$,
$\mathrm{O}_\vartheta(\mathbb{F})=\mathrm{E}_1(\mathbb{F})$, $\mathrm{E}_1(\mathbb{F})^\gamma$ is a subgroup of the elementary abelian $3$-group $\mathrm{E}_1(\mathbb{H})^\gamma$, and $\mathrm{O}^\vartheta(\mathbb{F})=\mathrm{O}^\vartheta(\mathrm{E}^{7,8,9}(\mathbb{H}))=\mathrm{E}^{1,7,8,9}(\mathbb{H})$.
\end{lem}
\begin{proof}
Assume that $\mathbb{F}$ is a strongly normal closed subset of $\mathrm{E}^{7,8,9}(\mathbb{H})$. Corollary \ref{C;Corollary3.16}
and Lemma \ref{L;Lemma2.7} imply that $\mathrm{E}^{1,7,8,9}(\mathbb{H})=\mathrm{O}^\vartheta(\mathrm{E}^{7,8,9}(\mathbb{H}))\subseteq\mathbb{F}$. Lemma \ref{L;Lemma2.8} thus implies that $\mathrm{O}^\vartheta(\mathbb{F})\subseteq\mathrm{E}^{1,7,8,9}(\mathbb{H})$. As $\mathrm{O}_\vartheta(\mathrm{E}^{1,7,8,9}(\mathbb{H}))=\{e\}$ by combining Lemmas \ref{L;Lemma2.15}, \ref{L;Lemma3.1}, and (H2),
notice that $\mathrm{E}^{1,7,8,9}(\mathbb{H})=\mathrm{O}^\vartheta(\mathrm{E}^{1,7,8,9}(\mathbb{H}))\subseteq\mathrm{O}^\vartheta(\mathbb{F})$ by combining Corollary \ref{C;Corollary3.16}, (H2), and Lemma \ref{L;Lemma2.8}. In particular, $\mathrm{O}^\vartheta(\mathbb{F})=\mathrm{O}^\vartheta(\mathrm{E}^{7,8,9}(\mathbb{H}))=\mathrm{E}^{1,7,8,9}(\mathbb{H})$.
One direction of the desired lemma follows from Theorem \ref{T;Theorem3.14} and Corollary \ref{C;Corollary3.15}. The desired lemma follows from combining Lemmas \ref{L;Lemma3.2}, \ref{L;Lemma2.3}, \ref{L;Lemma2.7}, and Corollary \ref{C;Corollary3.16}.
\end{proof}
\begin{lem}\label{L;Lemma5.7}
Assume that $\mathbb{F}\subseteq\mathbb{H}$. Assume that $\mathbb{F}^\gamma$ is a subgroup of the elementary abelian $3$-group $\mathrm{E}_1(\mathbb{H})^\gamma$. Then there is a unique strongly normal closed subset
$\mathbb{E}$ of $\mathrm{E}^{7,8,9}(\mathbb{H})$ such that $\mathrm{E}_1(\mathbb{E})=\mathbb{F}$ and $\mathrm{E}_r(\mathbb{E})=\mathrm{E}_r(\mathbb{H})$ for any $r\in[2,6]\cup\{10\}$. Moreover, \ the number of all strongly normal closed subsets of $\mathrm{E}^{7,8,9}(\mathbb{H})$ is $\mathrm{n}(3,p_1)$.
\end{lem}
\begin{proof}
The first statement follows from combining Corollary \ref{C;Corollary3.16}, Lemmas \ref{L;Lemma3.8}, and \ref{L;Lemma2.7}. If $\mathbb{C}$ and $\mathbb{D}$ are strongly normal closed subsets of $\mathrm{E}^{7,8,9}(\mathbb{H})$, Lemma \ref{L;Lemma5.6} implies that $\mathbb{C}=\mathbb{D}$ if and only if $\mathrm{E}_1(\mathbb{C})=\mathrm{E}_1(\mathbb{D})$. So the remaining statement follows from %The desired
combining the first statement, Lemmas \ref{L;Lemma5.6}, and \ref{L;Lemma3.2}. The desired lemma follows.
\end{proof}
\begin{lem}\label{L;Lemma5.8}
Assume that $\mathrm{E}_8(\mathbb{H})\mathrm{I}(\mathrm{E}_{7,9}(\mathbb{H}))\subseteq\mathbb{F}\subseteq\mathrm{E}_{7,8,9}(\mathbb{H})$. Then
$\mathbb{F}_{8,\cup}=\mathbb{G}_{\{8\}}\setminus\{e\}$, $\mathbb{F}_{8,+}=\mathrm{E}_8(\mathbb{H})=\langle r\rangle=\mathrm{O}^\vartheta(\langle r\rangle)$, $\mathrm{s}(\mathbb{F}_{8,+})=\mathrm{s}(r)=p_8$, and $\mathrm{I}(\mathbb{F}_{8,-})=\mathrm{I}(\mathrm{E}_{7,9}(\mathbb{H}))$ for a unique $r\in\mathrm{E}_8(\mathbb{H})$.
Moreover, $\mathrm{E}_{7,9}(\mathbb{H})/\!/\mathrm{I}(\mathrm{E}_{7,9}(\mathbb{H}))$ is a symmetric thin closed subset of
$\mathbb{H}/\!/\mathrm{I}(\mathrm{E}_{7,9}(\mathbb{H}))$ and $(\mathrm{E}_{7,9}(\mathbb{H})/\!/\mathrm{I}(\mathrm{E}_{7,9}(\mathbb{H})))^\gamma$ is an elementary abelian $2$-group, where
$$\mathrm{r}_2(\mathrm{E}_{7,9}(\mathbb{H})/\!/\mathrm{I}(\mathrm{E}_{7,9}(\mathbb{H})))=p_7+p_9.$$
\end{lem}
\begin{proof}
Notice that $\mathrm{E}_8(\mathbb{H})\subseteq\mathbb{F}_{8,+}\subseteq\mathrm{E}_8(\mathbb{H})$ and
$\mathrm{I}(\mathrm{E}_{7,9}(\mathbb{H}))\subseteq\mathrm{I}(\mathbb{F}_{8,-})\subseteq\mathrm{I}(\mathrm{E}_{7,9}(\mathbb{H}))$ by (H2). So $\mathbb{F}_{8,\cup}=\mathbb{G}_{\{8\}}\setminus\{e\}$, $\mathbb{F}_{8,+}=\mathrm{E}_8(\mathbb{H})$, $\mathrm{s}(\mathbb{F}_{8,+})=p_8$, and $\mathrm{I}(\mathbb{F}_{8,-})=\mathrm{I}(\mathrm{E}_{7,9}(\mathbb{H}))$.
By Lemma \ref{L;Lemma4.6}, $\mathbb{F}_{8,+}=\mathrm{E}_8(\mathbb{H})=\langle r\rangle=\mathrm{O}^\vartheta(\langle r\rangle)$ and $\mathrm{s}(\mathbb{F}_{8,+})=\mathrm{s}(r)=p_8$ for a unique $r\in\mathrm{E}_8(\mathbb{H})$. The first statement follows. As $\mathrm{E}_{7,9}(\mathbb{H})_{8,\cup}=\varnothing$ and $\mathrm{E}_{7,9}(\mathbb{H})_{8,-}=\mathrm{E}_{7,9}(\mathbb{H})$, Lemma \ref{L;Lemma4.19} implies that
$\mathrm{E}_{7,9}(\mathbb{H})/\!/\mathrm{I}(\mathrm{E}_{7,9}(\mathbb{H}))$ is a thin closed subset of $\mathbb{H}/\!/\mathrm{I}(\mathrm{E}_{7,9}(\mathbb{H}))$.
As $\mathrm{i}_8(\mathrm{I}(\mathrm{E}_{7,9}(\mathbb{H})))\!=\!0$ and $\mathrm{i}_9(\mathrm{I}(\mathrm{E}_{7,9}(\mathbb{H})))\!=\!p_9$ by Lemma \ref{L;Lemma2.12}, the remaining statement follows from the first statement and Lemma \ref{L;Lemma4.12}. The desired lemma follows.
\end{proof}
\begin{lem}\label{L;Lemma5.9}
Assume that $\mathrm{E}_8(\mathbb{H})\mathrm{I}(\mathrm{E}_{7,9}(\mathbb{H}))\subseteq\mathbb{F}\subseteq\mathrm{E}_{7,8,9}(\mathbb{H})$.
Assume that $r\in[7,9]$ and $s\in[p(r-1)+1, p(r)]$. Then $\{q_{r,s,1}\}\subseteq(\mathbb{G}_{\{8\}}\setminus\{e\})\cup\mathrm{I}(\mathrm{E}_{7,9}(\mathbb{H}))=\mathbb{F}_{8,\cup}\cup\mathrm{I}(\mathbb{F}_{8,-})$.
In particular, $\{q_{a,b,1}^{\mathrm{I}(\mathrm{E}_{7,9}(\mathbb{H}))}:a\in[7,8], b\in[p(a-1)+1, p(a)], q_{a,b,1}\notin\mathbb{F}_{8,\cup}\cup\mathrm{I}(\mathbb{F}_{8,-})\}=\varnothing$.
\end{lem}
\begin{proof}
The desired lemma follows from the above hypotheses and Lemma \ref{L;Lemma5.8}.
\end{proof}
\begin{lem}\label{L;Lemma5.10}
Assume that $\mathbb{F}\subseteq\mathbb{H}$. Then $\mathbb{F}$ is a strongly normal closed subset of $\mathrm{E}_{7,8,9}(\mathbb{H})$ if and only if $\mathbb{F}_{8,\cup}=\mathbb{G}_{\{8\}}\setminus\{e\}$,
$\mathbb{G}_{[7,9]}\setminus\mathbb{F}_{8,\cup}=\mathbb{G}_{\{7,9\}}$, and there is $\mathbb{E}\!\subseteq\!\mathbb{H}/\!/\mathrm{I}(\mathrm{E}_{7,9}(\mathbb{H}))$ such that $\mathbb{F}\!=\!\mathrm{E}_8(\mathbb{H})\{a\!:\!\exists\ b^{\mathrm{I}(\mathrm{E}_{7,9}(\mathbb{H}))}\!\in\!\mathbb{E}, \!a\!\in\! b^{\mathrm{I}(\mathrm{E}_{7,9}(\mathbb{H}))}\}, \mathbb{F}_{8,+}\!=\!\mathrm{E}_8(\mathbb{H})$, $\mathrm{s}(\mathbb{F}_{8,+})\!=\!p_8, \mathbb{E}^\gamma$ is a subgroup of the elementary abelian $2$-group $\!(\mathrm{E}_{7,9}(\mathbb{H})\!/\!/\!\mathrm{I}(\mathrm{E}_{7,9}(\mathbb{H})))^\gamma,$ $\mathbb{F}_{8,-}=\{a\!:\! \exists\ b^{\mathrm{I}(\mathrm{E}_{7,9}(\mathbb{H}))}\!\in\!\mathbb{E}, a\in b^{\mathrm{I}(\mathrm{E}_{7,9}(\mathbb{H}))}\}$, $\mathrm{I}(\mathbb{F}_{8,-})\!=\!\mathrm{I}(\mathrm{E}_{7,9}(\mathbb{H}))$, and $\mathbb{F}_{8,-}/\!/\mathrm{I}(\mathbb{F}_{8,-})\!=\!\mathbb{E}$.
\end{lem}
\begin{proof}
Assume that $\mathbb{F}$ is a strongly normal closed subset of $\mathrm{E}_{7,8,9}(\mathbb{H})$. Corollary \ref{C;Corollary4.23} and Lemma \ref{L;Lemma2.7} thus imply that
$\mathrm{E}_8(\mathbb{H})\mathrm{I}(\mathrm{E}_{7,9}(\mathbb{H}))=\mathrm{O}^\vartheta(\mathrm{E}_{7,8,9}(\mathbb{H}))\subseteq\mathbb{F}$. Lemma \ref{L;Lemma5.8} thus implies that $\mathbb{F}_{8,\cup}=\mathbb{G}_{\{8\}}\setminus\{e\}$ and $\mathbb{G}_{[7,9]}\setminus\mathbb{F}_{8,\cup}=\mathbb{G}_{\{7,9\}}$. One direction of the desired lemma follows from Lemma \ref{L;Lemma5.8} and Theorem \ref{T;Theorem4.21}. For the other direction of the desired lemma, the combination of the above hypotheses,
Lemmas \ref{L;Lemma5.8}, \ref{L;Lemma4.3}, \ref{L;Lemma5.9}, \ref{L;Lemma4.13}, and \ref{L;Lemma4.17} implies that $\mathrm{E}_8(\mathbb{H})\mathrm{I}(\mathrm{E}_{7,9}(\mathbb{H}))\subseteq\mathbb{F}\subseteq\mathrm{E}_{7,8,9}(\mathbb{H})$ and
$\mathbb{F}$ is a closed subset of $\mathbb{H}$. The desired lemma follows from Corollary \ref{C;Corollary4.23} and Lemma \ref{L;Lemma2.7}.
\end{proof}
\begin{lem}\label{L;Lemma5.11}
Assume that $\mathbb{F}\subseteq\mathbb{H}/\!/\mathrm{I}(\mathrm{E}_{7,9}(\mathbb{H}))$. Assume that $\mathbb{F}^\gamma$ is a subgroup of the elementary abelian $2$-group $(\mathrm{E}_{7,9}(\mathbb{H})/\!/\mathrm{I}(\mathrm{E}_{7,9}(\mathbb{H})))^\gamma$. Then there is a unique strongly normal closed subset $\mathbb{E}$ of $\mathrm{E}_{7,8,9}(\mathbb{H})$
such that $\mathbb{E}_{8,-}/\!/\mathrm{I}(\mathbb{E}_{8,-})\!=\mathbb{E}_{8,-}/\!/\mathrm{I}(\mathrm{E}_{7,9}(\mathbb{H}))=\!\mathbb{F}$.
Moreover, \!the number of all strongly normal closed subsets of $\mathrm{E}_{7,8,9}(\mathbb{H})$ is $\mathrm{n}(2, p_7+p_9)$.
\end{lem}
\begin{proof}
Let $\mathbb{E}=\mathrm{E}_8(\mathbb{H})\{a: \exists\ b^{\mathrm{I}(\mathrm{E}_{7,9}(\mathbb{H}))}\in\mathbb{F}, a\in b^{\mathrm{I}(\mathrm{E}_{7,9}(\mathbb{H}))}\}$. (H2) thus implies that $\mathrm{E}_8(\mathbb{H})\mathrm{I}(\mathrm{E}_{7,9}(\mathbb{H}))\subseteq\mathbb{E}\subseteq\mathrm{E}_{7,8,9}(\mathbb{H})$.
The combination of Lemmas \ref{L;Lemma5.8}, \ref{L;Lemma4.3}, \ref{L;Lemma5.9}, \ref{L;Lemma4.13}, and \ref{L;Lemma4.17} thus implies that $\mathbb{E}$ is a closed subset of $\mathbb{H}$ in $\mathrm{E}_{7,8,9}(\mathbb{H})$, $\mathrm{I}(\mathbb{F}_{8,-})=\mathrm{I}(\mathrm{E}_{7,9}(\mathbb{H}))$, and $\mathbb{E}_{8,-}/\!/\mathrm{I}(\mathbb{E}_{8,-})=\mathbb{E}_{8,-}/\!/\mathrm{I}(\mathrm{E}_{7,9}(\mathbb{H}))=\mathbb{F}$.
Corollary \ref{C;Corollary4.23} and Lemma \ref{L;Lemma2.7} thus imply that $\mathbb{E}$ is also a strongly normal closed subset of
$\mathrm{E}_{7,8,9}(\mathbb{H})$. The first statement thus follows from the above discussion and Lemma \ref{L;Lemma5.10}. If $\mathbb{C}$ and $\mathbb{D}$ are strongly normal closed subsets of $\mathrm{E}_{7,8,9}(\mathbb{H})$, Lemma \ref{L;Lemma5.10} implies that $\mathbb{C}=\mathbb{D}$ if and only if $\mathbb{C}_{8,-}/\!/\mathrm{I}(\mathbb{C}_{8,-})=\mathbb{D}_{8,-}/\!/\mathrm{I}(\mathbb{D}_{8,-})$.
The combination of the first statement, Lemmas \ref{L;Lemma5.10}, and \ref{L;Lemma5.8} thus implies the remaining statement. The desired lemma follows.
\end{proof}
We are now ready to present the second main result of this paper and an example.
\begin{thm}\label{T;TheoremB}
Assume that $\mathbb{F}\subseteq\mathbb{H}$. Then $\mathbb{F}$ is a strongly normal closed subset of $\mathbb{H}$ if and only if
$\mathbb{F}=\mathrm{E}^{7,8,9}(\mathbb{F})\mathrm{E}_{7,8,9}(\mathbb{F})$, $\mathrm{E}^{7,8,9}(\mathbb{F})=\mathrm{E}_1(\mathbb{F})\mathrm{E}^{1,7,8,9}(\mathbb{H})$,
$\mathrm{E}_1(\mathbb{F})^\gamma$ is a subgroup of the elementary abelian $3$-group $\mathrm{E}_1(\mathbb{H})^\gamma$, $\mathrm{O}^\vartheta(\mathrm{E}^{7,8,9}(\mathbb{F}))=\mathrm{E}^{1,7,8,9}(\mathbb{H})$,
$\mathrm{E}_{7,8,9}(\mathbb{F})_{8,\cup}=\mathbb{G}_{\{8\}}\setminus\{e\}$, $\mathbb{G}_{[7,9]}\setminus\mathrm{E}_{7,8,9}(\mathbb{F})_{8,\cup}=\mathbb{G}_{\{7,9\}}$, and there is $\mathbb{E}\subseteq\mathbb{H}/\!/\mathrm{I}(\mathrm{E}_{7,9}(\mathbb{H}))$ such that $\mathrm{E}_{7,8,9}(\mathbb{\mathbb{F}})\!=\!\mathrm{E}_8(\mathbb{H})\{a\!:\!\exists\ b^{\mathrm{I}(\mathrm{E}_{7,9}(\mathbb{H}))}\in\mathbb{E}, a\!\in\! b^{\mathrm{I}(\mathrm{E}_{7,9}(\mathbb{H}))}\}$, $\mathbb{E}^\gamma$ is a subgroup of the elementary abelian $2$-group $(\mathrm{E}_{7,9}(\mathbb{H})\!/\!/\! \mathrm{I}(\mathrm{E}_{7,9}(\mathbb{H})))^\gamma$\!, and $\mathrm{E}_{7,8,9}(\mathbb{F})_{8,-}\!/\!/\!\mathrm{I}(\mathrm{E}_{7,8,9}(\mathbb{F})_{8,-})\!\!=\!\!\mathbb{E}$.
Moreover, \!the number of all strongly normal closed subsets of $\mathbb{H}$ is $\mathrm{n}(3,p_1)\mathrm{n}(2, \!p_7+p_9)$.
\end{thm}
\begin{proof}
If $\mathbb{F}$ is a strongly normal closed subset of $\mathbb{H}$, one direction of the first statement follows from combining Lemmas \ref{L;Lemma5.4}, \ref{L;Lemma5.6}, and \ref{L;Lemma5.10}.
The other direction of the first statement follows from combining the above hypotheses, Theorem \ref{T;Theorem3.14}, Lemmas \ref{L;Lemma5.6}, \ref{L;Lemma5.11}, \ref{L;Lemma5.10}, and \ref{L;Lemma5.4}. The first statement thus follows. If $\mathbb{D}$ and $\mathbb{F}$ are closed subsets of $\mathbb{H}$, Lemma \ref{L;Lemma5.1} implies that $\mathbb{D}\!\!=\!\!\mathbb{F}$ if and only if $\mathrm{E}^{7,8,9}(\mathbb{D})\!\!=\!\!\mathrm{E}^{7,8,9}(\mathbb{F})$ and $\mathrm{E}_{7,8,9}(\mathbb{D})\!=\!\mathrm{E}_{7,8,9}(\mathbb{F})$. If $\mathbb{F}$ is a strongly normal closed subset of $\mathbb{H}$, Lemma \ref{L;Lemma5.4} implies that $\mathrm{E}^{7,8,9}(\mathbb{F})$, $\mathrm{E}_{7,8,9}(\mathbb{F})$ are respectively strongly normal closed subsets of $\mathrm{E}^{7,8,9}(\mathbb{H})$, $\mathrm{E}_{7,8,9}(\mathbb{H})$.
\!\!The desired theorem follows from combining Lemmas \ref{L;Lemma5.5}, \ref{L;Lemma5.7},\! and \ref{L;Lemma5.11}.
\end{proof}
\begin{eg}\label{E;Example5.13}
Assume that $p(1)=0$, $p(r)=1$, $p(s)=2$, $p(9)=3$, and $p(10)=4$ for any $r\in[2,6]$ and $s\in[7,8]$. By Example \ref{E;Example3.17} and Theorem \ref{T;TheoremB}, notice that the number of all strongly normal closed subsets of $\mathbb{H}$ is five. Moreover, Theorem \ref{T;TheoremB} also implies that the strongly normal closed subsets of $\mathbb{H}$ are $\mathrm{E}^{7,8,9}(\mathbb{H})\langle q_{7,2,1},q_{9,3,1}\rangle$, $\mathrm{E}^{7,8,9}(\mathbb{H})\langle q_{7,2,1}, q_{9,3,2}\rangle, \mathrm{E}^{7,8,9}(\mathbb{H})\langle q_{7,2,2}q_{9,3,1}\rangle, \mathrm{E}^{7,8,9}(\mathbb{H})\langle q_{7,2,2}q_{9,3,2}\rangle$, and the whole set $\mathbb{H}$.
\end{eg}
The following lemmas contribute to researching the nilpotent closed subsets of $\mathbb{H}$:
\begin{lem}\label{L;Lemma5.14}
Assume that $r\in[2,6]\cup[9,10]$ and $s\in\mathrm{E}_r(\mathbb{H})$. Then $\langle s\rangle$ is a nilpotent closed subset of $\mathbb{H}$ if and only if $\langle s\rangle=\mathrm{O}_\vartheta(\langle s\rangle)=\{e\}$. Moreover, assume that $\mathbb{F}$ is a closed subset of $\mathbb{H}$. Then $\mathbb{F}$ is a nilpotent closed subset of $\mathbb{H}$ only if $\mathrm{E}^{7,8,9}(\mathbb{F})=\mathrm{E}_1(\mathbb{F})$.
\end{lem}
\begin{proof}
Assume that $\langle s\rangle$ is a nilpotent closed subset of $\mathbb{H}$. Lemma \ref{L;Lemma3.1} thus implies that $\{e\}\subseteq\mathrm{O}_\vartheta(\langle s\rangle)\subseteq\langle s\rangle\subseteq\mathrm{O}_\vartheta(\langle s\rangle)\subseteq\mathrm{O}_\vartheta(\mathrm{E}_r(\mathbb{H}))=\{e\}$. One direction of the first statement thus follows. The other direction of the first statement is trivial. The first statement thus follows. According to the first statement, it is obvious to observe that $\mathbb{F}$ is a nilpotent closed subset of $\mathbb{H}$ only if $\mathrm{E}_r(\mathbb{F})=\{e\}$. As $r$ is arbitrarily chosen from $[2,6]\cup[9,10]$, the desired lemma follows from Lemma \ref{L;Lemma3.7} and (H2).
\end{proof}
\begin{lem}\label{L;Lemma5.15}
Assume that $r\in\mathrm{E}_8(\mathbb{H})$. Assume that $\langle r\rangle=\mathrm{O}^\vartheta(\langle r\rangle)$. Then $\langle r\rangle$ is a nilpotent closed subset of $\mathbb{H}$ if and only if $\langle r\rangle\!=\!\mathrm{O}_\vartheta(\langle r\rangle)\!=\!\{e\}$. Moreover, assume that $\mathbb{F}$ is a closed subset of $\mathbb{H}$. \!Then $\mathbb{F}$ is a nilpotent closed subset of $\mathbb{H}$ only if $\mathbb{F}_{8,+}\!=\!\{e\}$.
\end{lem}
\begin{proof}
Assume that $\langle r\rangle$ is a nilpotent closed subset of $\mathbb{H}$ and $r\neq e$. Lemma \ref{L;Lemma4.2} and (H2) thus imply that $\mathbb{G}_s\subseteq\langle r\rangle$ for some $s\in[p(7)+1, p(8)]$.
For any $t\in\mathbb{N}_0\setminus\{0\}$, notice that $\mathrm{Z}_t(\mathbb{G}_s)=\mathrm{Z}_1(\mathbb{G}_s)=\mathrm{O}_\vartheta(\mathbb{G}_s)=\{e, q_{8,s,1}\}\neq\{e, q_{8,s,1}, q_{8,s,2}\}=\mathbb{G}_s$ by Table \eqref{Table;8}. In particular, notice that $\mathbb{G}_s$ is not a nilpotent closed subset of $\mathbb{H}$. By Lemma \ref{L;Lemma2.10}, this is an obvious contradiction. One direction of the first statement thus follows. The other direction of the first statement is trivial. The first statement thus follows. The desired lemma follows from Lemma \ref{L;Lemma4.6} and the first statement.
\end{proof}
\begin{lem}\label{L;Lemma5.16}
Assume that $\mathbb{F}\!\in\!\mathrm{J}(\mathrm{E}_{7,8,9}(\mathbb{H}))$. Then $\mathbb{F}\!\in\!\mathrm{J}(\mathrm{E}_{7,8}(\mathbb{H}))$, $\mathrm{i}_9(\mathbb{F})=0$, and $\mathbb{F}\subseteq\mathrm{O}_\vartheta(\mathbb{H})$ are pairwise equivalent conditions. Moreover, assume that $\mathbb{E}$ is a closed subset of $\mathbb{H}$ in $\mathrm{E}_{7,8,9}(\mathbb{H})$. \!\!Then $\mathbb{E}$ is a nilpotent closed subset of $\mathbb{H}$ only if $\mathrm{I}(\mathbb{E})\!\subseteq\!\mathrm{O}_\vartheta(\mathbb{H})$.
\end{lem}
\begin{proof}
According to Lemma \ref{L;Lemma2.12}, notice that $\mathbb{F}\in\mathrm{J}(\mathrm{E}_{7,8}(\mathbb{H}))$ if and only if $\mathrm{i}_9(\mathbb{F})=0$. As $q_{r,s,1}^*=q_{r,s,1}$ for any $r\in[7,8]$ and $s\in[p(r-1)+1, p(r)]$, the combination of Tables \eqref{Table;7}, \eqref{Table;8}, Lemmas \ref{L;Lemma2.4}, and \ref{L;Lemma2.2} implies that $\mathrm{i}_9(\mathbb{F})=0$ if and only if $\mathbb{F}\subseteq\mathrm{O}_\vartheta(\mathbb{H})$. The first statement thus follows. Assume that $\mathbb{E}$ is a nilpotent closed subset of $\mathbb{H}$. For any $r\in[p(8)+1, p(9)]$, Lemma \ref{L;Lemma2.10} implies that $q_{9,r,1}\in\mathrm{I}(\mathbb{E})$ only if $\langle q_{9,r,1}\rangle$ is a nilpotent closed subset of $\mathbb{H}$. Lemma \ref{L;Lemma5.14} thus implies that $\mathrm{i}_9(\mathrm{I}(\mathbb{E}))=0$. The desired lemma follows from the containment $\mathrm{I}(\mathbb{E})\in\mathrm{J}(\mathrm{E}_{7,8,9}(\mathbb{H}))$ and the first statement.
\end{proof}
\begin{lem}\label{L;Lemma5.17}
Assume that $r,s\in\mathbb{N}_0, \mathbb{F}\subseteq\mathbb{H}$, and $\mathbb{F}_{8,\cup}\!=\!\varnothing$. Then $\mathbb{G}_{[7,9]}\setminus\mathbb{F}_{8,\cup}\!=\!\mathbb{G}_{[7,9]}$, $\mathrm{s}(\mathbb{F}_{8,+})\!=\!0$, and $\{\mathbb{A}\!:\!\mathbb{A}\!\in\!\mathrm{J}(\mathrm{E}_{7,8,9}(\mathbb{H})), \mathrm{i}_7(\mathbb{A})\!=\!r, \mathrm{i}_8(\mathbb{A})\!=\!s,\mathrm{i}_9(\mathbb{A})\!=\!0\}$ is a set of $\binom{p_7}{r}\binom{p_8}{s}$ elements. In particular, $\{\mathbb{A}\!:\!\mathbb{A}\in\mathrm{J}(\mathrm{E}_{7,8,9}(\mathbb{H})), \mathrm{i}_9(\mathbb{A})=0\}$ is a set of $2^{p_7+p_8}$ elements.
\end{lem}
\begin{proof}
The desired lemma follows from the above hypotheses and Lemma \ref{L;Lemma4.10}.
\end{proof}
\begin{lem}\label{L;Lemma5.18}
Assume that $\mathbb{F}\subseteq\mathbb{H}$ and $\mathbb{F}_{8,\cup}\!=\!\varnothing$. Assume that $\mathbb{E}\in\mathrm{J}(\mathrm{E}_{7,8}(\mathbb{H}))$. Then $\mathrm{O}_\vartheta(\mathrm{E}_{7,8,9}(\mathbb{H})/\!/\mathbb{E})$ is a symmetric thin closed subset of $\mathbb{H}/\!/\mathbb{E}$ and
$\mathrm{O}_\vartheta(\mathrm{E}_{7,8,9}(\mathbb{H})/\!/\mathbb{E})^\gamma$ is
an elementary abelian $2$-group, where
$\mathrm{r}_2(\mathrm{O}_\vartheta(\mathrm{E}_{7,8,9}(\mathbb{H})/\!/\mathbb{E}))=p_7+p_8-\mathrm{i}_8(\mathbb{E})$. Moreover, the number of all thin closed subsets of $\mathbb{H}/\!/\mathbb{E}$ in $\mathrm{O}_\vartheta(\mathrm{E}_{7,8,9}(\mathbb{H})/\!/\mathbb{E})$ that have the empty intersection with $\{q_{a,b,1}^\mathbb{E}\!:\! a\!\in\![7,8], b\in[p(a-1)\!+\!1,p(a)],q_{a,b,1}\notin\mathbb{E}\}$ is $$\mathrm{n}(2, p_7+p_8-\mathrm{i}_8(\mathbb{E}), p_7+p_8-\mathrm{i}_7(\mathbb{E})-\mathrm{i}_8(\mathbb{E})).$$
\end{lem}
\begin{proof}
Lemma \ref{L;Lemma5.17} implies that $\mathbb{G}_{[7,9]}\setminus\mathbb{F}_{8,\cup}=\mathbb{G}_{[7,9]}$ and $\mathrm{s}(\mathbb{F}_{8,+})=0$. Lemma \ref{L;Lemma5.16} implies that $\mathrm{i}_9(\mathbb{E})=0$.
The first statement thus follows from Lemma \ref{L;Lemma4.12}. Notice that $p_7+p_8-\mathrm{i}_7(\mathbb{E})-\mathrm{i}_8(\mathbb{E})\in[0, p_7+p_8-\mathrm{i}_8(\mathbb{E})]$ by the first statement and Lemma
\ref{L;Lemma4.14}. The desired lemma follows from this proved containment and Lemma \ref{L;Lemma4.16}.
\end{proof}
\begin{lem}\label{L;Lemma5.19}
Assume that $\mathbb{F}$ is a closed subset of $\mathbb{H}$. Assume that $\mathrm{E}_r(\mathbb{F})=\{e\}$, $\mathrm{E}_{7,8,9}(\mathbb{F})_{8,\cup}=\varnothing$, and $\mathrm{I}(\mathrm{E}_{7,8,9}(\mathbb{F})_{8,-})\in\mathrm{J}(\mathrm{E}_{7,8}(\mathbb{H}))$ for any $r\in[2,6]\cup\{10\}$. Then $\mathrm{E}_1(\mathbb{F})\mathrm{I}(\mathrm{E}_{7,8,9}(\mathbb{F})_{8,-})\subseteq\mathrm{Z}_2(\mathbb{F})=\mathbb{F}$. In particular, $\mathbb{F}$ is a nilpotent closed subset of $\mathbb{H}$.
\end{lem}
\begin{proof}
Notice that $\mathrm{E}_1(\mathbb{F})\mathrm{I}(\mathrm{E}_{7,8,9}(\mathbb{F})_{8,-})\subseteq\mathrm{O}_\vartheta(\mathbb{F})=\mathrm{Z}_1(\mathbb{F})\subseteq\mathrm{Z}_2(\mathbb{F})$ by combining Lemmas \ref{L;Lemma3.1}, \ref{L;Lemma4.8}, \ref{L;Lemma5.16}, and \ref{L;Lemma2.2}. For the remaining part of the first statement, notice that $\mathbb{F}=\mathrm{E}_1(\mathbb{F})\mathrm{E}_{7,8,9}(\mathbb{F})$ by combining the above hypotheses, Lemma \ref{L;Lemma3.7}, and (H2). As $\mathrm{E}_{7,8,9}(\mathbb{F})_{8,+}=\{e\}$, notice that $\mathbb{F}=\mathrm{E}_1(\mathbb{F})\mathrm{E}_{7,8,9}(\mathbb{F})=\mathrm{E}_1(\mathbb{F})\mathrm{E}_{7,8,9}(\mathbb{F})_{8,-}$ by Lemma \ref{L;Lemma4.7} and (H2). Assume that $s\in\mathbb{F}$. So $s\in tu$ for some $t\in\mathrm{E}_1(\mathbb{F})$ and $u\in\mathrm{E}_{7,8,9}(\mathbb{F})_{8,-}$. So $s^*s\subseteq (tu)^*tu=u^*t^*tu=u^*u\subseteq\mathrm{O}^\vartheta(\mathrm{E}_{7,8,9}(\mathbb{F}))$ by combining (H1), (H2), Lemmas \ref{L;Lemma3.1}, and \ref{L;Lemma2.8}. As $\mathrm{E}_{7,8,9}(\mathbb{F})_{8,+}=\{e\}$, notice that
$\mathrm{O}^\vartheta(\mathrm{E}_{7,8,9}(\mathbb{F}))\!\subseteq\!\mathrm{I}(\mathrm{E}_{7,8,9}(\mathbb{F})_{8,-})$ by Corollary \ref{C;Corollary4.23}. In particular, notice that $s^*s\subseteq\mathrm{I}(\mathrm{E}_{7,8,9}(\mathbb{F})_{8,-})\subseteq\mathrm{Z}_1(\mathbb{F})$ by (H2). This thus implies that $s^*\mathrm{Z}_1(\mathbb{F})s=s^*s\mathrm{Z}_1(\mathbb{F})\subseteq\mathrm{Z}_1(\mathbb{F})$.
As $s$ is arbitrarily chosen from $\mathbb{F}$, notice that $\mathrm{Z}_2(\mathbb{F})/\!/\mathrm{Z}_1(\mathbb{F})\subseteq\mathbb{F}/\!/\mathrm{Z}_1(\mathbb{F})\subseteq\mathrm{Z}_2(\mathbb{F})/\!/\mathrm{Z}_1(\mathbb{F})$.
In particular, notice that $\mathrm{Z}_2(\mathbb{F})/\!/\mathrm{Z}_1(\mathbb{F})=\mathbb{F}/\!/\mathrm{Z}_1(\mathbb{F})$. Lemma \ref{L;Lemma2.9} thus implies the equation $\mathrm{Z}_2(\mathbb{F})=\mathbb{F}$.
The first statement thus follows. The desired lemma follows from the first statement.
\end{proof}
\begin{lem}\label{L;Lemma5.20}
Assume that $\mathbb{F}$ is a thin closed subset of $\mathbb{H}$ in $\mathrm{E}_1(\mathbb{H})$, $\mathbb{E}\in\mathrm{J}(\mathrm{E}_{7,8}(\mathbb{H}))$, and $\mathbb{D}$ is a thin closed subset of $\mathrm{E}_{7,8,9}(\mathbb{H})/\!/\mathbb{E}$ in $\mathrm{O}_\vartheta(\mathrm{E}_{7,8,9}(\mathbb{H})/\!/\mathbb{E})$. Assume that $\mathbb{C}=\mathbb{F}\{a: \exists\ b^\mathbb{E}\in\mathbb{D}, a\in b^\mathbb{E}\}$. Then $\mathrm{E}_1(\mathbb{C})=\mathbb{F}, \mathrm{E}_{7,8,9}(\mathbb{C})_{8,\cup}=\varnothing, \mathrm{E}_{7,8,9}(\mathbb{C})_{8,+}=\{e\}$, $\mathrm{E}_{7,8,9}(\mathbb{C})_{8,-}=\{a:\exists \ b^\mathbb{E}\!\in\!\mathbb{D}, a\!\in\! b^\mathbb{E}\}$, and $\mathrm{E}_{7,8,9}(\mathbb{C})_{8,-}/\!/\mathbb{E}=\mathbb{D}$. Moreover, assume that $\{q_{a,b,1}^\mathbb{E}\!:a\in[7,8], b\in[p(a-1)+1, p(a)], q_{a,b,1}\notin\mathbb{E}\}\cap\mathbb{D}=\varnothing$. Then $\mathrm{I}(\mathrm{E}_{7,8,9}(\mathbb{C})_{8,-})=\mathbb{E}$,
$\mathrm{E}_{7,8,9}(\mathbb{C})_{8,-}/\!/\mathrm{I}(\mathrm{E}_{7,8,9}(\mathbb{C})_{8,-})\!=\!\mathbb{D}$, $\mathbb{C}$ is a nilpotent closed subset of $\mathbb{H}$, and $\mathrm{Z}_2(\mathbb{C})=\mathbb{C}$.
\end{lem}
\begin{proof}
The above hypotheses and Lemma \ref{L;Lemma4.17} imply that $\{a: \exists\ b^\mathbb{E}\in\mathbb{D}, a\in b^\mathbb{E}\}$ is a closed subset of $\mathbb{H}$ in $\mathrm{E}_{7,8,9}(\mathbb{H})$. Lemma \ref{L;Lemma2.3} thus implies that $\mathbb{C}$ is a closed subset of $\mathbb{H}$. The combination of the above hypotheses, Lemmas \ref{L;Lemma3.7}, and \ref{L;Lemma2.12} thus implies that $\mathrm{E}_1(\mathbb{C})=\mathbb{F}$, $\mathrm{E}_r(\mathbb{C})=\{e\}$, and $\mathrm{E}_{7,8,9}(\mathbb{C})=\{a: \exists\ b^\mathbb{E}\in\mathbb{D}, a\in b^\mathbb{E}\}$ for any $r\in[2,6]\cup\{10\}$. Lemma \ref{L;Lemma4.17} thus implies that
$\mathrm{E}_{7,8,9}(\mathbb{C})_{8,\cup}=\varnothing$, $\mathrm{E}_{7,8,9}(\mathbb{C})_{8,+}=\{e\}$, $\mathrm{E}_{7,8,9}(\mathbb{C})_{8,-}=\{a:\exists \ b^\mathbb{E}\in\mathbb{D}, a\in b^\mathbb{E}\}$,
and $\mathrm{E}_{7,8,9}(\mathbb{C})_{8,-}/\!/\mathbb{E}=\mathbb{D}$. The first statement follows thus from the above discussion. As $\mathrm{E}_{7,8,9}(\mathbb{C})_{8,\cup}=\varnothing$ by the first statement, notice that $\mathrm{I}(\mathrm{E}_{7,8,9}(\mathbb{C})_{8,-})=\mathbb{E}$ and $\mathrm{E}_{7,8,9}(\mathbb{C})_{8,-}/\!/\mathrm{I}(\mathrm{E}_{7,8,9}(\mathbb{C})_{8,-})=\mathbb{D}$. As the first statement and the second statement imply that $\mathrm{E}_r(\mathbb{C})=\{e\}$, $\mathrm{E}_{7,8,9}(\mathbb{C})_{8,\cup}=\varnothing$, and $\mathrm{I}(\mathrm{E}_{7,8,9}(\mathbb{C})_{8,-})\in\mathrm{J}(\mathrm{E}_{7,8}(\mathbb{H}))$ for any $r\in[2,6]\cup\{10\}$,
Lemma \ref{L;Lemma5.19} implies that $\mathbb{C}$ is also a nilpotent closed subset of $\mathbb{H}$ and $\mathrm{Z}_2(\mathbb{C})=\mathbb{C}$. The desired lemma follows.
\end{proof}
We are now ready to present the final main result of this paper and an example.
\begin{thm}\label{T;TheoremC}
Assume that $\mathbb{F}\subseteq\mathbb{H}$. Then $\mathbb{F}$ is a nilpotent closed subset of $\mathbb{H}$ if and only if $\mathbb{F}=\mathrm{E}_{1,7,8,9}(\mathbb{F})=\mathrm{E}_1(\mathbb{F})\mathrm{E}_{7,8,9}(\mathbb{F})$, $\mathrm{E}_1(\mathbb{F})^\gamma$ is a subgroup of the elementary abelian $3$-group $\mathrm{E}_1(\mathbb{H})^\gamma$,
$\mathrm{E}_{7,8,9}(\mathbb{F})_{8,\cup}=\varnothing$, $\mathbb{G}_{[7,9]}\setminus\mathrm{E}_{7,8,9}(\mathbb{F})_{8,\cup}=\mathbb{G}_{[7,9]}$, and there are $\mathbb{E}\!\in\!\mathrm{J}(\mathrm{E}_{7,8}(\mathbb{H}))$ and $\mathbb{D}\subseteq\mathbb{H}/\!/\mathbb{E}$ such that $\mathrm{E}_{7,8,9}(\mathbb{F})\!=\!\mathrm{E}_{7,8,9}(\mathbb{F})_{8,-}\!=\!\{a\!\!:\!\exists \ b^\mathbb{E}\!\in\!\mathbb{D}, \!a\!\in\! b^\mathbb{E}\}$,
$\{\{q_{a,b,1}^\mathbb{E}\}:a\in[7,8], b\in[p(a-1)+1, p(a)], q_{a,b,1}\notin\mathbb{E}\}\cap\mathbb{D}^\gamma=\varnothing$, $\mathbb{D}^\gamma$ is a subgroup of the elementary abelian $2$-group $\mathrm{O}_\vartheta(\mathrm{E}_{7,8,9}(\mathbb{H})/\!/\mathbb{E})^\gamma$, $\mathrm{I}(\mathrm{E}_{7,8,9}(\mathbb{F}))=\mathrm{I}(\mathrm{E}_{7,8,9}(\mathbb{F})_{8,-})=\mathbb{E}$, and
$\mathrm{E}_{7,8,9}(\mathbb{F})_{8,-}/\!/\mathrm{I}(\mathrm{E}_{7,8,9}(\mathbb{F})_{8,-})=\mathbb{D}$. Moreover, assume that $\mathbb{F}$ is a nilpotent closed subset of $\mathbb{H}$. Then $\mathrm{Z}_2(\mathbb{F})=\mathbb{F}$ and the number of all nilpotent closed subsets of $\mathbb{H}$ is
$$\sum_{r=0}^{p_7}\sum_{s=0}^{p_8}\binom{p_7}{r}\binom{p_8}{s}\mathrm{n}(3,p_1)\mathrm{n}(2,p_7+p_8-s,p_7+p_8-r-s).$$
\end{thm}
\begin{proof}
If $\mathbb{F}$ is a nilpotent closed subset of $\mathbb{H}$, one direction of the first statement follows from combining Lemmas \ref{L;Lemma5.1}, \ref{L;Lemma5.14}, \ref{L;Lemma3.2}, \ref{L;Lemma4.7}, \ref{L;Lemma5.15}, and Theorem \ref{T;Theorem4.21}. The other direction of the first statement follows from combining the above hypotheses, Lemmas \ref{L;Lemma3.2}, \ref{L;Lemma2.6}, and \ref{L;Lemma5.20}. The first statement thus follows.
If $\mathbb{F}$ is a nilpotent closed subset of $\mathbb{H}$, notice that $\mathrm{Z}_2(\mathbb{F})=\mathbb{F}$ by the first statement and Lemma \ref{L;Lemma5.20}. If $\mathbb{C}$ and $\mathbb{F}$ are nilpotent closed subsets of $\mathbb{H}$, the first statement implies that $\mathbb{C}=\mathbb{F}$ if and only if $\mathrm{E}_1(\mathbb{C})=\mathrm{E}_1(\mathbb{F})$ and $\mathrm{E}_{7,8,9}(\mathbb{C})=\mathrm{E}_{7,8,9}(\mathbb{F})$.
The desired theorem follows from combining the first statement, Lemmas \ref{L;Lemma5.20}, \ref{L;Lemma3.2}, \ref{L;Lemma4.20}, \ref{L;Lemma5.16}, \ref{L;Lemma5.17}, and \ref{L;Lemma5.18}.
\end{proof}
\begin{eg}\label{E;Example5.22}
Assume that $p(1)=0$, $p(r)=1$, $p(s)=2$, $p(9)=3$, and $p(10)=4$ for any $r\in[2,6]$ and $s\in[7,8]$. By Example \ref{E;Example3.17} and Theorem \ref{T;TheoremC}, notice that the number of all nilpotent closed subsets of $\mathbb{H}$ is three. Moreover, Theorem \ref{T;TheoremC} also implies that the nilpotent closed subsets of $\mathbb{H}$ are $\{e\}$, $\langle q_{7,2,1}\rangle$, and $\mathbb{G}_2$. By Example \ref{E;Example5.13}, each strongly normal closed subset of $\mathbb{H}$ is not a nilpotent closed subset of $\mathbb{H}$.
\end{eg}
We end this paper with two corollaries related to the results of the final section. %our presentation with two corollaries related to Theorems \ref{T;TheoremB} and \ref{T;TheoremC}.
\begin{cor}\label{C;Corollary5.23}
Assume that $p_r=0$ for any $r\in[2,6]\cup[8,10]$. Assume that $\mathbb{F}$ is a closed subset of $\mathbb{H}$. Then $\mathbb{F}$ is also a nilpotent closed subset of $\mathbb{H}$. In particular, \ $\mathbb{F}$ is a strongly normal closed subset of $\mathbb{H}$ only if $\mathbb{F}$ is a nilpotent closed subset of $\mathbb{H}$.
\end{cor}
\begin{proof}
The above hypotheses imply that all hypotheses in Lemma \ref{L;Lemma5.19} hold. The first statement follows. The desired corollary follows from the first statement.
\end{proof}
\begin{cor}\label{C;Corollary5.24}
Assume that $p_r\!\neq \!0$ for some $r\!\in\![2,6]\cup[8,10]$. Assume that $\mathbb{F}$ is a strongly normal closed subset of $\mathbb{H}$. \!\!Then $\mathbb{F}$ can not be a nilpotent closed subset \!of $\mathbb{H}$.
\end{cor}
\begin{proof}
Assume that $\mathbb{F}$ is a nilpotent closed subset of $\mathbb{H}$. If $r\in[2,6]\cup\{10\}$ and $p_r\neq 0$, notice that
$\{e\}\neq\mathrm{E}_r(\mathbb{F})\subseteq\mathrm{E}_1(\mathbb{F})\mathrm{E}_{7,8,9}(\mathbb{F})$ by Theorem \ref{T;TheoremC}. Lemma \ref{L;Lemma2.12} thus implies an obvious contradiction for the case $r\in[2,6]\cup\{10\}$ and $p_r\neq 0$. If $p_8\neq 0$, notice that $\varnothing\neq \mathbb{G}_{\{8\}}\setminus\{e\}=\mathrm{E}_{7,8,9}(\mathbb{F})_{8,\cup}=\varnothing$ by Theorems \ref{T;TheoremB} and \ref{T;TheoremC}.
This thus implies an obvious contradiction for the case $p_8\neq 0$. If $p_9\neq 0$, notice that $0\neq\mathrm{i}_9(\mathrm{I}(\mathrm{E}_{7,9}(\mathbb{H})))=\mathrm{i}_9(\mathrm{I}(\mathrm{E}_{7,8,9}(\mathbb{F})_{8,-}))=0$ by combining Lemmas \ref{L;Lemma5.4}, \ref{L;Lemma5.10}, \ref{L;Lemma5.16}, and Theorem \ref{T;TheoremC}. This thus implies an obvious contradiction for the case $p_9\neq 0$. The desired corollary follows from the combination of the three contradictions.
\end{proof}
\subsection*{Disclosure statement} No relevant financial or nonfinancial interests are reported.
\subsection*{Data availability statement}All used data are contained in this submitted paper.
\subsection*{Ethical approval statement}The ethical approval of this paper is not applicable.
\subsection*{AI assistance statement} No AI assistance is contained in this submitted paper.

\end{document}